\documentclass[11pt,a4paper]{amsart}
\usepackage[T1]{fontenc}
\usepackage[
hmarginratio={1:1},
vmarginratio={1:1},
textwidth=16.4cm,
textheight=21.7cm,
heightrounded
]{geometry}

\usepackage[utf8]{inputenc}

\usepackage{alltt}
\usepackage{euler}
\usepackage{amsfonts}
\usepackage{amscd}
\usepackage{graphicx}
\usepackage{lpic}
\usepackage{placeins}
\usepackage{longtable}
\usepackage{url}
\usepackage{import}
\usepackage{amssymb, amsthm, amsmath}
\usepackage[sc]{mathpazo}
\usepackage{enumitem, textcomp, setspace}
\usepackage{booktabs}
\usepackage{tikz}
\usetikzlibrary{arrows.meta,positioning,calc}
\tikzset{kirkbox/.style={draw=black!65,rounded corners=2pt,fill=blue!4,align=center,inner sep=5pt,font=\small},kirkarr/.style={-{Stealth[length=2mm]},thick}}
\usepackage[colorlinks=true,linkcolor=blue,citecolor=blue,urlcolor=blue]{hyperref}

\usepackage[all]{hypcap}

\definecolor{newblue}{rgb}{0.27, 0.32, 0.86}
\definecolor{newred}{rgb}{0.86, 0.32, 0.27}
\hypersetup{
	colorlinks=true,
	linkcolor=newred,     
	citecolor=newblue,   
	filecolor=magenta,
	urlcolor=newblue
}

\numberwithin{equation}{section}
\newtheorem{theorem}{Theorem}[section]
\newtheorem{proposition}[theorem]{Proposition}
\newtheorem{lemma}[theorem]{Lemma}
\newtheorem{corollary}[theorem]{Corollary}
\theoremstyle{definition}
\newtheorem{definition}[theorem]{Definition}
\newtheorem{example}[theorem]{Example}
\newtheorem{remark}[theorem]{Remark}

\newcommand{\Z}{\mathbb Z}
\newcommand{\R}{\mathbb R}
\newcommand{\Sing}{\operatorname{Sing}}
\newcommand{\sgn}{\operatorname{sgn}}
\newcommand{\lk}{\operatorname{lk}}
\newcommand{\Inn}{\operatorname{Inn}}
\newcommand{\Col}{\operatorname{Col}}
\newcommand{\FR}{\mathrm{FR}}
\newcommand{\Lam}{\Lambda}
\newcommand{\RF}{\operatorname{RF}}
\newcommand{\RG}{\operatorname{RG}}
\title[Kirk invariants and finite quandle state-sums]{Kirk invariants and finite quandle state-sums}
\author{Micha{\l} Jab{\l}onowski}
\address{Institute of Mathematics, Faculty of Mathematics, Physics and Informatics, University of Gda\'nsk, 80-308 Gda\'nsk, Poland}
\email{michal.jablonowski@gmail.com}
\date{}
\begin{document}
\begin{abstract}
We recover the Kirk invariant of two-component spherical link maps from finite quasi-trivial quandle state-sums arising from ordinary coboundaries. The family of orbit-restricted state-sums is complete for link homotopy, and every finite quasi-trivial singularity-weight invariant of these maps factors through cyclic reductions of the Kirk polynomials. We establish sharp reconstruction and target-size bounds, characterize realizable reductions, and compute the kernel of the forgetful cohomology map for cyclic targets. For spherical link maps with at least two components, the reduced fundamental quandle is free in the quasi-trivial category, and all such singularity evaluations factor through the based higher-order Kirk sums. Conversely, finite nonabelian permutation targets recover those based sums and, without a basing, detect their nonvanishing. We obtain sharp bounds of eight and twenty colors for componentwise detection of two iterated-commutator examples. For positive-genus sources, we describe the role of monodromy and its finite images.
\end{abstract}
\maketitle

\section{Introduction}
A link map sends distinct connected components of its source to disjoint subsets of the ambient manifold. For link maps of two spheres in dimension four, two Laurent polynomials form a complete link-homotopy invariant. These are the self-intersection invariants introduced by Kirk \cite{Kirk88}; their completeness was established by Schneiderman and Teichner \cite[Theorems~1.2 and~1.3, p.~672]{ST19}. The immersed setting is essential: every smoothly embedded link of two-spheres is link-homotopically trivial by a theorem of Bartels and Teichner \cite[Theorem~1]{BT99}. Hughes, Kim and Miller compute this invariant for the Fenn--Rolfsen link map using singular banded unlink diagrams \cite[Section~4.1, pp.~1782--1785]{HKM25}.

For spherical link maps with more than two components, Audoux, Meilhan
and Yasuhara developed higher-order Kirk invariants using reduced
complement groups and reduced Magnus expansions
\cite[Theorems~2.10--2.12 and Corollary~2.13, pp.~4--6]{AMYKirk23}.
Their covering-space formulation \cite[Section~2.3, pp.~6--7]{AMYKirk23}
provides the appropriate nonabelian context for the multivariable
extension in Section~\ref{sec:new-general}. Our finite translation
quandles realize only the abelianized, inversion-symmetric part of that
formulation. Finite quandles built from permutation actions of nonabelian
groups detect the nonvanishing of the higher-order group-ring sums and recover the sums when a basing is specified
(Section~\ref{sec:nonabelian}); we make no classification claim for
three or more components.

Quandle cohomology state-sum invariants for embedded knotted curves and surfaces were introduced by Carter, Jelsovsky, Kamada, Langford and Saito \cite[Section~5]{CJKLS03}. Computational methods based on movies and surface braids were developed in \cite[Sections~6--8, arXiv version]{CJKS01}. Our recovery formula instead uses only signed double-point data. We study the singular counterpart of these state-sum invariants with two complementary objectives: to recover the Kirk polynomials from ordinary coboundaries and to characterize the information that finite quasi-trivial singularity weights can retain. In \cite[Proposition~5.5 and Corollary~5.7]{Jab26}, the boundary of the ordinary triple chain of an immersed surface-link was expressed in terms of its signed singular pairs. This makes it possible for an ordinary coboundary to evaluate nontrivially on a closed immersed surface. The singular-pair orbit group in \cite[Proposition~5.8]{Jab26} describes the resulting obstruction to an embedded realization of a colored homology class. Here we choose targets for which the singular-pair orbit records the linking number of a double-point loop modulo a prescribed integer and up to sign; the sign is ambiguous because reversing the order of the two preimages negates the linking number (Section~\ref{sec:prelim}).

Mar\v{c}i\v{c} introduced quasi-trivial quandle invariants of surface-link
maps \cite[Theorems~A--C]{Mar26}. His symmetric singularity weights
are invariant under simultaneous inner automorphisms. Four questions
at the end of \cite[p.~22]{Mar26} motivate the present work: the relation
with the Kirk invariant, the recovery of reduced peripheral and Milnor data,
a cohomological interpretation of singularity invariants, and their
use in classification. The construction using ordinary coboundaries in
\cite[Section~5.3, equation~(5.2)]{Jab26} provides a cohomological
starting point (compare \cite[Remark~2.8]{Mar26}). We make the scope of
our answers precise after the two main theorems below.

Write $\Lam=\Z[x,x^{-1}]$, and let $q_m\colon\Lam\to A_m=\Lam/(x^m-1)$ denote the quotient map for $m\geq2$. We use the symmetric Laurent-polynomial normalization of the Kirk invariant, as in \cite{ST19,HKM25}. For an additive group $A$, let $[v]$ denote the basis element of its integral group ring $\Z[A]$ corresponding to $v\in A$; thus $[0]$ is the multiplicative identity.

The additive group of $A_m$ is free abelian on the residue classes of
$1,x,\ldots,x^{m-1}$, since reduction modulo $x^m-1$ identifies $A_m$
with the integral group ring of the cyclic group of order $m$.
Thus the finiteness of the target refers to the set of quandle colors,
not to the coefficient group $A_m$. Each state-sum is nevertheless a
finite sum in $\Z[A_m]$.

For clarity, the unrestricted state-sum is taken over all colorings,
whereas the restricted state-sum is taken only over colorings with a specified assignment of inner orbits to the ordered components.
Each coloring contributes one basis element of the group ring,
whose index is the sum of its signed triple-point weights
in the additive coefficient group. The precise coloring and chain conventions, and the general definition of
restricted and unrestricted state-sums (Definition~\ref{def:statesum}), are
given in Section~\ref{sec:prelim}; the cyclic restricted sums are made
explicit in Section~\ref{sec:construction}.

\begin{theorem}[First main theorem]\label{thm:main}
For each integer $m\geq2$, there is a quasi-trivial quandle $X_m$ with $m+1$ elements and a singular $A_m$-valued three-cocycle $\psi_m$ that is an ordinary coboundary. Let $L=f_1\sqcup f_2$ be an ordered, oriented spherical link map whose components are self-transverse immersions with disjoint images $F_1$ and $F_2$. Then the following statements hold for the state-sums of $\psi_m$
(Definition~\ref{def:statesum}), computed from a broken surface diagram given
by a generic projection of $L$, after a $C^\infty$-small perturbation through
self-transverse immersions with disjoint images if necessary
(Section~\ref{sec:prelim}); the values below do not depend on these choices.
\begin{enumerate}
\item For each $i\in\{1,2\}$, the state-sum with the colors on $F_i$ in the $m$-element orbit and those on the other component in the singleton orbit is
\[
 \Phi_{m,i}(L)=m[q_m(\sigma_i(L))],
\]
where $\sigma_i$ is the $i$th Kirk polynomial.
\item The unrestricted state-sum is
\[
 \Phi_m(L)=(m^2+1)[0]+m[q_m(\sigma_1(L))]+m[q_m(\sigma_2(L))].
\]
\item Let $M\subset\{2,3,\ldots\}$ be unbounded. Then the ordered family of restricted state-sums
\[
 \bigl(\Phi_{m,1},\Phi_{m,2}\bigr)_{m\in M}
\]
is a complete invariant of ordered spherical link maps up to link homotopy;
every spherical link map is link-homotopic to one satisfying the hypotheses
above.
\end{enumerate}
\end{theorem}

The converse to the first main theorem is equally important. For any finite quasi-trivial quandle $X$, every invariant of ordered two-component spherical link maps defined by symmetric singularity weights that vanish on the diagonal and are invariant under simultaneous inner automorphisms is determined by the reductions $q_m(\sigma_i)$ with $2\leq m\leq |X|-1$ (Theorem~\ref{thm:new-factor}). The next theorem summarizes the nonabelian analogue and the optimal small-target results. The based sums $S_i(L)$ are those of \cite[equation~(2.1)]{AMYKirk23}; the basing specifies meridians and identifies the reduced complement group of the deleted sublink with the reduced free group on those meridians.

\begin{theorem}[Second main theorem]\label{thm:main-nonabelian}
Let $L$ be an ordered, oriented spherical link map with $r\geq2$ components, equipped with a basing.
\begin{enumerate}
\item Its reduced fundamental quandle is the free quasi-trivial quandle on the $r$ distinguished meridian generators. In particular, there are exactly $|X|^r$ colorings of $L$ by any finite quasi-trivial target $X$.
\item For every such target, the evaluation on component $i$ of any symmetric, diagonal-zero singularity weight invariant under simultaneous inner automorphisms is determined by $S_i(L)$ and the distinguished colors. Consequently the tuple of based sums determines every componentwise or joint state-sum of these weights, with or without prescribed inner orbits.
\item The indexed based ordinary-coboundary evaluations on regular permutation targets associated with finite quotients of the reduced free group determine $S_i(L)$. Moreover, $S_i(L)\ne0$ if and only if some prescribed-orbit ordinary-coboundary state-sum on component $i$ differs from its value for the unlink; this detection statement needs no basing.
\item For the iterated-commutator link maps $Y[3]$ and $Y[4]$ of \cite[Section~5.2]{AMYKirk23}, the minimum cardinalities of targets admitting a nonzero evaluation on the last component within the class of weights in (2) are eight and twenty, respectively. Both minima are attained by integer-valued ordinary coboundaries.
\end{enumerate}
\end{theorem}
\begin{proof}
The four assertions follow, respectively, from Corollary~\ref{cor:nb-free}, Theorem~\ref{thm:nb-universal} and Remark~\ref{rem:nb-exact}, Theorems~\ref{thm:nb-recovery} and~\ref{thm:nb-detect}, and Theorems~\ref{thm:nb-eight} and~\ref{thm:nb-twenty}.
\end{proof}

\paragraph{Answers to the questions of Mar\v{c}i\v{c}.}
We answer the four questions on p.~22 of \cite{Mar26} in the order in which they appear there.
\begin{enumerate}
\item \emph{Kirk invariant.} Theorem~\ref{thm:main} recovers every cyclic reduction using a finite target; an unbounded family of such targets recovers the integral polynomials. Theorem~\ref{thm:new-factor} gives the converse for all finite quasi-trivial singularity weights on two spheres.
\item \emph{Peripheral and Milnor data.} For arbitrary closed, oriented sources, the abelian monodromy quotient and the nonabelian fixed-point formulas in Sections~\ref{sec:new-general} and~\ref{sec:nonabelian} recover specified quotient data and finite-image subgroup distributions. Corollary~\ref{cor:nb-B} detects a family with nontrivial Milnor-type data by coloring counts. These results address part of the question; they do not recover the complete reduced peripheral system or its marked longitudes. For the broader setting of embedded surfaces, see also \cite{AMW17}.
\item \emph{Cohomology.} The cochain extension of \cite{Jab26} realizes every symmetric, diagonal-zero admissible-pair weight that is invariant under simultaneous right translations as an ordinary coboundary (Lemma~\ref{lem:weights}); Theorem~\ref{thm:new-cohomology} identifies the kernel of the forgetful cohomology map for cyclic targets with arbitrary abelian coefficients. The latter is a computation for the specified targets, not a general computation for every singular quandle complex.
\item \emph{Classification.} The restricted state-sums classify ordered two-component spherical link maps by the existing completeness theorem of Schneiderman and Teichner \cite{ST19}. For any number of spherical components, Theorem~\ref{thm:main-nonabelian} characterizes exactly the information retained when a basing is specified, but it does not give a classification for three or more components.
\end{enumerate}
The componentwise convention is essential: the unrestricted total cyclic state-sum loses the ordering of the two Kirk polynomials, whereas prescribed orbits and componentwise evaluations retain it (see the discussion following Proposition~\ref{prop:full}, and Section~\ref{sec:example}).

Sections~\ref{sec:construction} and~\ref{sec:recovery} prove Theorem~\ref{thm:main}. Section~\ref{sec:example} compares the cyclic construction with the nine-element Alexander-quandle example of \cite{Jab26}. Section~\ref{sec:new-universal} proves the converse factorization theorem and revisits the four-element example of \cite[Example~7.3]{Jab23}. Section~\ref{sec:sharp} establishes sharp reconstruction thresholds, optimal target-size bounds and the exact finite-modulus image. Section~\ref{sec:new-cohomology} computes, for the cyclic targets $X_m$, the kernel of the forgetful cohomology map with arbitrary coefficient groups. Section~\ref{sec:new-general} treats additional components and sources of positive genus, compares the abelianized expression with higher-order Kirk and Milnor invariants, and describes its limitations. Section~\ref{sec:nonabelian} replaces translations by permutation actions of finite nonabelian groups. We show that ordinary coboundaries on such targets detect every nonzero based higher-order Kirk sum, identify the reduced fundamental quandle of every spherical link map, and establish the sharp thresholds of eight and twenty elements for the iterated-commutator examples with three and four components (Theorems~\ref{thm:nb-eight} and~\ref{thm:nb-twenty}). The proofs use the ordinary-coboundary formula in \cite{Jab26} without reconstructing a triple-point movie.

\section{Preliminaries}\label{sec:prelim}
\subsection{The Kirk invariant and its normalization}
Until Section~\ref{sec:new-general}, a spherical link map is a map $L=f_1\sqcup f_2\colon S^2_1\sqcup S^2_2\to S^4$ with disjoint component images; Sections~\ref{sec:new-general} and~\ref{sec:nonabelian} allow additional components and, where specified, sources of positive genus. Write $F_i=f_i(S^2_i)$. A link homotopy is a homotopy through such maps that respects the component order. We work with generic smooth representatives: each $f_i$ is an immersion with finitely many transverse double points and no higher multiple points. Let $\Sing(F_i)\subset F_i$ denote the finite set of double points of $f_i$, and put $\Sing(L)=\Sing(F_1)\sqcup\Sing(F_2)$. Since $F_1\cap F_2=\emptyset$, every point of $\Sing(L)$ is a self-intersection of a single component.

For surface-link maps in four-space, the existence of generic immersed
representatives is stated in
\cite[Proposition~1.2, p.~4]{Mar26}; see also
\cite[Section~2]{Jab23}.
For smooth approximation and transversality to a fixed submanifold, see
\cite[Theorems~6.26, 6.30 and~6.35, pp.~141--146]{Lee13}. Moreover, the density of
self-transverse immersions (immersions with normal crossings) among smooth
maps of a closed surface into a four-manifold follows from the
multijet transversality theorem \cite[Chapter~II, Theorem~4.13]{GG73},
applied to the $1$-jets of rank less than two (codimension three) and to the
diagonals in the twofold and threefold products of the target (codimensions
four and eight).
Compactness and separation of the component images ensure that the approximations can be made through link maps.
For the distinction between link maps and embedded surface-links and for their respective equivalence relations, see
\cite[Definitions~1.1--1.4, p.~1]{PowellNotes}; in particular, ordinary
homotopy of the union of the surfaces does not suffice for link
homotopy unless the images of distinct components remain disjoint.

Choose orientations of the source spheres and of the ambient four-sphere; on
each local sheet of $F_i$ we use the orientation induced by the parametrized
source sphere. All diagrammatic calculations are made in an
orientation-preserving coordinate chart $S^4\setminus\{\infty\}\cong\R^4$
containing both images. Such a chart exists because $F_1\cup F_2$, the image
of a compact surface under a smooth map into a four-manifold, has measure
zero, so some point of $S^4$ lies outside it.

After a $C^\infty$-small perturbation of $f_1\sqcup f_2$ through
self-transverse immersions with disjoint images, which is a link homotopy
and changes neither the number of double points, nor their signs, nor the
integers $k_p$ defined below, and after rotating the coordinates, we may
assume that the projection $\R^4\to\R^3$ obtained by omitting the last
coordinate is generic for $f_1\sqcup f_2$. We use the resulting broken
surface diagram, in which one sheet lies above another when its last
coordinate is larger, and distinguish the marked points representing genuine
four-dimensional self-intersections from the ordinary double curves, triple
points and branch points of the projection.

We may also use the link-homotopy results stated in four-space.
Indeed, two smooth link maps in a fixed punctured sphere that are
link-homotopic in $S^4$ are link-homotopic in that punctured sphere.
To see this, make a link homotopy stationary near its endpoints and
smooth it relative to the endpoints, using Whitney approximation
\cite[Theorem~6.26]{Lee13}. By compactness of the product of their sources with the time
interval, a sufficiently close uniform approximation preserves the disjointness of distinct components. The smooth homotopy tracks, which are images of three-dimensional manifolds in a four-manifold, have measure zero in
local coordinates by Sard's theorem \cite[Theorem~6.10]{Lee13}; their
union consequently has empty interior. In a small ball about the puncture
$\infty$ disjoint from the two endpoint images, choose a point $u$
outside both tracks. An ambient diffeomorphism supported in that ball and carrying $u$ to $\infty$ fixes the endpoints and takes the
homotopy into $S^4\setminus\{\infty\}$. This establishes the
claimed equivalence for smooth representatives.

For $p\in\Sing(F_i)$, choose a path in $S^2_i$ joining the two preimages of $p$. Its image is a loop in $S^4\setminus F_j$, where $j\ne i$. Let $k_p$ be its linking number with the oriented cycle $(f_j)_*[S^2_j]$. Equivalently, $k_p$ is its class in
$H_1(S^4\setminus F_j;\Z)\cong\Z$ with respect to the positive meridian.
The image $F_j$ is homeomorphic to the quotient of $S_j^2$ obtained
by identifying the finitely many disjoint pairs of double-point
preimages. This quotient is a finite CW complex, and the quotient
map induces an isomorphism in integral cohomology in degree two. To see this,
choose a CW structure on the sphere in which all the preimages are vertices; the quotient alters only the zero-dimensional cells,
so the cellular coboundary from degree one to degree two is unchanged.
Since $F_j$ is a compact, locally contractible, proper subspace of $S^4$,
Alexander duality \cite[Corollary~3.45]{Hatcher02} gives
\[
 H_1(S^4\setminus F_j;\Z)\cong H^2(F_j;\Z)\cong\Z.
\]
The image of the fundamental class of $S_j^2$ generates $H_2(F_j;\Z)$:
this follows from the same cellular description, since the quotient
leaves the degree-two boundary map unchanged. The linking homomorphism
with this oriented cycle sends a small positive meridian at a regular point to $1$ and hence identifies the infinite cyclic group above
with $\Z$; compare \cite[p.~671]{ST19}.
For a fixed ordering of the preimages, any two joining paths are
homotopic relative to their endpoints on $S_i^2$. The resulting loops are consequently homotopic in $S^4\setminus F_j$ with the basepoint
$p$ fixed. Reversing the ordering replaces $k_p$ by $-k_p$. The oriented intersection sign $\epsilon_p=\sgn(p)$ is independent of the order of the two tangent planes, since both planes have even dimension. The Kirk polynomial is
\begin{equation}\label{eq:kirk}
 \sigma_i(L)=\sum_{p\in\Sing(F_i)}\epsilon_p\bigl(x^{k_p}+x^{-k_p}-2\bigr).
\end{equation}
Here and below we use the normalization in which $\sigma_i$ is Wall's
intersection invariant of $f_i$ with its pushoff along a generic small
normal section, transverse to the zero section but not necessarily nowhere
vanishing, measured in the abelianized complement of $F_j$; in the notation
of \cite{ST19}, $\sigma_i=\lambda(f_i,f_i)$. The formula follows from Wall's identity relating intersection and self-intersection invariants (see \cite[p.~671 and Section~3]{ST19} and \cite[Theorem~2.5, p.~6]{Stirling23}).
Indeed, if $e(\nu_i)$ denotes the normal Euler number of the
immersion $f_i$, then Wall's identity takes the form
\[
 \sigma_i(L)=
 e(\nu_i)\cdot 1+
 \sum_{p\in\Sing(F_i)}\epsilon_p
       (x^{k_p}+x^{-k_p}).
\]
Its augmentation is the homological self-intersection of
$(f_i)_*[S^2_i]$ in $S^4$, which is zero. Hence
$e(\nu_i)=-2\sum_{p\in\Sing(F_i)}\epsilon_p$, and
\eqref{eq:kirk} follows. In particular, terms with $k_p=0$ vanish,
and neither a normal framing nor the assumption of a vanishing normal Euler
number is needed.

Reversing the orientation of the other component changes the
meridional coordinate $k_p$ to $-k_p$; reversing the orientation
of the self-intersecting component does not change $\epsilon_p$,
since both local tangent-plane orientations are reversed.
Consequently, the symmetric polynomial in \eqref{eq:kirk} is
unaffected by reversing either source orientation.

The polynomial normalization used in \cite[equation~(1.1), p.~1]{AMYKirk23}
is the one-sided polynomial
\[
 P_i(t)=\sum_{p\in\Sing(F_i)}\epsilon_p(t^{|k_p|}-1).
\]
Thus our convention is $\sigma_i(x)=P_i(x)+P_i(x^{-1})$.
The map $t^n-1\mapsto x^n+x^{-n}-2$ for $n\geq1$ is an
isomorphism of additive groups from the augmentation ideal of $\Z[t]$
to the symmetric augmentation-zero subgroup of $\Lam$.
In particular, this change of normalization does not discard information.
The covering-space description in \cite[equation~(2.5), the paragraph
preceding Remark~2.15, and Remark~2.16, pp.~6--7]{AMYKirk23} makes the same
one-sided versus two-sided distinction.

Here the Euler number is that of the oriented rank-two normal bundle
of the \emph{immersion} on the source sphere, not the homological
self-intersection number of its image cycle. For embedded orientable
surface-knots, the normal Euler number vanishes by
\cite[Theorem~3.7.5, p.~68]{Kam17}; see also the pushoff convention in
\cite[Section~3.7, pp.~65--66]{Kam17}. This statement for embedded surfaces does not
extend to arbitrary immersed representatives. In the immersed case, the vanishing of the ordinary self-intersection
constrains the sum of the Euler contribution and the signed
double-point contributions, as in the derivation of \eqref{eq:kirk}. This distinction
also applies to the equivariant interpretation in
Remark~\ref{rem:new-cover}.

The polynomials \eqref{eq:kirk} are symmetric under $x\mapsto x^{-1}$ and
have augmentation zero. By \cite[Lemma~4.2, Section~4.B]{ST19} with $k=1$,
the symmetric Laurent polynomials of augmentation zero form exactly the
subgroup $z\Z[z]$ of $\Lam$, where $z=2-x-x^{-1}$; in particular,
$\sigma_i(L)\in z\Z[z]$. This identification can also be seen directly:
$x^n+x^{-n}-2$ is a polynomial of degree $n$ in $z$ with leading coefficient
$(-1)^n$, and its coefficient of $z$ is $-n^2$; hence the change of basis to the
powers $z,z^2,\ldots$ is triangular with diagonal entries $\pm1$. Kirk
determined the image of the pair $(\sigma_1,\sigma_2)$ \cite{Kirk88}.
Schneiderman and Teichner proved injectivity \cite[Theorem~1.2, p.~672]{ST19}
and stated the resulting short exact sequence
\cite[Theorem~1.3, p.~672]{ST19}, whose right-hand map is addition followed
by projection to $z\Z[z]/z^2\Z[z]\cong\Z$. Hence the Kirk invariant
identifies the group of link-homotopy classes with the subgroup
\begin{equation}\label{eq:image}
 \{(P,Q)\in z\Z[z]\oplus z\Z[z]: P+Q\in z^2\Z[z]\}.
\end{equation}
The two coordinates are normalized as in \eqref{eq:kirk}. Since the
coefficient of $z$ in $x^k+x^{-k}-2$ is $-k^2$,
the condition in \eqref{eq:image} for the pair $(\sigma_1(L),\sigma_2(L))$
is equivalent to
\[
 \sum_{p\in\Sing(L)}\epsilon_pk_p^2=0,
\]
where $p$ runs over the double points of both components; each summand is
independent of the ordering of the preimages. In particular, two ordered link maps
are link-homotopic if and only if both of their Kirk polynomials agree. We use the
classification theorem of Schneiderman and Teichner as a cited result.
Theorem and lemma numbers refer to the published version of \cite{ST19}.
The second arXiv version (v2) uses the same numbering and the same sum
convention; there the relation $\sigma_1+\sigma_2\in z^2\Z[z]$ is
Lemma~4.3. The first arXiv version (v1) is organized differently and uses
the difference map instead (Theorem~7 and Lemma~15 there).

\subsection{Quandle colorings and singular coboundaries}
A quandle $(X,*)$ has an idempotent, right-invertible operation satisfying $(a*b)*c=(a*c)*(b*c)$. Write $R_b(a)=a*b$; the group generated by all right translations is denoted by $\Inn(X)$. A quandle is \emph{quasi-trivial} if $a*b=a$ whenever $a$ and $b$ lie in the same inner orbit (equivalently, $a*\varphi(a)=a$ for all $a\in X$ and $\varphi\in\Inn(X)$, which is Inoue's formulation \cite[Definition~3.1, arXiv version, p.~4]{Inoue13}; compare \cite[Definition~2.3, pp.~10--11]{Mar26}). Regard a quandle as a biquandle with a trivial upper-sheet operation. Colorings of a generic singular broken surface diagram satisfy the usual quandle coloring rules along ordinary double curves: the upper sheet retains its color, whereas the color on the lower sheet changes by the corresponding right translation or its inverse, according to the coorientation. At a marked singular point, the two colors $a,b$ must satisfy $a*b=a$ and $b*a=b$; such a pair is said to be \emph{admissible}. These conventions are those of \cite[Sections~3--4]{Jab26}. For any coloring, all semi-sheet colors on a connected source
component lie in one inner orbit: whenever a generic path on the source
crosses an ordinary decker curve, the color either remains unchanged or
is transformed by a right translation or its inverse. The path
may be chosen to avoid the finitely many exceptional preimages.
Compare the path argument in \cite[proof of Theorem~A]{Mar26} and
its classical precursor \cite[proof of Proposition~3.2]{Inoue13}.
Thus, for quasi-trivial targets, the admissibility condition at
a self-intersection is automatic. We do not assume the converse, namely that
arbitrary admissible pairs belong to a common inner orbit.

For embedded surfaces, the ordinary double-curve coloring relation
is given in \cite[Section~8.4, equation~(8.14) and
Figure~8.12, pp.~136--137]{Kam17}; the corresponding invariance of
colorings is Proposition~8.4.2 of that reference. The two simultaneous
fixed-point conditions at a genuine self-intersection also occur in
\cite[Figure~22]{Jab23}, in the singular marked graph
formulation. In that formulation, Theorem~6.1 and Proposition~7.1
of \cite{Jab23} give the oriented diagram moves and the corresponding
bijections between sets of colorings; Corollary~7.2 establishes invariance of the coloring count. These are results about equivalence of immersed surface-links,
not about arbitrary link homotopies.

Marked-graph presentations of immersed surface-links and the associated
isotopy moves are described in
\cite[Definition~2.1 and Theorems~2.2 and~3.3]{KKKL18}.
A generic link homotopy is composed of isotopies, finger moves and Whitney
moves between sheets of a single component, and cusp homotopies
\cite[Proposition~3.2]{Stirling23}. Finger moves between different
components are excluded, since they create intersections of distinct
components, and every Whitney disk is disjoint from the other components.
The corresponding cut-diagram move theorem, with topological and
self-singular moves, is \cite[Theorem~3.12 and Figure~5]{AMYKirk23}.
The marked-graph isotopy results alone therefore do not establish
link-homotopy invariance. For finite quasi-trivial quandles, the
appropriate link-homotopy results are
\cite[Theorem~A, Corollary~2.4 and Theorems~B--C]{Mar26}.
The recovery and factorization formulas below also identify the values of our state-sums with reductions of the Kirk
polynomials.

In a conjugation quandle, with operation $a*b=b^{-1}ab$, admissibility is equivalent to commutativity of $a$ and $b$. This reflects the meridional commutativity relation of a finger move, as opposed to the meridional equality imposed by a coherent surface $1$-handle; see \cite[Section~1.1 and Lemma~2.1]{JabUnk26}. Our weights retain signed orbit information beyond the admissibility condition.

Let $C_*(X)$ be the normalized ordinary biquandle chain complex in the convention of \cite[Section~5.1]{Jab26}; generators with two equal consecutive entries are degenerate. For an admissible pair $(a,b)$, write $r_2(a,b)=(a,b)+(b,a)$. Let $R_2$ be generated by these symmetric pairs and $R_3$ by the sums $(a,b,c)+(b,a,c)$ and $(c,a,b)+(c,b,a)$, where $(a,b)$ is admissible and $c\in X$. Put $R_n=0$ otherwise. We use the quotient chain complex $\overline C_*(X)=C_*(X)/R_*$ of \cite[Proposition~5.1]{Jab26}. A \emph{singular three-cocycle} is an ordinary normalized three-cocycle
that annihilates $R_3$, or equivalently a three-cocycle on
$\overline C_*(X)$. In contrast, a singular two-cochain must annihilate
$R_2$. Thus an ordinary coboundary can be a singular three-cocycle
without being a singular coboundary.

With the upper-sheet operation trivial, the ordinary differential in
this convention specializes to
\begin{align*}
 \partial_2(a,b)&=(a)-(a*b),\\
 \partial_3(a,b,c)&=(a,c)-(a*b,c)
                    -(a,b)+(a*c,b*c).
\end{align*}
In particular, for an admissible pair $(a,b)$, the identities of
\cite[Proposition~5.1, pp.~26--27]{Jab26} specialize to
\begin{align*}
 \partial_2r_2(a,b)&=0,\\
 \partial_3\bigl((a,b,c)+(b,a,c)\bigr)
   &=r_2(a*c,b*c)-r_2(a,b),\\
 \partial_3\bigl((c,a,b)+(c,b,a)\bigr)
   &=0.
\end{align*}
Since each right translation $R_c$ is a quandle automorphism, the pair
$(a*c,b*c)$ is again admissible. These identities therefore show directly
that $R_*$ is a subcomplex of $C_*(X)$, so that $\overline C_*(X)$ is a
chain complex.

Thus, in the quandle specialization, the only potentially nontrivial
transport condition on a symmetric admissible-pair function arises
from the first type of three-dimensional relation.
For the triple chain we use the source-color ordering and the
orientation-induced triple-point sign of
\cite[Proposition~5.5, pp.~28--30]{Jab26};
the marked-point sign is the oriented four-dimensional intersection
sign, not a checkerboard sign assigned to a projected diagram.
For a colored diagram $(B,C)$, let $Z(B,C)\in C_3(X)$ denote its signed triple chain. Its image in $\overline C_3(X)$ is a cycle, and
\begin{equation}\label{eq:boundary}
 \partial Z(B,C)=-\sum_{p\in\Sing(L)}\epsilon_p r_2(a_p,b_p),
\end{equation}
where $a_p,b_p$ are the incoming colors. This is the boundary formula of \cite[Proposition~5.5, equation~(5.1)]{Jab26}. By \cite[Theorem~5.6]{Jab26}, the quotient homology class is invariant under ambient isotopy with corresponding colorings.

Let $A$ be an abelian group. An ordinary normalized two-cochain $h\colon C_2(X)\to A$ gives the ordinary coboundary $\delta h=h\circ\partial_3$. Write $h^\natural(a,b)=h(a,b)+h(b,a)$ for its symmetrization. By the identities displayed above, for an admissible pair $(a,b)$ and $c\in X$,
\begin{align*}
 (\delta h)\bigl((a,b,c)+(b,a,c)\bigr)
   &=h^\natural(a*c,b*c)-h^\natural(a,b),\\
 (\delta h)\bigl((c,a,b)+(c,b,a)\bigr)&=0.
\end{align*}
Hence $\delta h$ is a singular three-cocycle precisely when the restriction of $h^\natural$ to admissible pairs is invariant under simultaneous right translations; compare \cite[Proposition~5.1 and the discussion following Corollary~5.7]{Jab26}. For every normalized $h$, whether or not $\delta h$ is singular, \eqref{eq:boundary} gives
\begin{equation}\label{eq:coboundary}
 (\delta h)(Z(B,C))=h\bigl(\partial Z(B,C)\bigr)=-\sum_p\epsilon_p\bigl(h(a_p,b_p)+h(b_p,a_p)\bigr).
\end{equation}
This is \cite[Corollary~5.7]{Jab26}.

The geometric interpretation of ordinary quandle chains is due to
Carter, Kamada and Saito: the boundary of a generating rack chain
corresponds to the boundary of its colored crossing diagram, and a
closed colored abstract surface diagram represents a quandle
three-cycle \cite[Scholium~5.2 and Theorem~5.5(1a), arXiv version, pp.~19 and~22]{CKSGeo01}.
The classical state-sum for embedded surfaces is invariant under
Roseman moves and depends only on the ordinary cohomology class of
the cocycle \cite[Theorem~5.6 and Proposition~5.7, arXiv version, pp.~10 and~12]{CJKLS03};
see also \cite[Theorem~2.14 and Proposition~2.15, arXiv version, p.~10]{CJKS01}
and \cite[Lemma~9.3.1 and Theorem~9.3.2, pp.~161--164]{Kam17}.
In particular, every ordinary coboundary has zero total weight for
each coloring of an embedded closed surface.

The interpretation of the ordinary state-sum as a sum of Kronecker
pairings is given in \cite[Lemma~3.1, Definition~3.2 and Remark~3.3, arXiv version, p.~9]{CKSDiag01}.
In our singular setting the pairing is instead taken on the quotient
complex: if $\theta$ is a singular three-cocycle and $\overline Z$
is the image of the colored triple chain, then the contribution of the coloring is
$[\langle[\theta],[\overline Z]\rangle]$ in $\Z[A]$. This pairing is well defined because $\theta$ is a cocycle and $\overline Z$
is a cycle of $\overline C_*(X)$; its invariance under ambient isotopy with
corresponding colorings is \cite[Theorem~5.6, p.~30]{Jab26}.
Equation~\eqref{eq:boundary} records the extra endpoint terms at
genuine self-intersections, which are absent from ordinary closed
abstract surface diagrams. Thus the ordinary cohomology class may
vanish although the singular class and its evaluation do not.
No claim is made that the ordinary abstract-diagram realization
theorem realizes all classes of the singular quotient by immersed
surface-links.

We recall the following quandle specialization of the cochain
extension construction in \cite[Proposition~5.8 and Section~5.3,
equation~(5.2)]{Jab26}, with the sign chosen to agree with
\eqref{eq:kirk}.

\begin{lemma}[Realization of singular-pair weights]\label{lem:weights}
Let $X$ be a finite quandle and $A$ an abelian group. Let $\rho$ be an
$A$-valued function on the admissible pairs of $X$ that is symmetric,
vanishes on the diagonal, and is invariant under simultaneous right
translations. Then there is a normalized ordinary two-cochain $h$ such that
$\delta h$ is singular and, for every colored broken surface diagram $(B,C)$
of an immersed surface-link,
\[
 (\delta h)(Z(B,C))=\sum_p\epsilon_p\rho(a_p,b_p),
\]
where $p$ runs over the marked singular points of $B$.
\end{lemma}

\begin{proof}
Choose a total order on $X$ and set
\[
 h(a,b)=\begin{cases}
 -\rho(a,b),& (a,b)\text{ admissible and }a<b,\\
 0,&\text{otherwise}.
 \end{cases}
\]
Then $h$ vanishes on degenerate pairs, so it is normalized. Admissibility
is symmetric in the two entries. Hence, for an admissible pair $(a,b)$ with
$a\ne b$, exactly one of $(a,b)$ and $(b,a)$ has increasing entries, and the
symmetry of $\rho$ gives $h^\natural(a,b)=-\rho(a,b)$; for $a=b$ both sides
vanish. Thus $h^\natural=-\rho$ on all admissible pairs. This restriction is
invariant under simultaneous right translations, so $\delta h$ annihilates
$R_3$ by the identities preceding \eqref{eq:coboundary}; that is, $\delta h$
is a singular three-cocycle. Equation~\eqref{eq:coboundary} gives the
claimed signed evaluation. No division by two in $A$ is involved, and the
finiteness of $X$ is not used.

This is the cochain extension of \cite[Proposition~5.8 and Section~5.3,
equation~(5.2)]{Jab26}. Indeed, $R_1=0$, so every element of $R_2$ is a
cycle; $R_2$ is free on the elements $r_2(a,b)$ indexed by unordered
admissible off-diagonal pairs, because $r_2(a,a)=2(a,a)$ is degenerate; and
$\partial_3(R_3)$ is spanned by the differences $r_2(a*c,b*c)-r_2(a,b)$.
Hence $H_2(R_*)$ is free abelian on the orbits of unordered admissible
off-diagonal pairs under simultaneous right translations, and the
restriction of $h$ to $R_2$ induces the homomorphism $H_2(R_*)\to A$ that
sends the orbit of $\{a,b\}$ to $-\rho(a,b)$.
\end{proof}

The resulting singular cohomology class is independent of the choice of
extension. If $h'$ is another normalized two-cochain whose
symmetrization equals $-\rho$ on admissible pairs, then $h-h'$
annihilates $R_2$ and hence descends to a two-cochain on
$\overline C_*(X)$, and $\delta h-\delta h'$ is a singular coboundary.
This is the independence statement of \cite[Section~5.3,
following equation~(5.2)]{Jab26}. In particular, a nonzero evaluation
on a quotient cycle certifies a nonzero singular cohomology class,
although the ordinary class is zero.

For a quasi-trivial target, weights defined only on admissible pairs
may be extended by zero to the other pairs. Admissibility is invariant
under interchange and simultaneous inner automorphisms, so this
extension satisfies the hypotheses of
\cite[Definition~2.6 and Theorem~C]{Mar26}. For each coloring, the
ordinary-coboundary evaluation is the sum of the signed singularity
weights on the individual components. In particular, it is the
sum of the entries of the \emph{joint} componentwise weight vector
for that coloring, not a sum over independently chosen componentwise
multisets. Theorem~C establishes invariance of each componentwise
singularity invariant; its proof preserves the per-coloring weights
under the local coloring correspondences. For ordered components,
these correspondences also preserve the orbit assignment, since
the colors on each component belong to a single inner orbit and agree outside the neighborhood of the move. The same argument applies when the colorings are restricted to prescribed inner orbits. For the cyclic targets we
will give the stronger explicit evaluation formula in
Proposition~\ref{prop:recovery}.

\begin{definition}[State-sums]\label{def:statesum}
Let $X$ be a finite quandle, $A$ an abelian group and $\theta$ a singular
three-cocycle with values in $A$. Let $B$ be a broken surface diagram, given
by a generic projection, of an ordered spherical link map with $r$
components, and let $\Col_X(B)$ denote its set of $X$-colorings. The
\emph{unrestricted state-sum} is
\[
 \Phi_\theta(B)=\sum_{C\in\Col_X(B)}[\theta(Z(B,C))]\in\Z[A].
\]
For an ordered tuple $\mathbf O=(O_1,\ldots,O_r)$ of inner orbits of $X$,
the \emph{restricted state-sum} $\Phi_{\theta,\mathbf O}(B)$ is the same sum
taken over the colorings whose colors on the $i$th component lie in $O_i$
for every $i$. Since all colors on a connected source component lie in one
inner orbit, $\Phi_\theta(B)$ is the sum of the restricted state-sums over
all such tuples. When $\theta=\delta h$ is obtained from a weight $\rho$ as
in Lemma~\ref{lem:weights}, the \emph{componentwise} state-sum on the $i$th
component replaces $\theta(Z(B,C))$ by
$\sum_{p\in\Sing(F_i)}\epsilon_p\rho(a_p,b_p)$.
\end{definition}

A priori these sums depend on the diagram $B$. For singular ordinary
coboundaries on finite quasi-trivial targets and two-component spherical
link maps, Theorem~\ref{thm:new-factor} expresses the evaluation of every
coloring in terms of the Kirk polynomials, so these sums depend only on the
link-homotopy class. For more components and other sources, invariance
follows from \cite[Theorem~C]{Mar26} as explained above, or from the
explicit formulas of Sections~\ref{sec:new-general}
and~\ref{sec:nonabelian}. No general invariance claim is made here for singular three-cocycles that
are not ordinary coboundaries; see the scope of \cite[Theorem~B]{Mar26}. For example, the
sums $\Phi_{m,1}$ and $\Phi_{m,2}$ of Section~\ref{sec:construction} are the
restricted state-sums of $\psi_m$ for $\mathbf O=(\Z/m,\{b\})$ and
$\mathbf O=(\{b\},\Z/m)$.

\section{Cyclic targets and the recovery formula}\label{sec:construction}
\subsection{The target and its cocycle}
For $m\geq2$, define $X_m=(\Z/m)\sqcup\{b\}$, with the operation
\begin{equation}\label{eq:quandle}
 s*t=\begin{cases}s+1,&s\in\Z/m,\ t=b,\\s,&\text{otherwise.}\end{cases}
\end{equation}
The symbol $b$ denotes an element outside $\Z/m$. The underlying target is the known two-orbit quandle $Q_{m,1}$ in the family of Eisermann \cite[Example~1.3 in arXiv:math/0612459v3]{Eis14}; see also \cite[Section~6.3, two-orbit case]{Darne26} and \cite[Sections~2--5]{LebMort21}. The three-element member $X_2$ is the nontrivial disconnected quandle in the three-element classification recalled in \cite[Section~3.2, arXiv version, p.~11]{CJKS01}. In particular, $X_2$ is exactly Mar\v{c}i\v{c}'s target in \cite[Proposition~4.2, Table~2, p.~20]{Mar26}, whose element $\varepsilon$ plays the role of $b$. The contribution of this construction is the choice of integral orbit weights and their ordinary-coboundary realization, not the underlying quandle. Right translations by cyclic elements are identity maps, and $R_b$ is a cyclic permutation of $\Z/m$ that fixes $b$. They commute, and $R_{s*t}=R_s$, so the self-distributivity identity follows. Idempotence and right invertibility follow directly from the definition. The inner orbits are exactly $\Z/m$ and $\{b\}$, each carrying the trivial operation. Thus $X_m$ is quasi-trivial. The admissible pairs are exactly the pairs within one orbit: a cyclic element acted on by $b$ is not fixed, since $m\geq2$.

Define a function $\rho_m$ on $X_m^2$ by
\begin{equation}\label{eq:rho}
 \rho_m(s,t)=\begin{cases}
 q_m(x^{t-s}+x^{s-t}-2),&s,t\in\Z/m,\\
 0,&\text{otherwise.}
 \end{cases}
\end{equation}
The value in $A_m$ is independent of the choice of integer lifts of $s$ and $t$. The weight is symmetric, vanishes on the diagonal and is invariant under $\Inn(X_m)$ acting simultaneously on both entries. For cyclic pairs, this follows from the invariance of their difference under translation; all other pairs have weight zero and their types are preserved. In particular, this function satisfies all three weight conditions of \cite[Definition~2.6, p.~14]{Mar26}.

Take the order $0<1<\cdots<m-1<b$ and let $h_m$ be the two-cochain constructed in the proof of Lemma~\ref{lem:weights}: $h_m(s,t)=-\rho_m(s,t)$ for $0\leq s<t\leq m-1$, and $h_m$ vanishes on all other nondegenerate pairs. The cocycle used throughout is
\[
 \psi_m=\delta h_m\colon C_3(X_m)\longrightarrow A_m.
\]
It is both an ordinary coboundary and a singular three-cocycle. Its evaluation is the signed sum of \eqref{eq:rho} over the singular points. This is also a cocycle satisfying the hypotheses of \cite[Theorem~B]{Mar26}, since every pair of colors in a common orbit is admissible. The corresponding signed sums over each component use the weights of \cite[Definition~2.6]{Mar26}, and the unrestricted componentwise multisets are instances of \cite[Theorem~C]{Mar26}. The equality established below is stronger than the assertion that these sums are invariant.

\subsection{Color transport and linking numbers}
The next lemma extends the modulo-two transport argument in the proof
of \cite[Proposition~4.2, pp.~20--22]{Mar26} to arbitrary cyclic
moduli. We use a swept three-chain to identify the signed undercrossing
count with the linking number directly on the source sphere.
\begin{lemma}\label{lem:transport}
Suppose that the colors on $F_i$ lie in $\Z/m$ and those on $F_j$, where $j\ne i$, lie in $\{b\}$. Every initial cyclic color on a fixed regular source semi-sheet extends uniquely to a coloring of the entire diagram, so there are exactly $m$ such colorings. At any $p\in\Sing(F_i)$, the two incident colors $a_p,b_p\in\Z/m$ satisfy
\[
 b_p-a_p\equiv\pm k_p\pmod m.
\]
Here $b_p$ denotes a cyclic color; it should not be confused with the singleton color $b$.
\end{lemma}
\begin{proof}
The color on $F_j$ must be $b$. On the source of $F_i$, a generic
path changes the cyclic color only when it crosses a lower-decker
arc under a sheet of $F_j$. Such crossings contribute signed units
according to the quandle coorientation convention. Let $I(\gamma)$
be the corresponding signed integer count along a generic source
path $\gamma$ with regular endpoints. This count is additive under
concatenation and changes sign under reversal.

We relate the count along paths with closed images to the linking number. Write
$e_4$ for the positive projection-height direction in the chosen
four-space chart. For a closed image path $\alpha=f_i\circ\gamma$,
choose a compact singular two-chain $D$ in $\R^4$ with
$\partial D=\alpha$, in general position relative to $f_j$. The source path may have distinct endpoints, provided that $\alpha$ is closed. Take $T>0$ large enough that $F_j-Te_4$ lies below every
point of $D$ and $\alpha$. Give the swept three-chain $W_T$,
parametrized by
\[
 S_j^2\times[0,T]\longrightarrow\R^4,
 \qquad (y,t)\longmapsto f_j(y)-te_4,
\]
the orientation for which
\[
 \partial W_T=(f_j)_*[S_j^2]-(f_j-Te_4)_*[S_j^2].
\]
Intersections with $W_T$ are counted with multiplicity on its parametrizing manifold. For a generic path avoiding projected exceptional
points in its interior, intersections with $W_T$ occur precisely at
undercrossings of sheets of $F_j$. At a regular projected sheet the
coorientation normal in $\R^3$ is also a normal to the tangent
three-plane of the swept sheet in $\R^4$. Its sign relative to the
intersection orientation is constant by the fixed orientation
convention for the sweep. Thus the quandle increment and the intersection
sign agree up to a single overall sign, independent of the sheet and
of the path.

The intersection-boundary formula and the choice of $T$ now give
\[
 \alpha\cdot W_T
 =\pm D\cdot\partial W_T
 =\pm D\cdot(f_j)_*[S_j^2]
 =\pm\lk(\alpha,F_j).
\]
Here the signs are fixed by the intersection convention and are not chosen
case by case.
This is the usual intersection-number definition of the linking number;
under Alexander duality \cite[Corollary~3.45]{Hatcher02} it computes the
class of $\alpha$ in $H_1(S^4\setminus F_j;\Z)\cong\Z$, as in
Section~\ref{sec:prelim}.
Hence there is
one fixed $\eta\in\{1,-1\}$ such that
$I(\gamma)=\eta\lk(\alpha,F_j)$ whenever the image path is closed.

If $\gamma$ is a loop on the source sphere, its image is
null-homotopic in $S^4\setminus F_j$, since $f_i$ maps the entire
sphere into this complement. Its signed count is therefore zero.
Hence any two paths on the source with the same regular endpoints
have the same count: apply this observation to the concatenation of one of them with the reverse of the other. Starting with an arbitrary cyclic color $s_0$
on a fixed regular source semi-sheet, assign to each regular point
reached by a path $\gamma$ the color $s_0+I(\gamma)$ modulo $m$.
This is independent of the choice of path and locally constant on
semi-sheets. It satisfies the double-curve relations: the only
nonidentity right translation is $R_b$, applied in the appropriate
signed direction at an undercrossing with $F_j$. Self-crossings
produce the identity operation on either component. The branch-point and triple-point conditions follow from these local crossing relations
and the path independence just established. At a genuine singular
point the colors of the two local branches are in a common trivial
inner orbit, so their pair is admissible and the coloring extends
across the mark. Conversely, every coloring with this orbit
assignment has exactly the indicated increments along generic
paths and hence is uniquely determined by $s_0$. There are exactly
$m$ such colorings.

Finally, let $u,v$ be the preimages of $p\in\Sing(F_i)$. A generic
projection ensures that no sheet of $F_j$ projects through the mark.
Hence there are small neighborhoods of $u$ and $v$ on which cyclic
colors are unchanged even across self-decker arcs. A path from $u$
to $v$ may be taken generic away from its endpoints; its signed count
is computed by the same swept-chain argument, with no endpoint
contribution from $F_j$. Its image is the closed loop defining $k_p$.
It follows that the difference of the two incident colors is
$\eta k_p$ modulo $m$ for the chosen ordering of the preimages.
Interchanging the ordering negates the difference. This proves the
stated congruence.
\end{proof}

\subsection{Evaluation of the state-sum}
For $i=1,2$, let $\Col_{m,i}(B)$ be the set of colorings of Lemma~\ref{lem:transport}. Define
\[
 \Phi_{m,i}(B)=\sum_{C\in\Col_{m,i}(B)}[\psi_m(Z(B,C))]\in\Z[A_m].
\]
\begin{proposition}\label{prop:recovery}
For every $C\in\Col_{m,i}(B)$,
\begin{equation}\label{eq:mainidentity}
 \psi_m(Z(B,C))=q_m(\sigma_i(L)).
\end{equation}
In particular, $\Phi_{m,i}(L)=m[q_m(\sigma_i(L))]$, and this state-sum is independent of the choice of diagram and generic representative within the link-homotopy class.
\end{proposition}
\begin{proof}
Apply Lemma~\ref{lem:weights}. The singular points of the singleton-colored component have diagonal pairs and contribute zero. For $p\in\Sing(F_i)$, Lemma~\ref{lem:transport} identifies the color difference with $\pm k_p$ modulo $m$. The symmetry in \eqref{eq:rho} eliminates this ambiguity. Consequently
\begin{align*}
 \psi_m(Z(B,C))
 &=\sum_{p\in\Sing(F_i)}\epsilon_p\rho_m(a_p,b_p)\\
 &=q_m\left(\sum_{p\in\Sing(F_i)}\epsilon_p(x^{k_p}+x^{-k_p}-2)\right)\\
 &=q_m(\sigma_i(L)),
\end{align*}
by \eqref{eq:kirk}. By
Lemma~\ref{lem:transport}, there are $m$ colorings. The Kirk polynomials are link-homotopy
invariants \cite{Kirk88}, so the right-hand side of
\eqref{eq:mainidentity}, and hence $\Phi_{m,i}$, depends only on the
link-homotopy class. No diagrammatic move theorem is used.
\end{proof}

\begin{corollary}\label{cor:nontrivial}
Suppose that $q_m(\sigma_i(L))\ne0$ for some $i\in\{1,2\}$. Then $[\psi_m]$ is nonzero in the cohomology of $\operatorname{Hom}(\overline C_*(X_m),A_m)$, and every coloring in $\Col_{m,i}(B)$, for this index $i$, gives a quotient homology class with nonzero connecting obstruction.
\end{corollary}
\begin{proof}
Let $\overline Z(B,C)$ denote the image of $Z(B,C)$ in the
quotient complex. By \eqref{eq:boundary}, this is a cycle.
The nonzero evaluation in Proposition~\ref{prop:recovery}
implies that $[\psi_m]\ne0$ in the singular cohomology, since
a quotient coboundary evaluates trivially on every quotient
cycle.

For the second assertion, write
$O=H_2(R_*)$, the free abelian group on the orbits of unordered
off-diagonal admissible pairs (with orbit basis element
$[\{a,b\}]_{\mathrm{orb}}$), as in
\cite[Proposition~5.8, p.~31]{Jab26}. Define
$\lambda_m\colon O\to A_m$ by
\[
 \lambda_m([\{a,b\}]_{\mathrm{orb}})=-\rho_m(a,b).
\]
This is well defined by symmetry and invariance under
simultaneous right translations. The short exact sequence
$0\to R_*\to C_*\to\overline C_*\to0$ induces the connecting
homomorphism $\partial_s:H_3(\overline C_*)\to H_2(R_*)$, obtained by
taking the boundary of a lifted cycle
\cite[Theorem~2.16, p.~117]{Hatcher02}; its application to these
colored chains is already given in \cite[Proposition~5.8]{Jab26}.
Since $h_m|_{R_2}$ induces $\lambda_m$ on $H_2(R_*)$,
the evaluation identity is
\[
 \psi_m(Z(B,C))
  =\lambda_m\bigl(\partial_s[\overline Z(B,C)]\bigr).
\]
By Proposition~\ref{prop:recovery}, the left-hand side is
$q_m(\sigma_i(L))$, which is nonzero for every coloring
in $\Col_{m,i}(B)$ under the hypothesis. Hence the
connecting class of each such coloring is nonzero.
\end{proof}

\section{Orbit coefficients and classification}\label{sec:recovery}
\subsection{The singular-pair orbit group for the cyclic target}
For $1\leq d\leq \lfloor m/2\rfloor$, denote by $E_d$ the orbit of the unordered pair $\{0,d\}$ under simultaneous right translations. The admissible off-diagonal pairs have both entries in $\Z/m$, and the orbits just defined exhaust the possibilities: translation preserves the difference up to sign, and two pairs with the same difference up to sign differ by a translation. Let
\[
 O_m=\bigoplus_{d=1}^{\lfloor m/2\rfloor}\Z E_d.
\]
By \cite[Proposition~5.8]{Jab26}, this is the group $H_2(R_*)$ for $X_m$. For an integer $k$, write $d_m(k)=\min(r,m-r)$, where $r\in\{0,\ldots,m-1\}$ is its residue modulo $m$. For each component, let
\[
 n_{m,i,d}(L)=\sum_{\substack{p\in\Sing(F_i)\\d_m(k_p)=d}}\epsilon_p.
\]
The diagonal class corresponding to $d=0$ is not included. Since $d_m(-k)=d_m(k)$, the integer $n_{m,i,d}(L)$ is independent of the orderings of the preimages used to define the integers $k_p$; its independence of the generic representative is proved in Proposition~\ref{prop:orbit}.
\begin{proposition}\label{prop:orbit}
For every $C\in\Col_{m,i}(B)$, the connecting class is
\[
 \partial_s[\overline Z(B,C)]=-\sum_{d=1}^{\lfloor m/2\rfloor}n_{m,i,d}(L)E_d.
\]
The map $T_m\colon O_m\to A_m$ sending $E_d$ to $q_m(x^d+x^{-d}-2)$ is injective, and
\[
 T_m\bigl(\partial_s[\overline Z(B,C)]\bigr)=-q_m(\sigma_i(L)).
\]
Consequently, the connecting class and $q_m(\sigma_i(L))$ determine each other. Explicitly, for $1\leq d<m/2$, the integer $n_{m,i,d}(L)$ is the coefficient of $x^d$ in $q_m(\sigma_i(L))$, and for even $m$, the integer $n_{m,i,m/2}(L)$ is half the coefficient of $x^{m/2}$. In particular, $n_{m,i,d}(L)$ does not depend on the generic representative and is a link-homotopy invariant.
\end{proposition}
\begin{proof}
The connecting class is represented by the boundary of a lift, that is, by $\partial Z(B,C)=-\sum_{p\in\Sing(L)}\epsilon_p r_2(a_p,b_p)$ (see \eqref{eq:boundary}). At a double point of the singleton-colored component, and at $p\in\Sing(F_i)$ with $k_p\equiv0\pmod m$, the two incident colors coincide by Lemma~\ref{lem:transport}; then $r_2(a_p,a_p)=2(a_p,a_p)$ is degenerate and vanishes in the normalized complex. For the remaining $p\in\Sing(F_i)$, Lemma~\ref{lem:transport} shows that the unordered pair $\{a_p,b_p\}$ lies in the orbit $E_{d_m(k_p)}$. Grouping the terms by orbits gives the displayed formula; compare \cite[Proposition~5.8]{Jab26}.

The additive group $A_m$ is free on the classes of $1,x,\ldots,x^{m-1}$. For $1\leq e<m/2$, we have $T_m(E_e)=x^e+x^{m-e}-2$ with $m-e>m/2$, and for even $m$, we have $T_m(E_{m/2})=2x^{m/2}-2$. Hence, for $1\leq d<m/2$, the coefficient of $x^d$ in $T_m(\sum_e v_eE_e)$ is $v_d$, and, if $m$ is even, the coefficient of $x^{m/2}$ is $2v_{m/2}$. These coefficients determine the integers $v_d$, which proves injectivity, including the case of the antipodal residue.

Since $q_m(x^k+x^{-k}-2)$ equals $T_m(E_{d_m(k)})$ if $d_m(k)\geq1$ and vanishes if $d_m(k)=0$, equation \eqref{eq:kirk} gives
\[
 q_m(\sigma_i(L))=\sum_{d=1}^{\lfloor m/2\rfloor}n_{m,i,d}(L)\,T_m(E_d).
\]
Comparing with the first assertion proves the displayed identity, in agreement with \eqref{eq:mainidentity}. The coefficient description follows from the preceding paragraph with $v_d=n_{m,i,d}(L)$. Invariance follows from Proposition~\ref{prop:recovery}.
\end{proof}

Thus the particular $A_m$-valued cocycle $\psi_m$ retains all the information in the connecting obstruction for $X_m$, not necessarily the entire singular homology class. For even $m$, the middle coefficient in the image is always even. Alternatively, one can work with an integer-valued cocycle for each $d$, taking its weight to be the indicator of the orbit $E_d$; its evaluation is $n_{m,i,d}(L)$. This provides an alternative to group-ring-valued coefficients without losing information.

\subsection{Unrestricted state-sums}
\begin{proposition}\label{prop:full}
Let $\Phi_m$ denote the state-sum of $\psi_m$ over all $X_m$-colorings. Then
\[
 \Phi_m(L)=(m^2+1)[0]+m[q_m(\sigma_1(L))]+m[q_m(\sigma_2(L))].
\]
\end{proposition}
\begin{proof}
The colors on every component lie in a single inner orbit, since color changes along a path on the source are right translations or their inverses. If both components are colored in the cyclic orbit, all operations between their colors are trivial. Each component therefore has a constant color, which can be chosen independently of the color on the other component; this gives $m^2$ colorings, all with zero singular weights. If both are colored in the singleton orbit, there is exactly one coloring, with evaluation zero. The other two orbit assignments are precisely those in Proposition~\ref{prop:recovery}. Adding these four contributions proves the formula, even when some of the displayed basis elements coincide.
\end{proof}

The unrestricted state-sum determines the unordered multiset of the two cyclic Kirk reductions: subtract the known contribution $(m^2+1)[0]$ and divide all remaining multiplicities by $m$. However, it need not determine the ordered pair. Indeed, let $L^\tau$ denote $L$ with its two components interchanged, so that $\sigma_1(L^\tau)=\sigma_2(L)$ and $\sigma_2(L^\tau)=\sigma_1(L)$. Proposition~\ref{prop:full} gives $\Phi_m(L^\tau)=\Phi_m(L)$ for every $m$, whereas $\Phi_{m,1}(L^\tau)=\Phi_{m,2}(L)$. For the Fenn--Rolfsen link map of Section~\ref{sec:example}, whose ordered Kirk pair is $(2-x-x^{-1},\,x+x^{-1}-2)$, the ordered link maps $\FR$ and $\FR^\tau$ are not link-homotopic, and for every $m\geq2$
\[
 \Phi_{m,1}(\FR)=m[z_m]\neq m[-z_m]=\Phi_{m,1}(\FR^\tau),
 \qquad z_m=q_m(2-x-x^{-1}),
\]
because $z_m\neq0$ in the torsion-free group $A_m$. The restricted sums therefore retain the component order, and they are the invariants used for the classification below.

Here and below, the subtraction of multiplicities is performed in the
free abelian group underlying $\Z[A_m]$, before dividing the integer
multiplicities by $m$. In particular, no division in $A_m$ is involved.
The two reductions need not be distinct or nonzero.

In fact, the unrestricted family over any unbounded set of moduli
recovers precisely the unordered multiset of the two integral Kirk
polynomials. To see the converse to the immediate implication from
Proposition~\ref{prop:full}, suppose that two link maps have the same
unrestricted sums for every modulus in an unbounded set. Choose a
common support interval $[-K,K]$ for all four polynomials and a
modulus $m>2K$ in the set. Reduction modulo $x^m-1$ is injective on
Laurent polynomials supported in that interval, because their
exponents have pairwise distinct residues. Equality of the two
unordered multisets of reductions therefore implies equality of the
unordered multisets of integral polynomials. By the classification
in \cite[Theorem~1.3]{ST19}, the unrestricted family is consequently
complete for link homotopy when interchange of the two components is
allowed, but not for ordered link homotopy.

\subsection{Reconstruction and finite truncation}
\begin{lemma}\label{lem:inject}
If $M\subset\{2,3,\ldots\}$ is unbounded, the map
\[
 \Lam\longrightarrow\prod_{m\in M} A_m,\qquad P\longmapsto(q_m(P))_{m\in M}
\]
is injective. If $P,Q$ have support in $[-K,K]$ and $m>2K$, then $q_m(P)=q_m(Q)$ implies $P=Q$.
\end{lemma}
\begin{proof}
If $P\ne Q$, choose $m$ greater than the difference of the largest and smallest exponents of $P-Q$. The nonzero terms of $P-Q$ then have distinct residues modulo $m$, so they cannot cancel in $A_m$. The first assertion follows from the unboundedness of $M$, and the second from the support bound.
\end{proof}

\begin{corollary}[Complete invariant]\label{cor:classification}
For any unbounded $M\subset\{2,3,\ldots\}$, two ordered spherical link maps are link-homotopic if and only if their values of $\Phi_{m,i}$ agree for each $m\in M$ and $i=1,2$. In particular, the sequence of moduli $m=2^r$ with $r\geq1$ suffices.
\end{corollary}
\begin{proof}
By Proposition~\ref{prop:recovery}, equality of the restricted sums is equivalent to equality of the corresponding cyclic reductions: the basis elements of $\Z[A_m]$ are linearly independent. Lemma~\ref{lem:inject} then gives equality of the ordered pairs of Kirk polynomials. Apply the classification of \cite[Theorems~1.2 and~1.3, p.~672]{ST19}. The converse follows from their link-homotopy invariance.
\end{proof}

This proves Theorem~\ref{thm:main}. If $m\mid n$, the quotient map $A_n\to A_m$ sends the normalized restricted weight $q_n(\sigma_i)$ to $q_m(\sigma_i)$. In particular, the dyadic sequence in Corollary~\ref{cor:classification} is compatible under reduction.

\begin{corollary}[A sufficient modulus for reconstruction]\label{cor:bound}
Suppose that a generic representative has $|k_p|\leq K$ at all double points. Then a single modulus $m\geq2$ with $m>2K$ recovers both Kirk polynomials within that support bound. The same modulus distinguishes this link map from any other with the same bound whenever their ordered Kirk invariants differ. If one assumes only that the Kirk polynomials are supported in $[-K,K]$, with $K\geq1$, then the sharp single modulus is $m=2K$ (Corollary~\ref{cor:new-single}); since the pointwise bound implies this support bound, $m\geq2K$ also suffices here. We do not claim that $m=2K$ is optimal under the pointwise hypothesis, because the sharpness examples of Section~\ref{sec:sharp} are realized through Kirk's image theorem, without control of the loop labels. The strict inequality $m>2K$ permits the elementary argument based on distinct residues, which applies to arbitrary Laurent polynomials.
\end{corollary}
\begin{proof}
Equation~\eqref{eq:kirk} bounds the support, and Lemma~\ref{lem:inject} shows that all exponents in $[-K,K]$ have distinct residues. Reading the coefficients in those residues reconstructs the polynomials.
\end{proof}

The support bound is an additional hypothesis; a single cyclic reduction does not give a universal certificate of the full polynomial without such information. In fact, no fixed finite collection of the present cyclic targets gives a complete invariant.

\begin{proposition}\label{prop:finite}
For every finite, nonempty set $M\subset\{2,3,\ldots\}$, there exists a spherical link map not link-homotopic to the unlink whose restricted and unrestricted state-sums agree with those of the unlink for all $m\in M$.
\end{proposition}
\begin{proof}
Let $N$ be the least common multiple of the elements of $M$ and put $P_N=x^N+x^{-N}-2$. It is the image of $t^N-1$ under the isomorphism of Section~\ref{sec:prelim}, so it is a nonzero element of $z\Z[z]$. The pair $(P_N,-P_N)$ has sum zero and therefore belongs to the subgroup \eqref{eq:image}. By \cite[Theorem~1.3, p.~672]{ST19}, it is the ordered Kirk pair of a spherical link map $L$, and $L$ is not link-homotopic to the unlink because its Kirk invariant is nonzero. For every $m\in M$ we have $m\mid N$, so $x^N\equiv1$ modulo $x^m-1$ and both reductions $q_m(\sigma_i(L))$ vanish. Propositions~\ref{prop:recovery} and~\ref{prop:full} then give $\Phi_{m,i}(L)=m[0]$ and $\Phi_m(L)=(m+1)^2[0]$, which are the values for the unlink.
\end{proof}

The example above has degree $N$ in $z$. Theorem~\ref{thm:new-sharp} below shows that the least possible degree of such an example is $D_M$, attained by the pair $(F_M,-F_M)$.

This proposition concerns the cyclic family. Theorem~\ref{thm:new-factor} and Corollary~\ref{cor:new-size} extend the obstruction to every fixed bound on the size of quasi-trivial targets used for singularity weights and singular ordinary coboundaries. No such assertion is made for arbitrary quandle cocycles or arbitrary non-quasi-trivial targets.

\section{The Fenn--Rolfsen link and the nine-element state-sum}\label{sec:example}
\subsection{Cyclic state-sums}
On p.~1784 of \cite{HKM25}, Hughes, Kim and Miller compute the polynomial
\[
 \sigma_1(\FR)=2-x-x^{-1}.
\]
Their signed pushoff intersections have two contributions at exponent zero
and negative contributions at exponents $1$ and $-1$ (see Figures~38--40
and the table on p.~1784). The second polynomial is the negative of the
first, as stated in \cite[Section~4.1, p.~1783]{HKM25}. In the convention
of \cite[Section~1.A, Figure~1.1 and the formulas following it]{ST19},
with these locators referring to the published version,
$\sigma_2(\FR)=2-x-x^{-1}$ and $\sigma_1(\FR)=x+x^{-1}-2$.
The first arXiv version (v1) is organized differently and states the
relation in \eqref{eq:image} with the difference map; the second arXiv
version (v2) agrees with the published one (Section~\ref{sec:prelim}).
Only the published sign is compatible with these values: their sum
vanishes, whereas their difference is $\pm2(2-x-x^{-1})\notin z^2\Z[z]$.
Throughout this example we use the component order of \cite{HKM25},
which is opposite to that of \cite{ST19}. The sign difference between the two polynomials
comes from the opposite signs of the self-intersections, not from
reversing a source-sphere orientation, which leaves \eqref{eq:kirk}
unchanged.

An independent cross-sectional computation is given in
\cite[Section~5.1, Figure~7 and the formula on p.~17]{AMYKirk23}:
in their one-sided normalization the ordered pair is $(1-t,t-1)$.
The conversion of Section~\ref{sec:prelim} gives $(2-x-x^{-1},x+x^{-1}-2)$, which agrees
with the component order and signs used here.

Put $z_m=q_m(2-x-x^{-1})$. Theorem~\ref{thm:main} gives
\[
 \begin{gathered}
 \Phi_{m,1}(\FR)=m[z_m],\qquad \Phi_{m,2}(\FR)=m[-z_m],\\
 \Phi_m(\FR)=(m^2+1)[0]+m[z_m]+m[-z_m].
\end{gathered}
\]
For $m=2$, we have $z_2=2-2x$; for $m=3$, we have $z_3=2-x-x^2$. Both are nonzero. More generally, $z_m\ne0$ for every $m\geq2$, so, by Corollary~\ref{cor:nontrivial}, the singular cocycles $\psi_m$ have nonzero singular cohomology classes for every modulus. A single such target detects this link map, even though no fixed finite family detects all nontrivial spherical link maps. The four-element involutory target used in \cite[Example~7.3]{Jab23} is revisited in Example~\ref{ex:jab23-four}, where its unweighted coloring count is refined by independent orbit weights.

\begin{remark}[Computing the cyclic sums from a singular band diagram]
The existence of a singular banded unlink presentation is established in
\cite[Theorem~2.39, p.~1757]{HKM25}. The last paragraph of \cite[Section~4.1, p.~1784]{HKM25} gives a
computation of $\sigma_i$ from a generic small normal pushoff $F_i'$,
chosen disjoint from the other component and transverse to $F_i$.
Here a pushoff means the image of a perturbed immersion of the source;
it does not require a nowhere-zero normal section or a framing.
For each intersection $v\in F_i\cap F_i'$, use the local intersection
sign $s_v$ and the integer $\ell_v$ represented by the whiskered
intersection loop in the complement of the other component, using
parallel whiskers for the two immersions. Intersections are counted
with their source multiplicities, or equivalently after making the
pushoff sufficiently generic that each intersection has one preimage
on each source. This convention includes the normal Euler contribution
at exponent zero, as in Section~\ref{sec:prelim}. Consequently, without constructing a
triple-point movie, one may calculate our restricted state-sum as
\[
 \Phi_{m,i}(L)=m\left[\sum_{v\in F_i\cap F_i'}s_v x^{\ell_v\bmod m}\right]
 \quad\text{in }\Z[A_m],
\]
where the inner sum is taken in $A_m$. For the four intersections
in the table on p.~1784, the signed exponent pairs are
$(1,0),(-1,1),(-1,-1),(1,0)$, which give the value above even when
$m=2$ and the two nonzero exponents coincide modulo two. This is a computational
consequence of Theorem~\ref{thm:main}, not an additional move theorem.
The homotopy and regular-homotopy moves of
\cite[Corollary~2.41, pp.~1757--1758, Figure~15]{HKM25} concern
immersed surfaces; when they are used for link maps, one must additionally
maintain the disjointness of different components. Our invariance
argument uses link homotopy, not arbitrary homotopy of the union.
\end{remark}

\subsection{The Alexander quandle of order nine}
Theorem~5.11 of \cite{Jab26} exhibits an integer-valued ordinary coboundary with a nonzero singular class for the quandle $Q=\Z/9$ with operation $a*b=4a-3b$, regarded as a biquandle. The two-cochain used there is
\[
 h(a,b)=\begin{cases}1,&a,b\in\{0,3,6\},\ a<b,\\0,&\text{otherwise,}\end{cases}
\]
where the colors are represented by integers from zero to eight. Write $\psi=\delta h$. We now identify the state-sum of this cocycle for arbitrary spherical link maps. Set
\[
 D_i(L)=\sum_{\substack{p\in\Sing(F_i)\\k_p\not\equiv0\ (\mathrm{mod}\ 3)}}\epsilon_p.
\]
Then \eqref{eq:kirk} gives
\begin{equation}\label{eq:mod3}
 q_3(\sigma_i(L))=D_i(L)(x+x^2-2)\quad\text{in }A_3.
\end{equation}
In particular, $D_i(L)$ is determined by $q_3(\sigma_i(L))$, so it is a
link-homotopy invariant and does not depend on the generic
representative.

\begin{proposition}\label{prop:nine}
With coefficients in the infinite cyclic group generated by $u$, written multiplicatively as in \cite[Definition~4.3]{Jab26}, so that an integer $n$ stands for $n$ times the identity, the unrestricted state-sum of $\psi$ is
\[
 \Phi^B_\psi(L)=45+18u^{-D_1(L)}+18u^{-D_2(L)}.
\]
Its reduction to the cyclic group of order two is obtained by imposing $u^2=1$.
\end{proposition}
\begin{proof}
On the residue class $r$ modulo three, the right translation by an element of residue $s$ adds
$3(r-s)$ modulo nine. Thus the three residue classes are exactly
the inner orbits: operations within each class are trivial, and a
translation induced by an element in a different class is a three-cycle.
In particular, $Q$ is quasi-trivial. The symmetrization of $h$ is the
indicator of the unordered off-diagonal pairs in the residue-zero orbit,
as in the proof of \cite[Theorem~5.11]{Jab26}; hence $\delta h$ is singular
by the criterion preceding \eqref{eq:coboundary}.

Fix residues $(r,s)$ for the first and second components. The
quasi-trivial transport statement of
Lemma~\ref{lem:new-general-transport} below gives exactly nine
colorings for this assignment, one for each of the $3\cdot3$ choices
of initial colors. The induced right translations add $3(r-s)$ on the first component
and $3(s-r)$ on the second.
When $r=s$, both translations are trivial. Otherwise each has period
three. At a genuine self-intersection the difference of the two
transport exponents is $\pm k_p$ by that lemma. Hence the incident
colors are distinct precisely when $r\ne s$ and $3\nmid k_p$.
The sign ambiguity of the exponent does not affect this test.

With $u^n$ denoting the group-ring basis element for the integer $n$,
formula \eqref{eq:coboundary} gives the following contributions for the
nine residue assignments:
\[
\begin{array}{c|c|c}
\text{condition}&\text{number of assignments}&\text{weight per coloring}\\ \midrule
r=0,\ s\ne0&2&u^{-D_1(L)}\\
s=0,\ r\ne0&2&u^{-D_2(L)}\\
\text{all others}&5&1
\end{array}.
\]
Each row counts nine colorings per assignment, even if a displayed
exponent vanishes or if the two displayed exponents agree. Summing gives
the asserted expression, whose total multiplicity is $81$. Passing to
coefficients in $\Z/2$ is the group-ring homomorphism induced by
$\Z\to\Z/2$, so it amounts to imposing $u^2=1$.
\end{proof}

In the order of \cite{HKM25}, the values $D_1(\FR)$ and $D_2(\FR)$ are $-1$ and $1$, respectively. This agrees with the intersection signs in \cite[Section~4.2]{Jab26}: the singular point on the component colored by $c$ there has sign $-1$, and the other has sign $+1$, so the first component in the order of \cite{HKM25} is the one colored by $c$. Accordingly, the eighteen colorings with $\bar c=0\ne\bar d$ contribute $u^{-D_1(\FR)}=u$, as in the proof of \cite[Theorem~5.11]{Jab26}. Thus Proposition~\ref{prop:nine} recovers
\[
 \Phi^B_\psi(\FR)=45+18u+18u^{-1},\qquad
 \Phi^B_{\psi\bmod2}(\FR)=45+36u\quad(u^2=1),
\]
which are exactly the state-sums of \cite[Theorem~5.11]{Jab26}. The argument does not need the marked graph presentation of the Fenn--Rolfsen link. It explains the state-sum as a scalar specialization of the reduction modulo $x^3-1$ of the Kirk invariant rather than as an independent strengthening of the Kirk invariant. Table~\ref{tab:fr-comparison} summarizes these evaluations.

\begin{table}[htbp]
\centering
\small
\begin{tabular}{@{}lll@{}}
\toprule
Target & Restricted cyclic values & Unrestricted total state-sum\\
\midrule
$X_2$ (3 colors) & $2[z_2],\ 2[-z_2]$ & $5[0]+2[z_2]+2[-z_2]$\\
$X_3$ (4 colors) & $3[z_3],\ 3[-z_3]$ & $10[0]+3[z_3]+3[-z_3]$\\
$X_m$ ($m+1$ colors) & $m[z_m],\ m[-z_m]$ & $(m^2+1)[0]+m[z_m]+m[-z_m]$\\
$Q$ (9 colors, integral) & --- & $45+18u+18u^{-1}$\\
$Q$ (9 colors, modulo two) & --- & $45+36u$\\
\bottomrule
\end{tabular}
\caption{Comparison of state-sums for the Fenn--Rolfsen link, where $z_m=q_m(2-x-x^{-1})$. The last two rows refer to the scalar weights of Proposition~\ref{prop:nine}, not to the restricted cyclic state-sums.}
\label{tab:fr-comparison}
\end{table}

\subsection{Comparison with singularity invariants and the double linking number}
The double linking number was introduced by Fenn and Rolfsen \cite{FR86}.
Mar\v{c}i\v{c}'s quandle realization of that invariant is the modulo-two
precursor of the present construction.
For $m=2$, the only orbit of off-diagonal admissible pairs in $X_2$ consists of the pair $\{0,1\}$. Its weight under \eqref{eq:rho} is $2x-2$. Therefore
\[
 q_2(\sigma_i(L))=2(x-1)\sum_{k_p\text{ odd}}\epsilon_p.
\]
Reducing the integer coefficient of $2(x-1)$ modulo two gives the parity of the number of double points of the $i$th sphere whose double-point loops have odd linking number with the other sphere. This parity equals $\sum_{p\in\Sing(F_i)}k_p$ modulo two, which is the double linking number in the form of \cite[Definition~4.1, p.~19]{Mar26}; it is the invariant recovered by the singularity invariant in \cite[Proposition~4.2, pp.~20--22]{Mar26}. The division by two here means extracting the integer coefficient of the specified generator $2(x-1)$ in the free abelian group, not dividing in a group of exponent two.

Write $\delta_i\in\Z/2$ for the parity just described. The weight
obtained by sending the generator $2(x-1)$ of $q_2(z\Z[z])$ to $1\in\Z/2$
(and assigning zero to all other admissible pair types) is precisely
Mar\v{c}i\v{c}'s weight in \cite[Proposition~4.2, Table~2]{Mar26}.
The resulting unrestricted componentwise multiset, in additive
coefficient notation, is
\[
 7[0]+2[\delta_i]\in\Z[\Z/2].
\]
In particular, it is $9[0]$ for $\delta_i=0$ and $7[0]+2[1]$ for
$\delta_i=1$. The two colorings in the relevant orbit assignment, one
for each initial cyclic color, are counted separately. This recovers the classical double
linking number without identifying the two oriented components or
reducing the multiplicities of the state-sum modulo two.

More generally, the weights $\rho_m$ satisfy the three conditions in Definition~2.6 of \cite{Mar26}; the prescribed-orbit multiset of componentwise singularity sums consists of $m$ copies of the corresponding cyclic Kirk value. The ordinary-coboundary formula realizes each such value as a triple-chain evaluation, so this family of singularity invariants and the restricted state-sums carry the same information. More precisely, for the weight $\rho_m$ the unrestricted multiset of singularity sums on the $i$th component, written in group-ring notation, is
\[
 \Psi_{m,i}(L)=(m^2+m+1)[0]+m[q_m(\sigma_i(L))].
\]
Indeed, only the orbit assignment in which that component is cyclic-colored and the other is singleton-colored can contribute a nonzero weight to the $i$th component. Subtracting the known zero contribution recovers its cyclic reduction even when that reduction vanishes. Thus it is the unrestricted \emph{total} triple-chain state-sum, rather than the individual componentwise singularity multiset, that loses the ordering. The unrestricted sums for our targets have the additional contributions described in Proposition~\ref{prop:full}. This comparison does not require an infinite target, nor does it claim that arbitrary singularity invariants distinguish more than the Kirk invariant on spherical link maps.

\section{Universality of finite quasi-trivial singularity invariants}\label{sec:new-universal}

\subsection{Arbitrary quasi-trivial targets on two spheres}

The cyclic targets do more than recover Kirk's invariant. They control every singularity invariant with a finite
quasi-trivial quandle target in the two-component spherical case. The
following transport argument uses the classical identity for right
translations together with the vanishing of the first homology of the
source spheres.
The results of this section concern singularity weights in the sense of
\cite[Definition~2.6]{Mar26} and their realizations by ordinary
coboundaries, not arbitrary three-cocycles.

\begin{lemma}[Two-component transport]\label{lem:new-general-transport}
Let $X$ be a quasi-trivial quandle, not necessarily finite, and choose
one regular source semi-sheet on each component of a two-component
spherical link map. Evaluation at these semi-sheets gives a bijection
$\Col_X(B)\longrightarrow X^2$.
For initial colors $(a,b)$, the colors on the two components lie
in the following sets, respectively:
\[
 \{R_b^r(a):r\in\Z\},\qquad
 \{R_a^s(b):s\in\Z\}.
\]
At a self-intersection of the first component, the two colors have the
form $(R_b^r(a),R_b^{r\pm k_p}(a))$ for some $r\in\Z$, up to interchange, and on the
second component the analogous statement holds with $a$ and $b$
interchanged.
\end{lemma}
\begin{proof}
Write $O_a,O_b$ for the inner orbits of the initial colors. Using ordinary function composition, we obtain the following identity for right translations directly from right self-distributivity:
\[
 R_{g(y)}=gR_yg^{-1}\qquad(g\in\Inn(X)).
\]
Indeed, every right translation is a quandle automorphism, and for
any quandle automorphism $g$ one has
$g(R_y(x))=g(x*y)=g(x)*g(y)=R_{g(y)}(g(x))$.
This is the standard equivariance of the translation map; compare the
reduced-quandle formulation in \cite[Section~7.1, Definition~7.1 and
Remark~7.2]{Darne26}. Every right translation preserves every inner
orbit. If $c\in O_a$, quasi-triviality implies
$R_c|_{O_a}=\operatorname{id}_{O_a}$. Restricting the equivariance
identity to $O_a$ therefore gives, for either choice of sign,
\[
 R_{R_c^{\pm1}(y)}|_{O_a}=R_y|_{O_a}\qquad(c\in O_a).
\]
In any coloring, all colors on a connected source component
belong to the inner orbit of its initial color. Along a path on the second source component, self-decker arcs leave its color unchanged, and at a
mixed lower-decker arc the color changes from $y$ to $R_c^{\pm1}(y)$
with $c\in O_a$. The displayed identity therefore proves, by induction
along the path, that every color on the second component induces the
same permutation $R_b|_{O_a}$ on the first orbit. The analogous statement holds for $O_b$. This proves uniqueness of a coloring once
its initial colors are given: each color is obtained by applying the corresponding power of $R_b$ or $R_a$. If $O_a=O_b$, all these powers act trivially.

For existence, choose a point in each initial semi-sheet. For a regular
point $v$ on source component $i$, let $n_i(v)\in\Z$ be the signed
number of mixed lower-decker crossings of a generic path from the
chosen initial point to $v$. The swept-chain argument of
Lemma~\ref{lem:transport} identifies the count along a closed source
path with its linking number with the other component, up to the
fixed sign convention. That linking number is zero, since the source
sphere maps into the complement of the other component and has
trivial first homology. Thus $n_i(v)$ is an integer independent of the path, and it is constant on each semi-sheet.
At a regular point $v$ on the first or second source component, set the color equal to $R_b^{n_1(v)}(a)$ or $R_a^{n_2(v)}(b)$,
respectively. For $y=R_a^s(b)$, conjugation by $R_a^s$ shows that
$R_y|_{O_a}=R_b|_{O_a}$; the analogous assertion holds on the other
component. Consequently, the colors so constructed satisfy all mixed
crossing relations. Self-crossing relations and singular admissibility
follow from quasi-triviality. At a branch point all participating local sheets come from the same
component; the assigned colors agree across its self-decker arcs,
so the branch condition follows from idempotence. At an ordinary
triple point the incident double-curve equations are compatible by
right self-distributivity, which is the quandle coloring relation at
that local configuration. At genuine self-intersections the two
incoming colors are in the same inner orbit, so their two right
operations are trivial. Thus the assignment gives a coloring of the
entire singular broken surface diagram.
This establishes existence and the claimed bijection, without a
finiteness assumption on $X$.

Finally, for the two preimages of a double point $p$ on component $i$,
choose nearby regular germs and a path joining them, extended to the
preimages within the local sheet neighborhoods. Self-decker arcs do not
alter the transport; the image of the extended path is a closed loop in the
complement of the other component. The swept-chain calculation identifies
the difference of the integer counts with $\pm k_p$. It follows that
the incident colors have the asserted form. The ordering of the preimages
and the crossing convention account for the sign ambiguity.
\end{proof}

\begin{corollary}[Reduced quandle and counting invariants]\label{cor:new-free}
The reduced fundamental quandle of every two-component spherical link
map, with the two chosen semi-sheet generators distinguished, is the
free quasi-trivial quandle on two generators. In particular, there are exactly $|X|^2$ colorings by any finite quasi-trivial quandle $X$, regardless of
the link-homotopy class.
\end{corollary}
\begin{proof}
By the fundamental-quandle presentation and the universal reduced
quotient (\cite[Definitions~2.2--2.3 and the proof of Theorem~A]{Mar26};
\cite[Fact~7.3, p.~37 of arXiv:2205.02480v3]{Darne26}), homomorphisms
from the reduced fundamental quandle to a quasi-trivial quandle $X$
are precisely the diagram colorings by $X$. This correspondence also
holds for infinite targets: the extra self-intersection relations are
satisfied by quasi-triviality, and the defining reduced relations are
preserved by homomorphisms into a reduced quandle. The terms ``reduced'' and ``quasi-trivial'' are equivalent here, after adjusting the convention for left and right operations. Lemma~\ref{lem:new-general-transport} states
that evaluation at the two chosen semi-sheets is a bijection onto $X^2$
for every such $X$, naturally in $X$. This is the defining universal property of the free reduced quandle on two generators and proves
the assertion about the distinguished elements and the coloring count.
\end{proof}

This free object is already known. The reduced-quandle definition
is attributed to Hughes in \cite[Section~7.1, Definition~7.1]{Darne26},
and the general universal reduced quotient is Fact~7.3 there.
By \cite[Proposition~7.10 and Corollary~7.11]{Darne26}, the free reduced
quandle on two generators embeds in the reduced free group and is
$2$-nilpotent; it is therefore the free $2$-nilpotent quandle on two
generators, identified as $Q_{0,0}$ in
\cite[Section~6.3, pp.~34--35 of arXiv:2205.02480v3]{Darne26}.
Indeed, a $2$-nilpotent quandle is reduced: its inner automorphism group is abelian,
so right translations are constant along each orbit, and idempotence
then makes each orbit a trivial subquandle. Conversely, by \cite[Proposition~7.13]{Darne26}, finitely
generated reduced quandles are nilpotent of class at most the number
of their orbits. Our assertion identifies the reduced fundamental quandle of a two-component spherical
link map with that known free object. The group-theoretic analogue
follows from the reduced Chen--Milnor presentation in
\cite[Theorem~4.7, p.~25]{AMYMilnor23}, since the spheres have no
nontrivial source loop-longitudes; the group presentation alone,
without an appropriate quandle identification, is not a proof of the
present assertion.

\begin{remark}[An infinite universal target]\label{rem:new-infinite}
An explicit model of this free object is the two-orbit quandle
$Q_{0,0}$ of \cite[Example~1.3 in arXiv:math/0612459v3]{Eis14}, also
identified as the free two-generator $2$-nilpotent quandle in
\cite[Section~6.3, two-orbit case]{Darne26}. In our notation it is
$U=(\{1\}\times\Z)\sqcup(\{2\}\times\Z)$ with
\[
 (i,r)*(j,s)=\begin{cases}(i,r),&i=j,\\(i,r+1),&i\ne j.\end{cases}
\]
For the Fenn--Rolfsen link map the fundamental quandle is isomorphic to $U$ even before reduction: in the normal form $c_i,d_j$ following \cite[Proposition~4.10]{Jab26}, one has $c_i*d_j=c_{i+1}$ and $d_i*c_j=d_{i+1}$, with trivial operation within each family, so the map $c_i\mapsto(1,i)$, $d_j\mapsto(2,j)$ is an isomorphism. Corollary~\ref{cor:new-free} shows that reduction produces the same object for every two-component spherical link map.

The free-object identification is the cited algebraic result, and it
can also be verified directly. The quandle $U$ is quasi-trivial. Given a
quasi-trivial quandle $X$ and $a,b\in X$, put $\phi(1,r)=R_b^r(a)$ and
$\phi(2,s)=R_a^s(b)$. For colors in different orbits of $U$, the
identity $R_{R_a^s(b)}|_{O_a}=R_b|_{O_a}$ from the proof of
Lemma~\ref{lem:new-general-transport}, and its analogue with $a$ and $b$
interchanged, give $\phi((1,r)*(2,s))=\phi(1,r)*\phi(2,s)$ and
$\phi((2,s)*(1,r))=\phi(2,s)*\phi(1,r)$. For two colors in the same
orbit of $U$, both sides equal the image of the first color, because
$\phi$ maps each orbit of $U$ into one inner orbit of $X$ and both
quandles are quasi-trivial. Thus $\phi$ is a quandle
homomorphism with $\phi(1,0)=a$ and $\phi(2,0)=b$, and it is unique because $(1,r)$ and $(2,s)$ are obtained from $(1,0)$ and $(2,0)$ by
powers of $R_{(2,0)}$ and $R_{(1,0)}$, respectively. The coordinates are
chosen so that the distinguished generators are $(1,0)$ and $(2,0)$.
For $i=1,2$, define a separate $\Lam$-valued weight $\rho^{(i)}$
by setting
\[
 \rho^{(i)}((j,r),(k,s))=
 \begin{cases}
 x^{s-r}+x^{r-s}-2,&j=k=i,\\
 0,&\text{otherwise.}
 \end{cases}
\]
These weights are symmetric, vanish on the diagonal, and are invariant
under simultaneous inner automorphisms, which translate the integer
coordinates within the two orbits. The finite-target hypothesis of
Lemma~\ref{lem:weights} is not needed for this particular construction:
explicitly, define the ordinary normalized two-cochain $h^{(i)}$ to
be $-\rho^{(i)}((j,r),(k,s))$ if $j=k=i$ and $r<s$, and zero otherwise.
Its symmetrization on admissible pairs is $-\rho^{(i)}$. By the boundary
identities in Section~\ref{sec:prelim}, $\delta h^{(i)}$ annihilates the
singular relations, and \eqref{eq:coboundary} holds on each finite
triple chain. The calculation involves neither an infinite chain nor an infinite sum.

For the unique coloring with initial colors $(1,0)$ and $(2,0)$,
Lemma~\ref{lem:new-general-transport} yields the ordered evaluations
\[
 \bigl((\delta h^{(1)})(Z(B,C)),(\delta h^{(2)})(Z(B,C))\bigr)
   =(\sigma_1(L),\sigma_2(L)).
\]
Changing either of the chosen initial semi-sheets translates the coordinates
in the corresponding orbit and hence does not affect the evaluations.
Using the two separate cochains retains the component order in this
formulation; adding the weights and taking a total evaluation would
instead give the sum of the two polynomials. We do not assert that an unrestricted state-sum over $U$ exists in the ordinary group ring. This based evaluation gives a
precise infinite-target interpretation of the open question on p.~22
of \cite{Mar26}, whereas Theorem~\ref{thm:main} uses only finite targets.
\end{remark}

For convenience, put $V=z\Z[z]$ and $V_m=q_m(V)$ for $m\geq2$, and
set $V_1=0$ and $q_1|_V=0$. Proposition~\ref{prop:orbit} gives an
integral basis
\[
 e_{m,d}=q_m(x^d+x^{-d}-2),\qquad 1\leq d\leq\lfloor m/2\rfloor,
\]
for $V_m$: every generator $q_m(x^k+x^{-k}-2)$ is one of these or
zero, and the displayed generators are linearly independent. In particular, no division by
two in a coefficient group will be needed.

\begin{theorem}[Factorization of finite singularity invariants]\label{thm:new-factor}
Let $X$ be a finite quasi-trivial quandle and let $\rho$ be a weight
with values in an abelian group $A$, defined at least on admissible pairs. Suppose that $\rho$ is symmetric, vanishes on the diagonal and
is invariant under simultaneous inner automorphisms. For $a,b\in X$,
let $m(a,b)$ be the period of $a$ under $R_b$. There is a homomorphism
\[
 \ell_{a,b}\colon V_{m(a,b)}\longrightarrow A,
 \qquad e_{m(a,b),d}\longmapsto\rho(a,R_b^d(a)).
\]
The ordered singularity sums for the coloring with initial colors $(a,b)$ are as follows:
\begin{equation}\label{eq:new-factor}
 \left(\ell_{a,b}(q_{m(a,b)}(\sigma_1)),
       \ell_{b,a}(q_{m(b,a)}(\sigma_2))\right).
\end{equation}
If $m(a,b)=1$, the corresponding term is zero. Consequently, the entire
joint distribution of the two componentwise sums, including the distribution restricted to any prescribed assignment of inner orbits, is determined by
$q_m(\sigma_i)$ for $2\leq m\leq |X|-1$ and $i=1,2$.
The same conclusion holds for the total state-sums of singular ordinary coboundaries with target $X$, since the total evaluation is the sum of the
two coordinates of \eqref{eq:new-factor}.
\end{theorem}
\begin{proof}
The function $k\mapsto\rho(a,R_b^k(a))$ is periodic modulo $m(a,b)$,
vanishes at zero and is even: simultaneous application of $R_b^{-k}$
and symmetry identify its values at $k$ and at $-k$. All the pairs in
question are admissible, since their entries lie in $O_a$. If $\rho$ is
initially defined only on admissible pairs, extend it by zero to the other
pairs to apply \cite[Definition~2.6 and Theorem~C, p.~14]{Mar26}:
admissibility is invariant under simultaneous inner automorphisms and
interchange, so this extension preserves the weight conditions.
The specified integral basis determines $\ell_{a,b}$ uniquely. Lemma~\ref{lem:new-general-transport}
and simultaneous inner invariance identify each first-component
singularity weight with $\rho(a,R_b^{k_p}(a))$. Summing with signs
and using \eqref{eq:kirk} proves the first coordinate in
\eqref{eq:new-factor}; the second follows by interchanging components.
If $a$ and $b$ belong to the same inner orbit, the period is one. Otherwise,
$\{R_b^r(a):r\in\Z\}$ lies in $O_a$, which omits $b$, so its cardinality is
at most $|X|-1$. The bijection of Lemma~\ref{lem:new-general-transport}
then proves the assertion about distributions, including the case of prescribed orbits.
When $|X|\leq2$, the indicated family of moduli is empty: each
period is one and both singularity sums are zero for every coloring.
For completeness, changing the initial semi-sheet on either source
reindexes the colorings by the bijection of
Lemma~\ref{lem:new-general-transport}; this reindexing preserves each
component's inner orbit. Moreover, changing the initial color along
its transport cycle does not change the associated pair weights, by
simultaneous inner invariance and the equality of restricted right
translations used in that lemma. Thus the distribution in the statement
requires no choice of distinguished semi-sheets.
Finally, for a normalized ordinary two-cochain $h$ with singular
coboundary $\delta h$, take $\rho(a,b)=-h(a,b)-h(b,a)$ on admissible
pairs. The singularity criterion preceding \eqref{eq:coboundary}
ensures simultaneous inner invariance, and normalization ensures
vanishing on the diagonal. Applying \eqref{eq:coboundary} to the two
componentwise sums proves the assertion for total ordinary-coboundary
state-sums. These statements do not require any assertion about the
evaluation of ordinary three-cocycles that are not coboundaries.
\end{proof}

\begin{example}[The four-element Fenn--Rolfsen target]\label{ex:jab23-four}
The Fenn--Rolfsen link was colored in \cite[Example~7.3, Figure~23]{Jab23} using the involutory quandle
$Q=\{1,2,3,4\}$ with the operation
\[
\begin{array}{c|cccc}
 *&1&2&3&4\\ \hline
 1&1&1&2&2\\
 2&2&2&1&1\\
 3&4&4&3&3\\
 4&3&3&4&4
\end{array},
\]
where the rows correspond to the first argument. Its two inner orbits are
$O=\{1,2\}$ and $P=\{3,4\}$; the operation within each orbit is trivial, and right
translation by any element of the other orbit interchanges its two elements.
Thus $Q$ is quasi-trivial, and Corollary~\ref{cor:new-free} explains
why the coloring count of $16$ obtained in that example is shared by
\emph{every} two-component spherical link map.
The quandle $Q$ is isomorphic to the dihedral quandle $R_4$ (send
$1,2,3,4$ to $0,2,1,3$, respectively). Mar\v{c}i\v{c} used this target
with distinct integral weights on its two orbits of off-diagonal admissible pairs
to compute nontrivial componentwise singularity invariants for the
Fenn--Rolfsen link \cite[Section~3, Table~1]{Mar26}. The following formulas extend that calculation to arbitrary two-component
spherical link maps with weights in any abelian coefficient group and realize
the weights by ordinary coboundaries.

To compare weighted evaluations, let
\[
 \eta_i(L)=\sum_{\substack{p\in\Sing(F_i)\\k_p\text{ odd}}}\epsilon_p,
 \qquad q_2(\sigma_i(L))=2(x-1)\eta_i(L).
\]
Let $A$ be an abelian group and fix $v,w\in A$. Assign weight $v$ to
the pair $\{1,2\}$, weight $w$ to $\{3,4\}$, and zero to all other
pairs. This weight is symmetric, vanishes on the diagonal and is invariant under
simultaneous right translations. By Lemma~\ref{lem:weights}, the weight is
realized by a singular ordinary coboundary. The state-sum for this
coboundary, with the first component in $O$ and the second in $P$,
is
\[
 4[\eta_1(L)v+\eta_2(L)w].
\]
Indeed, there are four choices of initial colors, and by
Lemma~\ref{lem:new-general-transport} the two incident colors at a double point are distinct if and only if $k_p$ is odd. Reversing the orbit
assignment gives $4[\eta_1(L)w+\eta_2(L)v]$. When both components are colored in the same orbit, all relevant right translations act trivially,
and all eight such colorings have zero evaluation. Hence the
unrestricted total state-sum is
\begin{equation}\label{eq:jab23-four-sum}
 8[0]+4[\eta_1(L)v+\eta_2(L)w]
      +4[\eta_1(L)w+\eta_2(L)v].
\end{equation}

In particular, if $A=\Z^2$ and $v$ and $w$ are its standard basis vectors,
the single prescribed-orbit state-sum recovers both ordered
reductions $q_2(\sigma_i(L))$. In the component order of
Section~\ref{sec:example}, the Fenn--Rolfsen link has
$(\eta_1,\eta_2)=(-1,1)$, so \eqref{eq:jab23-four-sum} becomes
\[
 8[0]+4[w-v]+4[v-w].
\]
This distinguishes the Fenn--Rolfsen link map from the unlink
whenever $v\ne w$, although their unweighted coloring counts agree.
On the other hand, if $v=w$, then this particular total state-sum does not distinguish the Fenn--Rolfsen link map from the unlink: the contributions from the two components have opposite signs and cancel. This illustrates both
the advantage of independent orbit weights and the potential loss
of information in a total evaluation. The general formulas follow from the transport and coboundary
formulas above. The specialization to distinct integer orbit weights
on the Fenn--Rolfsen link should be compared with the componentwise
singularity invariants in \cite[Section~3]{Mar26}; the total
ordinary-coboundary state-sum and the prescribed-orbit formula are the
additional assertions here.

There is a discrepancy in the multiplicities in the componentwise calculation in
\cite[Section~3, immediately before Remark~3.1]{Mar26}. In our notation,
the unrestricted componentwise multisets are
\[
 \Psi_{\rho,i}(L)=8[0]+4[\eta_i(L)v]+4[\eta_i(L)w].
\]
Indeed, for each mixed orbit assignment there are $2\cdot2=4$ choices
of the two initial colors, and the eight same-orbit colorings contribute
zero. For the Fenn--Rolfsen example, with $v=1$, $w=2$, and the component
order used here, the two multisets are therefore
\[
 \{0^{8},(-1)^{4},(-2)^{4}\},\qquad
 \{0^{8},1^{4},2^{4}\},
\]
where superscripts denote multiplicities. In the opposite component
order used in \cite{Mar26}, these multisets are interchanged.
The multiplicities given in that reference (two for each nonzero value and twelve for zero) should be four and eight, respectively, if all colorings are counted as in its Definition~2.6.
The multiplicities can also be verified directly from the two-generator
presentation and Figure~8 of \cite[Section~3, pp.~16--18]{Mar26}:
in the $R_4$ notation, the singular pairs are of the form
$\{x,x*y\}$ and $\{y,y*x\}$ (the operation equals its inverse).
Among the sixteen choices $(x,y)$, eight have equal parity and yield
only diagonal pairs. Of the eight choices of unequal parity, four
have $x$ even and $y$ odd and four have $x$ odd and $y$ even.
In each mixed assignment both singular pairs are off-diagonal, one
in each orbit. Hence each component contributes its appropriate sign
with each of the two weights four times. In particular, the printed
multiplicities on p.~18 of that preprint cannot be the unrestricted
multisets over all sixteen colorings in Definition~2.6. The distinction
from the unlink is unaffected by this correction.
\end{example}

\begin{remark}
The nine-element Alexander-quandle formula in
Proposition~\ref{prop:nine} is a special case of Theorem~\ref{thm:new-factor}:
all nontrivial transport periods there are three. The factorization
also proves that no fixed finite collection of finite quasi-trivial
singularity-weight targets, even with arbitrary abelian
coefficient groups and all allowed weights, classifies spherical link
maps. Indeed, fix a bound $N\geq2$ on the target sizes and put
$d=\operatorname{lcm}(1,2,\ldots,N-1)$ and
$P=x^d+x^{-d}-2$. This is a nonzero element of $V=z\Z[z]$ and satisfies
$q_m(P)=0$ whenever $m$ divides $d$. The pair $(P,-P)$ belongs to the
image \eqref{eq:image} and is therefore, by \cite[Theorems~1.2--1.3]{ST19}, realized by a spherical link
map. This link map is not link-homotopic to
the unlink, but Theorem~\ref{thm:new-factor} shows that all its
singularity sums vanish for every quasi-trivial target of size at most
$N$, for every permitted weight and every coloring. The same holds for
singular ordinary-coboundary evaluations. By Lemma~\ref{lem:new-general-transport}, the coloring multiplicities,
including prescribed-orbit multiplicities, agree with those of the
unlink. This proves directly that these invariants do not classify the link maps and strengthens Proposition~\ref{prop:finite};
the sharp support threshold is established in the next section.
For two-component
spherical link maps, a separate question is whether a singular
three-cocycle with a nonzero ordinary cohomology class, on a fixed
finite target and defining a link-homotopy invariant, can detect
information not determined by the particular finite family of
reductions in Theorem~\ref{thm:new-factor}. By \cite[Theorem~1.2, p.~672]{ST19}, such an invariant cannot
contain information beyond the full ordered Kirk pair. For more components or sources of
positive genus, the question of additional information beyond the
ordinary-coboundary state-sums is a different one. For spherical sources,
Theorem~\ref{thm:nb-universal} shows that all finite quasi-trivial
singularity-weight evaluations are determined by the based higher-order sums.
\end{remark}

\section{Sharp reconstruction bounds and realizability}\label{sec:sharp}
We now give quantitative bounds for the reconstruction in Theorem~\ref{thm:main} and the limitations identified in Theorem~\ref{thm:new-factor}. We first determine the exact kernel for a finite set of moduli, then derive optimal support and target-size bounds, and finally characterize the realizable reductions.

\subsection{Exact kernels and optimal modulus selection}

\begin{lemma}[Real cyclotomic kernel]\label{lem:new-kernel}
Let $M$ be a finite, nonempty set of integers $m\geq2$ and let
$\mathcal D(M)$ consist of the integers $d\geq2$ dividing at least one
$m\in M$. For $d\geq3$, put
\[
 c_d(z)=\prod_{\substack{1\leq j<d/2\\\gcd(j,d)=1}}
       (z-2+2\cos(2\pi j/d)),\qquad c_2(z)=z-4.
\]
These polynomials are monic and have integer coefficients. Define
\[
 F_M(z)=z\prod_{d\in\mathcal D(M)}c_d(z),\qquad
 D_M=1+\mathbf{1}_{2\in\mathcal D(M)}+
      \sum_{\substack{d\in\mathcal D(M)\\d\geq3}}\frac{\varphi(d)}2,
\]
where $\varphi$ is Euler's totient function and $\mathbf{1}$ is the
indicator function. Then
\[
 \ker\left(V\longrightarrow\prod_{m\in M} V_m\right)
 =F_M(z)\Z[z],\qquad \deg F_M=D_M.
\]
\end{lemma}
\begin{proof}
For $d\geq3$, let $\Psi_d$ be the minimal polynomial of
$2\cos(2\pi/d)$ over $\mathbb Q$. Lehmer's classical identity
\cite[pp.~165--166]{Lehmer33} (see also
\cite[Section~1, equation~(1), p.~2]{TKL18}) gives
\[
 \Phi_d(x)=x^{\varphi(d)/2}\Psi_d(x+x^{-1}),
 \qquad c_d(z)=(-1)^{\varphi(d)/2}\Psi_d(2-z).
\]
Here $\Phi_d$ denotes the usual cyclotomic polynomial. Equivalently,
\[
 \Phi_d(x)=(-1)^{\varphi(d)/2}x^{\varphi(d)/2}
 c_d(2-x-x^{-1}).
\]
The exceptional orders $1$ and $2$ give the linear factors $z$ and
$z-4$, respectively; the half-degree identity above is not applied
at either of these orders.
We now use this identity to determine the kernel of the simultaneous reduction map over the integers. The roots of
$c_d$ are algebraic integers, since they are of the form
$2-\zeta-\zeta^{-1}$ for primitive $d$th roots of unity $\zeta$.
Their set is invariant under the Galois group of the cyclotomic field,
so the coefficients of the monic product are rational algebraic
integers and hence integers. Two roots $2-\zeta-\zeta^{-1}$ and
$2-\eta-\eta^{-1}$ coincide precisely when $\eta=\zeta^{\pm1}$, since $\zeta$ and $\zeta^{-1}$ are the two roots of the quadratic polynomial
$T^2-(\zeta+\zeta^{-1})T+1$. Therefore
$F_M$ has distinct roots, and they are exactly the values of $z=2-x-x^{-1}$ at
the $m$th roots of unity $x$ with $m\in M$.

A Laurent polynomial vanishes modulo $x^m-1$ if and only if it vanishes
at all $m$th roots of unity: multiply by a power of $x$ and use the
squarefreeness of $x^m-1$ over $\mathbb C$, followed by monic division
over $\Z$. Thus $P(z)\in V$ belongs to the kernel precisely when it
vanishes at the roots of $F_M$. Monic division of $P$ by $F_M$ over
$\Z[z]$ shows that this is equivalent to divisibility by $F_M$ in that
ring. Counting the roots proves the degree formula.
\end{proof}

\begin{theorem}[Sharp support threshold]\label{thm:new-sharp}
For Kirk polynomials supported in $[-K,K]$, the restricted cyclic
state-sums with moduli in $M$ determine the ordered link-homotopy
class within this support bound if and only if $K<D_M$. If $K\geq D_M$,
there is a nontrivial spherical link map with that support bound
whose state-sums at every modulus in $M$ agree with those of the unlink.
\end{theorem}
\begin{proof}
A nonzero polynomial in $z=2-x-x^{-1}$ of degree $k$ has extreme
Laurent exponents $k$ and $-k$, since the leading term contributes
$(-1)^k$ times its leading coefficient at each extreme and lower
powers cannot contribute there. Thus the support bound is equivalent to a degree bound (with the zero
polynomial included for every nonnegative bound). If $K<D_M$, the
difference of two polynomials in $V$ satisfying this bound still has
degree at most $K$. By Theorem~\ref{thm:main} and the
linear independence of the group-ring basis elements, equality of their restricted state-sums gives
equality of their reductions. By Lemma~\ref{lem:new-kernel}, the difference
belongs to $F_M\Z[z]$, so it is zero.
Apply this to each ordered component and use the injectivity in
\cite[Theorems~1.2--1.3, p.~672]{ST19} to obtain the classification. If $K\geq D_M$, take
$(P,Q)=(F_M,-F_M)$. This is a nonzero pair in the image
\eqref{eq:image}, so \cite[Theorem~1.3, p.~672]{ST19}
realizes it by a spherical link map. Both reductions vanish for all
$m\in M$, which proves sharpness. The realization follows from Kirk's computation of the image in the exact-sequence formulation of
\cite[Theorem~1.3, p.~672]{ST19}; the injectivity of the Kirk invariant is the
separate theorem of Schneiderman and Teichner.
\end{proof}

The support hypothesis in this theorem is imposed on the resulting
Kirk polynomials, not on all individual double-point loop labels of
an arbitrary diagram. A representative with $|k_p|\leq K$ at every
singular point certainly satisfies the polynomial support bound,
by \eqref{eq:kirk}. The sharpness construction uses Kirk's image theorem
and does not assert the existence of a representative satisfying the stronger pointwise bound on its loop labels.

\begin{corollary}[Optimal size of a single cyclic target]\label{cor:new-single}
For one modulus $m$ the threshold is $D_{\{m\}}=1+\lfloor m/2\rfloor$.
In particular, for $K\geq1$, the smallest cyclic modulus sufficient to
recover every ordered Kirk pair supported in $[-K,K]$ is $m=2K$,
which requires a target with $2K+1$ colors.
\end{corollary}
\begin{proof}
The $m$th roots of unity form $1+\lfloor m/2\rfloor$
orbits under inversion. Apply Theorem~\ref{thm:new-sharp}. For an even modulus $m$ and
$K=m/2$, the two extreme Laurent terms have the same residue, but
symmetry makes their sum twice their common coefficient. The
coefficient can be recovered uniquely in the integral group ring.
\end{proof}

\begin{corollary}[Optimal bound across all finite quasi-trivial targets]\label{cor:new-size}
For $N\geq3$, set $M_N=\{2,\ldots,N-1\}$ and
\[
 D_N=2+\frac12\sum_{d=3}^{N-1}\varphi(d).
\]
The collection of all singularity-weight invariants using quasi-trivial
quandles with at most $N$ elements and with componentwise orbit restrictions
classifies spherical link maps within the support bound $K<D_N$. The same
holds for the collection of all singular ordinary-coboundary state-sums
with these targets and restrictions.
For $K\geq D_N$, neither collection suffices, even when all weights and all abelian
coefficient groups are allowed. The counterexample used in the proof is not detected by the unrestricted invariants either.
\end{corollary}
\begin{proof}
Theorem~\ref{thm:new-factor} shows that all these invariants factor
through the reductions for $M_N$. Conversely, for each $m\in M_N$ the target $X_m$ has at most $N$
colors. By Proposition~\ref{prop:recovery}, its weight $\rho_m$ recovers $q_m(\sigma_i)$ in either
prescribed orbit assignment;
Lemma~\ref{lem:weights} realizes this same weight by a singular
ordinary coboundary. Thus both collections contain enough invariants
to recover all the required reductions. The set $\mathcal D(M_N)$ is $M_N$ itself, so, by Lemma~\ref{lem:new-kernel}, the corresponding threshold
is $D_N$. Apply
Theorem~\ref{thm:new-sharp}, using the pair $(F_{M_N},-F_{M_N})$
for the negative assertion. This optimality concerns the two collections specified in the statement. It does not cover singular three-cocycles whose ordinary cohomology class is nonzero, nor ordinary cocycles that satisfy only the antisymmetry for pairs in a common inner orbit required in \cite[Theorem~B]{Mar26}, whose state-sums are also link-homotopy invariants of link maps.
\end{proof}

\begin{remark}[Combining small targets]
The moduli $2$, $3$, $4$ and $5$ give $D_M=6$ and therefore distinguish every
ordered Kirk pair of degree at most five using at most six colors
per target. Here
\[
 F_M(z)=z(z-4)(z-3)(z-2)(z^2-5z+5).
\]
By Corollary~\ref{cor:new-single}, a single cyclic target achieving the same uniform support bound requires
eleven colors. This illustrates an advantage of multiple small targets over one large target; no claim is made about computational running time.
\end{remark}

\subsection{Realizability of cyclic state-sum values}

\begin{theorem}[Exact finite-modulus image]\label{thm:new-image}
Fix $m\geq2$ and set $g_m=m$ for odd $m$ and $g_m=2m$ for even $m$.
Two vectors of integers $(u_d)$ and $(v_d)$, indexed by
$1\leq d\leq\lfloor m/2\rfloor$, occur as the two signed
singular-pair orbit vectors $(n_{m,1,d})_d$ and $(n_{m,2,d})_d$ of a
spherical link map (evaluated with the two respective prescribed orbit assignments, not in one common coloring) if and only if
\begin{equation}\label{eq:new-congruence}
 \sum_{d=1}^{\lfloor m/2\rfloor}d^2(u_d+v_d)\equiv0\pmod{g_m}.
\end{equation}
In particular, the image has index $g_m$ in
$V_m\oplus V_m\cong\Z^{2\lfloor m/2\rfloor}$.
\end{theorem}
\begin{proof}
Write $F_{\{m\}}(z)=zH_m(z)$. By Lemma~\ref{lem:new-kernel},
changing an integral lift of an element of $V_m$ changes the
coefficient of $z$ by an arbitrary multiple of $H_m(0)$.
For a primitive $m$th root of unity $\zeta$,
\[
 m=\prod_{j=1}^{m-1}(1-\zeta^j).
\]
Pairing factors indexed by $j$ and $m-j$ gives factors
$2-\zeta^j-\zeta^{-j}$. For odd $m$, these are precisely the
nonzero roots of $F_{\{m\}}$. For even $m$, the unpaired factor
$1-\zeta^{m/2}=2$ corresponds to the root $4$. Consequently
$|H_m(0)|=m$ for odd $m$ and $|H_m(0)|=2m$ for even $m$.

Write $B_d(z)$ for $x^d+x^{-d}-2$ regarded as an integral polynomial in $z$;
this notation distinguishes the polynomial from the orbit generator
$E_d\in O_m$. Its coefficient of $z$ is $-d^2$. Indeed,
$S_d=B_d+2$ satisfies $S_{d+1}=(2-z)S_d-S_{d-1}$, with
$S_0=2$ and $S_1=2-z$. At $z=0$, all the $S_d$ equal $2$;
therefore $S_{d+1}'(0)=2S_d'(0)-S_{d-1}'(0)-2$ and induction
from $S_0'(0)=0$ and $S_1'(0)=-1$ gives $S_d'(0)=-d^2$.
The elements $q_m(B_d)$ for $1\leq d\leq\lfloor m/2\rfloor$
form the integral basis of $V_m$ described before
Theorem~\ref{thm:new-factor}. Hence the two prescribed orbit
vectors lift to $P=\sum_d u_d B_d$ and $Q=\sum_d v_d B_d$.
Note that, for even $m$ and $d=m/2$, the orbit coordinate is
half the corresponding Laurent coefficient, not that coefficient
itself (Proposition~\ref{prop:orbit}).
By the exact description \eqref{eq:image} of the image, these vectors are realizable modulo $m$ precisely when lifts can be chosen with vanishing
coefficient of $z$ in $P+Q$. The possible changes of that coefficient
are exactly $g_m\Z$, which proves \eqref{eq:new-congruence}. If the
congruence holds, add an appropriate integer multiple of
$F_{\{m\}}$ to $P$; the resulting pair belongs to the subgroup \eqref{eq:image}
and is realized by \cite[Theorem~1.3, p.~672]{ST19}. The term with $d=1$ shows that the congruence homomorphism onto $\Z/g_m$ is surjective,
which proves the index assertion.
\end{proof}

Necessity of \eqref{eq:new-congruence} can also be seen directly from the
double points. The coefficient of $z$ in $x^k+x^{-k}-2$ is $-k^2$, so the
condition in \eqref{eq:image} for the Kirk pair of $L$ reads
$\sum_{p\in\Sing(L)}\epsilon_pk_p^2=0$, the sum running over the double
points of both components. If $d_m(k)=d$, then $k=\pm d+jm$ for some integer
$j$, and $k^2-d^2=jm(\pm2d+jm)$ is divisible by $m$, and by $2m$ when $m$ is
even. Hence $k_p^2\equiv d_m(k_p)^2$ modulo $g_m$, and reducing this
sum modulo $g_m$ gives \eqref{eq:new-congruence}. Sufficiency, in
contrast, rests on Kirk's realization of the image.

\begin{corollary}[A signed refinement of double linking]\label{cor:new-parity}
Let $D_i^{\rm odd}=\sum_{p\in\Sing(F_i),\ k_p\text{ odd}}\epsilon_p$.
Then $D_1^{\rm odd}+D_2^{\rm odd}\equiv0\pmod4$. Conversely, every
ordered pair of integers satisfying this congruence occurs as the two
signed odd-linking counts of a spherical link map. For the quantities
$D_i$ in \eqref{eq:mod3}, the analogous exact congruence is
$D_1+D_2\equiv0\pmod3$.
\end{corollary}
\begin{proof}
Apply Theorem~\ref{thm:new-image} for $m=2$ and $m=3$, respectively.
In both cases there is a single nonzero difference orbit. The
congruence for $m=2$ uses the signed counts before reduction modulo
two.
\end{proof}
These congruences and their sufficiency are consequences of Kirk's
image condition \cite{Kirk88}, in the normalization of
\cite[Theorem~1.3, p.~672]{ST19}. In particular, the two signed odd
counts have the same parity. Their reductions modulo two are the
classical double linking numbers of \cite{FR86}, since both signs
become $1$ modulo two. For the realization of this parity reduction
by the three-element quandle, see
\cite[Section~4.2, Proposition~4.2 and Table~2]{Mar26}.
The integer-valued count and the joint congruence modulo four retain
information beyond the parity-valued invariant.

\begin{proposition}[Pairwise compatibility of cyclic reductions]\label{prop:pairwise-cyclic-compatibility}
For positive integers $g$ and $m$ with $g\mid m$, let
$\pi_{m,g}\colon V_m\to V_g$ denote the natural further reduction,
with $V_1=0$. Let $M$ be a finite, nonempty set of moduli $m\geq2$.
A tuple $(a_m)_{m\in M}\in\prod_{m\in M}V_m$ has a common integral
lift in $V=z\Z[z]$ if and only if
\begin{equation}\label{eq:pairwise-cyclic-compatibility}
 \pi_{m,g}(a_m)=\pi_{n,g}(a_n),\qquad
 g=\gcd(m,n),\quad m,n\in M.
\end{equation}
In particular, if the moduli are pairwise coprime, every tuple has a
common integral lift.
\end{proposition}
\begin{proof}
Put $H_m=F_{\{m\}}/z$ for $m\geq2$, and $H_1=1$. By
Lemma~\ref{lem:new-kernel}, multiplication by $z$ identifies
$\Z[z]/(H_m)$ with $V_m$ as additive groups: the class of $B$ maps to
$q_m(zB)$. Under this identification the natural reductions for
$g\mid m$ are the remainder maps modulo $H_g$. Necessity of
\eqref{eq:pairwise-cyclic-compatibility} follows immediately.

We first establish the integral coprimality needed for sufficiency.
If $d,e\geq2$ are incomparable under divisibility, the cyclotomic
resultant theorem of Diederichsen and Apostol
\cite{Apostol70} (see also \cite[Corollary~1, p.~47]{Dunand12}) gives
$|\operatorname{Res}(\Phi_d,\Phi_e)|=1$. We claim that $(c_d,c_e)=\Z[z]$ in this case. Since $c_d$ and $c_e$ are
monic, their resultant $\operatorname{Res}(c_d,c_e)\in\Z$ lies in the ideal
$(c_d,c_e)$, by the adjugate of the Sylvester matrix, and its reduction
modulo a prime $p$ is the resultant of the reductions. The latter vanishes
exactly when the reductions have a common root in an algebraic closure of
$\mathbb F_p$. It therefore suffices to show that no such common root
$\alpha$ exists, for any $p$: then $\operatorname{Res}(c_d,c_e)=\pm1$, which
gives the claimed integral B\'ezout identity. Suppose that $\alpha$ were a
common root. Choose a root $\xi$ of $T^2-(2-\alpha)T+1=0$ in that closure.
Since $\xi\ne0$, we have $\alpha=2-\xi-\xi^{-1}$. The cyclotomic identity in the
proof of Lemma~\ref{lem:new-kernel} holds in $\Z[x,x^{-1}]$, hence also
after reduction modulo $p$, and gives $\Phi_d(\xi)=\Phi_e(\xi)=0$. If $d$ or $e$ equals
two, this conclusion follows instead from the fact that $c_2(\alpha)=0$ implies $\alpha=4$
and hence $(\xi+1)^2=0$; this argument is valid also in characteristic two. Since $\Phi_d$
and $\Phi_e$ are monic, a common root modulo $p$ would make $p$ divide
$\operatorname{Res}(\Phi_d,\Phi_e)=\pm1$, which is impossible.

Choose representatives $B_m\in\Z[z]$ for the classes corresponding
to the $a_m$. We glue these representatives by induction. Suppose that
$B$ represents the prescribed classes at a nonempty subset
$S\subset M$, and let $n\in M\setminus S$. Set
\[
 H_S=\prod_{d\in\mathcal D(S)}c_d,\qquad
 G=\prod_{d\in\mathcal D(S)\cap\mathcal D(\{n\})}c_d,
 \qquad H_S=GA,\quad H_n=GC.
\]
The least common multiple of the polynomials $H_{\gcd(m,n)}$ for
$m\in S$ is exactly $G$: each common factor corresponds to an order
dividing $n$ and some $m\in S$. By the pairwise compatibility
hypothesis, $B-B_n$ is divisible by every $H_{\gcd(m,n)}$,
and hence by $G$ in $\Z[z]$, since all these polynomials are monic products of pairwise distinct
irreducible factors $c_d$ over $\mathbb Q$. Write $B_n-B=GJ$.

For every factor $c_d$ of $A$ we have $d\mid m$ for some $m\in S$ and
$d\nmid n$; for every factor $c_e$ of $C$ we have $e\mid n$, and
$e$ divides no modulus in $S$. Neither $d\mid e$ nor $e\mid d$
is possible. The preceding unit-resultant argument therefore
shows that all such cross-pairs of factors generate the unit ideal.
Hence so do their products, and $(A,C)=\Z[z]$ (including the case
where either product is empty). Choose $U,V'\in\Z[z]$ such that
$UA+V'C=1$. Then
\[
 \widetilde B=B+H_S UJ
\]
is congruent to $B$ modulo $H_S$, and
$\widetilde B-B_n=G(AUJ-J)=-GC V'J$ is divisible by $H_n$.
This extends the common lift to $S\cup\{n\}$. Induction produces
an integral polynomial $B$ for the entire tuple. Its lift in $V$
is $zB$, as required.
\end{proof}

\begin{remark}[Joint image for several moduli]\label{rem:new-jointimage}
Let $W_M$ be the image of $V$ in $\prod_{m\in M}V_m$.
By Lemma~\ref{lem:new-kernel}, $W_M=V/F_M\Z[z]$. Put
$g_M=|(F_M/z)(0)|$. The image of spherical link maps in $W_M\oplus W_M$ is the kernel
of the homomorphism sending a pair to the sum of the coefficients of $z$ in any two integral lifts,
taken modulo $g_M$.
Indeed, the proof of Theorem~\ref{thm:new-image} applies with $F_M$
in place of $F_{\{m\}}$. One must first require each tuple to belong
to $W_M$: separate realizability at each modulus need not produce a
common integral lift. This formulation avoids an unjustified use of
the Chinese remainder theorem over $\Z[z]$.

Proposition~\ref{prop:pairwise-cyclic-compatibility} provides an
explicit compatibility test using only integral cyclic reductions:
for each of the two component tuples, require that its
entries at $m$ and $n$ agree after further reduction to $V_{\gcd(m,n)}$, for all
$m,n\in M$. No rational interpolation or integrality check is
necessary. Equivalently, one may divide the unique remainder of each
entry modulo $F_{\{m\}}$ by $z$ and use the integral gluing procedure
in that proposition. That pairwise compatibility suffices is a special property of
this family of cyclotomic ideals and does not follow from a general
Chinese remainder theorem for arbitrary ideals in $\Z[z]$.
For example, the prescribed pairs $(q_2(z),-q_2(z))$ at modulus two
and $(0,0)$ at modulus four are separately realizable but cannot be
realized simultaneously, since the modulus-four entries reduce to
zero at modulus two.

The joint obstruction modulus has a particularly simple form. Put
$\ell=\operatorname{lcm}\{m:m\in M\}$. Then
\[
 g_M=\begin{cases}\ell,&\ell\text{ odd},\\2\ell,&\ell\text{ even},\end{cases}
 \qquad g_M=\operatorname{lcm}\{g_m:m\in M\}.
\]
To see this, evaluate the cyclotomic identity in the proof of
Lemma~\ref{lem:new-kernel} at $x=1$: $|c_d(0)|=\Phi_d(1)$ for
$d\geq3$, whereas $|c_2(0)|=4=2\Phi_2(1)$. For $d>1$, we have
$\Phi_d(1)=p$ if $d=p^a$ for a prime $p$ and $a\geq1$, and
$\Phi_d(1)=1$ otherwise. This elementary identity follows by
induction from $n=\prod_{d\mid n,\ d>1}\Phi_d(1)$, obtained by
evaluating $(x^n-1)/(x-1)$ at $1$. Indeed, the proper prime-power divisors contribute $n/p$ if $n$ is a power of $p$, and $n$
otherwise. Thus only prime powers contribute to the product
for $g_M$, with one extra factor of $2$ when $2\in\mathcal D(M)$.
For each prime $p$, the number of powers of $p$ in $\mathcal D(M)$
equals the largest exponent of $p$ among the moduli in $M$.
This proves both equalities.

Consequently, once both tuples satisfy the integral compatibility conditions,
the separate congruences \eqref{eq:new-congruence} at every modulus
are sufficient for simultaneous realizability: their simultaneous validity
is exactly the congruence modulo $g_M$, because the coefficient of $z$ in any common lift reduces to the individual coefficient modulo
$g_m$. No further congruence is needed. Compatibility of the tuples
as integral reductions is still essential.

For example, for $M=\{2,3,4,5\}$ the joint congruence modulus is
$120$, since $\ell=60$. The group $W_M$ is free abelian of rank
$D_M-1$: by monic division by $F_M$, the classes of
$z,z^2,\ldots,z^{D_M-1}$ form a basis. The joint image has index $g_M$ in
$W_M\oplus W_M$: the congruence homomorphism is onto because the
class of $z$ has coefficient $1$ modulo $g_M$.
\end{remark}

\section{The kernel of the forgetful cohomology map}\label{sec:new-cohomology}

Write $H^3_{\rm sing}(X;A)=H^3(\operatorname{Hom}(\overline C_*(X),A))$
and $H^3_{\rm ord}(X;A)=H^3(\operatorname{Hom}(C_*(X),A))$ for the cohomology groups associated with the two chain complexes in Section~\ref{sec:prelim}.
The quotient map induces a pullback $j^*\colon H^3_{\rm sing}\to H^3_{\rm ord}$.
The general exact sequence describing the kernel of $j^*$ as the image of the
cohomological connecting map already appears in
\cite[equation~(5.2), pp.~31--32]{Jab26}. For the nine-element Alexander quandle of Section~\ref{sec:example}, the corresponding injectivity and surjectivity were established by an explicit ordinary boundary in \cite[Proposition~5.12, p.~34]{Jab26}. The following theorem shows that the cohomological connecting map is injective for every cyclic target $X_m$ and
that the homological connecting map is a split surjection. A direct calculation of ordinary boundaries proves the algebraic assertion; geometric
realization by spherical link maps then detects every nonzero class.

\begin{theorem}[Integral splitting and all coefficient groups]\label{thm:new-cohomology}
For each $m\geq2$, the connecting homomorphism of
\cite[Proposition~5.8]{Jab26} is a split surjection
\[
 \partial_s\colon H_3(\overline C_*(X_m);\Z)\longrightarrow
 O_m\cong\Z^{\lfloor m/2\rfloor}.
\]
For every abelian group $A$, there is an isomorphism
\begin{equation}\label{eq:new-cohomology}
 \operatorname{Hom}(O_m,A)
 \xrightarrow{\ \cong\ }\ker\bigl(j^*\colon H^3_{\rm sing}(X_m;A)
                                  \longrightarrow H^3_{\rm ord}(X_m;A)\bigr).
\end{equation}
Here the homomorphism sends an orbit weight to the class of its
ordinary-coboundary realization from Lemma~\ref{lem:weights}.
In particular, the kernel for integral coefficients is free abelian
of rank $\lfloor m/2\rfloor$, with a basis represented by the individual
orbit-indicator coboundaries. For arbitrary $A$, the isomorphism is
natural in the coefficient group.
\end{theorem}
\begin{proof}
For cyclic colors $a,c\in\Z/m$, the ordinary normalized differential
of Section~\ref{sec:prelim}, in the convention of \cite[Section~5.1]{Jab26}, gives
\[
 \partial_3(a,b,c)=(a,c)-(a+1,c).
\]
Here $b$ denotes the singleton color, $a*b=a+1$, $a*c=a$ and $b*c=b$.
Choose $t\in\{0,\ldots,m-1\}$ with $a+t=c$ in $\Z/m$. Put
\[
 U(a,c)=\sum_{j=0}^{t-1}(a+j,b,c)\in C_3(X_m),
\]
where the empty sum is zero. Then
$\partial_3U(a,c)=(a,c)-(c,c)=(a,c)$, by normalization.
In particular,
\[
 \partial_3\bigl(U(a,c)+U(c,a)\bigr)=r_2(a,c).
\]
The elements $r_2(a,c)$ with $a,c\in\Z/m$ are the only nonzero generators of $R_2$ for $X_m$.
Thus the map $H_2(R_*)\to H_2(C_*(X_m);\Z)$ is zero. By the
homology exact sequence of \cite[Proposition~5.8, p.~31]{Jab26},
the connecting map to $O_m=H_2(R_*)$ is surjective.
In fact, the image of $U(0,d)+U(d,0)$ in $\overline C_3(X_m)$
is a cycle whose homology class maps to $E_d$. Sending each
basis vector $E_d$ to this class and extending linearly gives
a splitting over $\Z$. The splitting is not claimed to be canonical.

The short exact
sequence $0\to R_*\to C_*\to\overline C_*\to0$ splits in each degree, since the quotient chain groups are free
\cite[Proposition~5.2]{Jab26}. Thus, for every abelian group $A$, the sequence remains exact in each degree after applying $\operatorname{Hom}(-,A)$,
even for torsion coefficient groups.
We use the cohomology exact sequence already established in
\cite[Section~5.3, equation~(5.2)]{Jab26}; the standard connecting-map
construction is given in \cite[Section~2.1, Theorem~2.16]{Hatcher02}.
Since $R_1=0$, its relevant portion is
\[
 H^2_{\rm ord}(X_m;A)\longrightarrow
 \operatorname{Hom}(O_m,A)\xrightarrow{\Delta}
 H^3_{\rm sing}(X_m;A)\xrightarrow{j^*}H^3_{\rm ord}(X_m;A),
\]
where $H^2_{\rm ord}(X_m;A)$ denotes the degree-two cohomology
of the ordinary normalized complex. The first arrow is zero:
each $r_2(a,c)$ is the boundary of $U(a,c)+U(c,a)$, and an
ordinary two-cocycle vanishes on ordinary boundaries. Therefore
$\Delta$ is injective and its image is exactly $\ker j^*$.
This is the application of the general exact-sequence argument
in \cite{Jab26} to the explicit boundary calculation for $X_m$;
no universal coefficient isomorphism in degree three is assumed.

For clarity, the isomorphism in \eqref{eq:new-cohomology} is
$w\mapsto\Delta(-w)$, with the sign chosen to agree with
\eqref{eq:coboundary}. Explicitly, extend $-w$ from $R_2$ to a normalized
ordinary two-cochain $h_w$ with symmetrization $-w$, as in
Lemma~\ref{lem:weights}. Then $[\delta h_w]=\Delta(-w)$, and for any quotient cycle $\overline Z$ we have
\[
 \langle[\delta h_w],[\overline Z]\rangle
 =-w\bigl(\partial_s[\overline Z]\bigr).
\]
This is the connecting-map pairing of
\cite[Section~5.3, following equation~(5.2)]{Jab26} with the
specified sign convention. The isomorphism is natural in $A$ and
requires no division by an integer.
\end{proof}

The same homology exact sequence gives an isomorphism
\[
 H_2(C_*(X_m);\Z)\longrightarrow H_2(\overline C_*(X_m);\Z).
\]
Indeed, the preceding map from $H_2(R_*)$ is zero by the boundary calculation, and
$H_1(R_*)=0$. This is the cyclic-target counterpart of the conclusion about second homology in \cite[Proposition~5.12]{Jab26}.
Moreover, a choice of a section of $\partial_s$ gives a
(noncanonical) direct sum decomposition
\[
 H_3(\overline C_*(X_m);\Z)\cong
 \operatorname{im}\bigl(H_3(C_*(X_m);\Z)\to
 H_3(\overline C_*(X_m);\Z)\bigr)\oplus O_m.
\]
This follows from exactness and the splitting; it does not require injectivity of the map from ordinary homology in degree three.

\begin{corollary}[Geometric detection of every kernel class]\label{cor:geometric-detection}
Every element of $O_m$ is the connecting class of a colored ordered
two-component spherical link map with the first component in the
cyclic orbit and the second in the singleton orbit. Consequently, every nonzero class of $\ker j^*$ (see \eqref{eq:new-cohomology}) is
detected on such a link map, for any abelian coefficient group $A$, including finite groups and infinite torsion groups.
\end{corollary}
\begin{proof}
Let $v=\sum_{d=1}^{\lfloor m/2\rfloor} v_dE_d\in O_m$ and put
\[
 P=-\sum_{d=1}^{\lfloor m/2\rfloor}v_d(x^d+x^{-d}-2).
\]
The pair $(P,-P)$ belongs to the subgroup \eqref{eq:image}, so, by \cite[Theorem~1.3, p.~672]{ST19}, it is realized by a
spherical link map. By Lemma~\ref{lem:transport}, there are
$m$ colorings with the prescribed orbit assignment. For any one of them, Proposition~\ref{prop:orbit}
and the injectivity of $T_m$ give $\partial_s[\overline Z]=v$.

By Theorem~\ref{thm:new-cohomology}, a nonzero class in $\ker j^*$ can be written as $[\delta h_w]$ with
$w\neq0$; choose $d$ with
$w(E_d)\neq0$. Take $v=E_d$. The evaluation is $-w(E_d)\neq0$.
The prescribed-orbit state-sum is $m[-w(E_d)]$, which differs from the value $m[0]$
for the unlink in the integral group ring $\Z[A]$, even when $A$
has torsion. Choosing a colored quotient cycle for each $v=E_d$
also gives a splitting of $\partial_s$ on integral homology using
homology classes of actual colored link maps. No assertion is made
that every singular homology class, or every element of the image
of this splitting, is represented by the same geometric choice of
cycles. The splitting does not identify the remaining part of
singular homology or cohomology.
\end{proof}

\section{More components and higher-genus sources}\label{sec:new-general}

The transport construction also yields multivariable abelian
self-intersection data for any number of components, using a quotient that accounts for monodromy when the sources have positive genus.
For spherical sources, the reduced complement group is a reduced
free group on the meridians of the other components
\cite[Lemma~2.4, p.~3]{AMYKirk23}; the authors attribute this
observation to Krushkal \cite[Section~3.8]{Krushkal12}. Nonabelian self-intersection
expressions in its group ring occur in
\cite[Section~2.2, Theorem~2.5, and Section~5]{Stirling23} for three
components and in \cite[Section~2.3, pp.~6--7]{AMYKirk23} for
arbitrarily many spherical components. The abelian multivariable Kirk invariant and its mixed terms were studied earlier by Li \cite{Li99}; see also Melikhov's announcement of the Kirk--Koschorke theory \cite{MelAnn19} and the more detailed slide presentation \cite[slide~15, PDF pp.~39--43]{Melikhov22}. Our extension realizes the symmetrized abelian expression through finite quandle coboundaries, explicitly accounting for source monodromy. It does not use the classification theorem for two spheres. Section~\ref{sec:nonabelian} replaces the translations by nonabelian permutation actions.

\subsection{The monodromy quotient and its Milnor interpretation}

Let $L=f_1\sqcup\cdots\sqcup f_r$ be an ordered, oriented surface-link
map with $r\geq2$ components, where $f_j\colon\Sigma_j\to S^4$ and each $\Sigma_j$ is a closed, connected, oriented surface. We use generic self-transverse
representatives. For a fixed $i$, let $J_i=\{1,\ldots,r\}\setminus\{i\}$
and $B_i=\Z^{J_i}$, with basis vectors $e_j$ ($j\in J_i$). Define
\[
 \lambda_i\colon H_1(\Sigma_i;\Z)\longrightarrow B_i,
 \qquad [\gamma]\longmapsto
 (\lk(f_i(\gamma),(f_j)_*[\Sigma_j]))_{j\in J_i},
\]
where the linking number is the usual homological linking number
of a one-cycle and an oriented two-cycle with disjoint supports in $S^4$. Put $H_i=\operatorname{im}\lambda_i$ and
$\Gamma_i=B_i/H_i$. These definitions use the given component
orientations and do not require a normal framing. The linking maps are invariant under link homotopy of the parametrized components:
for any fixed source one-cycle, the two cycles remain disjoint, and
homological linking numbers are invariant under such homotopies.
Alternatively, on each sufficiently short time interval one can move
one cycle and then the other while preserving disjointness: compactness
and the positive separation of the two component images at the initial
time guarantee the required disjointness throughout that interval. For
unparametrized oriented sources, $H_i$ is unchanged by a change of
parametrization.

The preferred loop-longitudes and their generating systems in
\cite[Definitions~2.9--2.10, p.~11]{AMYMilnor23} encode the same
abelian transport through their off-diagonal meridian coordinates.
Indeed, the preferred normalization changes only the $i$th
meridian coordinate of a loop on $\Sigma_i$, and its $j$th coordinate,
$j\ne i$, is its linking number with $F_j$. For an embedded
surface-link, these coordinates are exactly the length-two Milnor
maps $M_L^{ji}$ of \cite[Definition~3.11, Theorem~3.12, p.~19,
and Definition~3.20, p.~21]{AMYMilnor23}, where the superscript
records the full indexing sequence $ji$. In particular,
\[
 \lambda_i=(M_L^{ji})_{j\in J_i},\qquad
 \nu_L(ji)=\gcd\{M_L^{ji}(a):a\in H_1(\Sigma_i;\Z)\}.
\]
The second equality is the length-two case of
\cite[Definitions~3.2 and~3.13, Remark~3.3, pp.~16--19]{AMYMilnor23};
we use the nonnegative gcd, including zero for the zero subgroup.
Indeed, the degree-one Magnus coefficient of a word is its meridian
exponent sum, and $\Delta(ji)=0$ by the cited Remark~3.3. For immersed
surface-link maps the same off-diagonal coordinates are obtained
from the reduced loop-longitudes, since quotienting by the normal
closure of the $i$th meridian and by the reduced relations leaves
the other abelian meridian coordinates unchanged; see
\cite[Definition~4.6 and Proposition~4.8, p.~25; Definition~4.10
and Corollary~4.12, p.~26]{AMYMilnor23}.
Thus $H_i$ is the image of the joint length-two map, not the full
reduced peripheral system. The individual coordinate
images need not determine the joint subgroup $H_i$ when $r\geq3$.
For example, the subgroups $\Z(1,1)$ and $\Z(1,-1)$ of $\Z^2$
have identical coordinate images. Their quotient groups are abstractly
isomorphic, but they are different as quotients of $\Z^2$,
since the kernels of the quotient maps are different. This is a purely algebraic comparison,
not an assertion that both lattices occur for a prescribed surface-link.

Concretely, choose an integral basis of $H_1(\Sigma_i;\Z)$ and
form the integer matrix whose columns are the corresponding vectors
of linking numbers with the other components. Its column lattice
is $H_i$, and its cokernel is $\Gamma_i$. The Smith normal form gives
a presentation of $\Gamma_i$; to retain the prescribed meridian coordinates, one must also retain the quotient map from $B_i$.
The same calculation applies to immersed representatives, with the
homological definition of $\lambda_i$ above and without any preferred
normal framing.

For $p\in\Sing(F_i)$, choose a path in $\Sigma_i$ joining the two
preimages of $p$. Its image is a closed loop; let $k_p\in B_i$ be
the vector of its linking numbers. Its class $\bar k_p$ in $\Gamma_i$
is independent of the choice of path, since the difference between two paths
is a closed one-cycle on the source; interchanging the preimages negates
this class. In the integral group ring of $\Gamma_i$ put
\begin{equation}\label{eq:new-multikirk}
 \mathcal K_i(L)=\sum_{p\in\Sing(F_i)}\epsilon_p
  (\mathbf t^{\bar k_p}+\mathbf t^{-\bar k_p}-2\mathbf t^0),
 \qquad \mathbf t^u\mathbf t^v=\mathbf t^{u+v}.
\end{equation}
When every source is a sphere, $H_i=0$ and this is the usual
abelianized self-intersection expression in $r-1$ variables.
For $r=2$ and spherical sources, it is exactly \eqref{eq:kirk}.
For spherical sources, this expression is the abelianization of the symmetric
self-intersection expression in \cite[Section~2.3, p.~7, the displayed
definition of $\sigma_i(L)$ and Remarks~2.15--2.17]{AMYKirk23}; see also
\cite{Li99,Stirling23}. Equation~(2.5) on p.~6 of \cite{AMYKirk23}
is the one-sided two-component formula; the symmetric expression
on p.~7 uses both inverse labels. Moreover, if $\iota$ is the
additive involution of $\Z[B_i]$ defined by
$\iota(\mathbf t^v)=\mathbf t^{-v}$, then the additive map
$1+\iota$ sends Melikhov's Kirk--Koschorke invariant, which is valued
in the quotient by the subgroup generated by
$\mathbf t^v-\mathbf t^{-v}$, to our $\mathcal K_i$
\cite[slide~15, PDF pp.~39--43]{Melikhov22}. This map is well defined
because it annihilates each generator of that subgroup; it is injective
on the quotient since each inversion orbit of $B_i$ contributes one
free generator (the identity is sent to twice the identity).
Thus $\mathcal K_i$ is not a new invariant for spherical sources. The contribution
here is the finite-quandle realization and, for positive-genus
sources, the quotient $\Gamma_i$, which controls the indeterminacy caused by the choice of paths.

\begin{remark}[Equivariant intersection interpretation]\label{rem:new-cover}
Let $M_i=S^4\setminus\bigcup_{j\ne i}F_j$. For a generic immersion
$f_j$, the image is obtained from its connected closed oriented
source by identifying finitely many disjoint pairs of points.
Its integral cohomology in degree two is $\Z$. To see this, for the source
and its image, take the relative cohomology groups with respect to
the finite sets of double-point preimages and double points,
respectively. The quotient map induces an isomorphism on these
relative groups, as the spaces obtained by collapsing the respective
finite sets to one point agree. In degree two, these relative groups
are identified with the absolute groups by the exact sequences of the pairs.
If there are no double points, the assertion follows directly from
embeddedness. The generator evaluates to $1$ on the image of the
oriented fundamental class.
The images of the generic immersions are compact locally contractible
spaces: at an ordinary point the image is locally a disk and at a double
point it is locally two transverse disks. Alexander duality
\cite[Corollary~3.45]{Hatcher02} identifies $H_1(M_i;\Z)$ with $B_i$ via
linking with the oriented fundamental cycles. The positive meridians at
regular points map to the standard basis vectors, since each bounds a
small oriented transverse disk meeting precisely its own component
once, with positive sign. Moreover, $M_i$ is path-connected, again by
Alexander duality (in degree zero). Let $\widetilde M_i\to M_i$ be the
connected regular cover associated with the kernel of the epimorphism
$\pi_1(M_i)\to B_i\to\Gamma_i$. By the definition of $H_i$, the image of $\pi_1(\Sigma_i)$ in
$\Gamma_i$ is trivial, so, by the lifting
criterion \cite[Proposition~1.33]{Hatcher02}, $f_i$ lifts to a
map $\widetilde f_i$ of the closed surface. The deck transformations
preserve the orientation pulled back from $M_i$.
Choose a generic and sufficiently small normal section of the lifted
immersion that is transverse to the zero section, and use it to obtain a
pushoff $\widetilde f_i^+$ transverse to the relevant translates.
The section is not required to be nowhere zero. With the convention
that $I$ counts signed intersections of compact mapped surfaces
with multiplicity, the equivariant intersection expression is
\[
 \sum_{g\in\Gamma_i} I(\widetilde f_i,g\widetilde f_i^+)\mathbf t^g.
\]
The sum is finite because the deck action is properly discontinuous
and both images are compact.
At a double point $p$ with preimages $a$ and $b$, the two lifted image
points differ by the deck element $\bar k_p$ or its inverse, as the
path-lifting description of deck labels shows. A small normal pushoff
produces two intersections, one from each ordered pair of local
branches, both with sign $\epsilon_p$, at the two mutually inverse deck labels.
If those labels coincide (as happens for the identity or an element of
order two), the two local intersections are still counted with
multiplicity. Away from the double-point neighborhoods the only
intersections are the transverse zeros of the normal section, at the
identity; their signed sum is the normal Euler number. Forgetting the
labels gives the ordinary self-intersection in $S^4$, which is zero.
The normal Euler term is therefore $-2\sum_p\epsilon_p$, and
\eqref{eq:new-multikirk} follows.
The description is independent of the choice of lift because $\Gamma_i$
is abelian, and no division by two is involved. More explicitly, if
$C=(\widetilde f_i)_*[\Sigma_i]$, then the expression above is
$\sum_{g\in\Gamma_i}(C\cdot g_*C)\mathbf t^g$, where the dot denotes
the ordinary intersection pairing of compact homology classes in the
oriented cover. In particular its augmentation is zero, since the
pushforward of $C$ to $S^4$ represents zero in $H_2(S^4;\Z)$.
This is a Wall-type calculation in the specified abelian cover; compare
\cite[Theorem~2.5]{Stirling23} for spheres and
\cite[Sections~2.2--2.3]{KPRT24} for the general equivariant intersection
and self-intersection formalism for compact surfaces. The use of the
quotient $B_i/H_i$ here ensures that the active component lifts to the cover as a closed surface;
we do not identify our polynomial with the full nonabelian
self-intersection invariant for a source of positive genus.

This interpretation also gives a direct proof of the link-homotopy
invariance of \eqref{eq:new-multikirk}. By compactness, a link homotopy
can be subdivided into sufficiently short time intervals so that the
component images remain disjoint even if their time parameters are
varied independently in any one interval. More precisely, the
minimum separation of distinct images at equal times is positive,
and uniform continuity controls their movement on short intervals.
After a relative smooth approximation and a generic choice of subdivision
points, replace each interval by successive homotopies of the
individual components, keeping all the others fixed. All intermediate
endpoint maps can be taken to be self-transverse immersions.

If only a component $j\ne i$ moves, the double points of $f_i$ and the
chosen source paths remain fixed. Each linking number entering $\lambda_i$
and the vectors $k_p$ is unchanged because the cycles remain disjoint throughout
that motion. In particular, $H_i$, the meridian quotient map and every
summand of \eqref{eq:new-multikirk} are unchanged.
If instead $f_i$ moves with all other components fixed, $M_i$ and
$\widetilde M_i$ are fixed. By the covering homotopy property
\cite[Proposition~1.30]{Hatcher02}, the homotopy of $f_i$ lifts to a homotopy in the cover
starting at $\widetilde f_i$.
The lifted oriented fundamental cycles at the two ends of the homotopy represent
the same compact singular homology class in $H_2(\widetilde M_i;\Z)$.
Each sufficiently small pushoff represents that same class.
For each deck transformation $g$, the intersection number of these
compact classes is therefore invariant under the homotopy, since it is given by the
intersection pairing in the oriented four-manifold $\widetilde M_i$. This argument
uses compact chains (the homotopy tracks are compact), so it is also valid
for an infinite cover. The cover is the same at the two ends,
with the same specified deck group $\Gamma_i$. Hence each coefficient
of the equivariant intersection expression is unchanged.
Together these two cases prove invariance for the entire link
homotopy, without any identification of different complements.
The finite-target realization below gives a compatible diagrammatic
interpretation.
\end{remark}

\subsection{Finite realization and recovery}

\begin{theorem}[Finite realization with monodromy]\label{thm:new-multikirk}
Let $G$ be a finite abelian group and $\beta\colon B_i\to G$ a surjective
homomorphism. There is a quasi-trivial quandle of order $|G|+r-1$
and a singular ordinary coboundary with coefficients in $\Z[G]$
with the following properties. Consider the colorings in which the $i$th component
is colored in the orbit $G$ and each other component $j$ is
colored by its designated singleton $b_j$.
\begin{enumerate}
\item Such colorings exist if and only if $\beta(H_i)=0$. When they
exist, there are exactly $|G|$ of them.
\item In this case, $\beta$ descends to $\bar\beta\colon\Gamma_i\to G$;
every prescribed coloring has weight $\bar\beta_*(\mathcal K_i(L))$,
where $\bar\beta_*$ is the induced group-ring homomorphism.
The restricted state-sum is
\[
 |G|[\bar\beta_*(\mathcal K_i(L))]\in\Z[\Z[G]].
\]
\end{enumerate}
In particular, the existence of these colorings and their restricted
state-sum are invariant under link homotopy of ordered, oriented surface-link maps.
\end{theorem}
\begin{proof}
Use the disjoint union $Y=G\sqcup\{b_j:j\in J_i\}$ with
\[
 u*b_j=u+\beta(e_j)\quad (u\in G),\qquad
 s*t=s\quad\text{in all remaining cases}.
\]
The right translations commute and satisfy $R_{s*t}=R_s$, so this
is a quandle by the same verification as for \eqref{eq:quandle}.
The surjectivity of $\beta$ makes $G$ a single inner orbit, and each
$b_j$ is a singleton orbit. This includes the case $G=0$, with all
these singleton orbits still distinguished as subsets of the disjoint
union. The quandle $Y$ is a special case of the standard $2$-nilpotent quandle
construction of \cite[Theorem~6.2, p.~33]{Darne26}, with the opposite
convention for the order of the two arguments. More explicitly, on the
free abelian group with basis indexed by all $r$ designated orbits,
take the stabilizer of the active orbit to be the kernel of the map
sending the $i$th basis vector to zero and the $j$th basis vector to
$\beta(e_j)$ for $j\ne i$. Take the entire free abelian group as the
stabilizer of each singleton orbit. See also the earlier classification
of finite abelian quandles in \cite[Sections~2--5]{LebMort21}.
The operation within each orbit is trivial. Define the symmetric weight on $G\times G$ by
\[
 \rho(u,v)=\mathbf t^{v-u}+\mathbf t^{u-v}-2\mathbf t^0\in\Z[G]
\]
and set it equal to zero on all remaining pairs. It vanishes on the diagonal
and is invariant under simultaneous right translations, so
Lemma~\ref{lem:weights} gives the required singular coboundary.

For a generic path $\gamma$ on the $i$th source, let
$N_i(\gamma)\in B_i$ be the vector whose $j$th coordinate is the signed number
of undercrossings of $\gamma$ under sheets of the $j$th component. These counts
are additive under concatenation and change sign under path reversal.
The swept-chain argument of Lemma~\ref{lem:transport} applies to each
oriented source $\Sigma_j$ in place of the sphere, because its
fundamental cycle is closed. For every closed image path, the resulting
vector is its linking vector multiplied by one common sign
$\eta\in\{1,-1\}$, fixed by the convention for right translations;
the local orientation comparison is the same for every $j$.
The active color changes along $\gamma$ by $\beta(N_i(\gamma))$,
so the monodromy around a closed source path is translation by
$\eta\beta(\lambda_i([\gamma]))$. A translation of $G$ has a fixed
point only if it is the identity. Thus a coloring exists only if
$\beta(H_i)=0$. If this condition holds, assign an arbitrary initial
color in $G$ and transport it along paths. Independence of the choice of path
follows from the same monodromy computation. The resulting colors
satisfy all crossing and singularity relations, and the other
components have their required constant colors. Hence there are
exactly $|G|$ colorings.

At a double point on $F_i$, the difference of the colors is
$\pm\beta(k_p)$. The weight is insensitive to the sign and agrees
with the pushforward of the corresponding term of
\eqref{eq:new-multikirk}. The other components contribute zero.
Apply Lemma~\ref{lem:weights} to obtain the asserted evaluation.
By the homological
argument following the definition of $H_i$ and the equivariant intersection argument in
Remark~\ref{rem:new-cover}, the data on the right are link-homotopy invariants. Alternatively, the coloring correspondence
and the per-coloring singularity-weight invariance established in
\cite[Theorems~A and~C, pp.~11--14]{Mar26} give the same conclusion:
local color extensions agree outside the move region, so that the
assigned inner orbits are preserved on the connected sources.
The weight $\rho$ is defined on all pairs and meets the hypotheses
of \cite[Definition~2.6, p.~14]{Mar26}. The earlier argument of
Section~\ref{sec:prelim} and the swept-chain argument apply in an
orientation-preserving four-space chart. For a smooth link homotopy,
the tracks of its components in $S^4$ have measure zero by Sard's
theorem, so one such chart can be chosen for the whole homotopy.
By compactness, a relative smooth approximation preserves the disjointness of different
components.
\end{proof}

\begin{remark}[Identifying auxiliary colors]\label{rem:compressed-target}
The target in Theorem~\ref{thm:new-multikirk} can be made smaller
when several auxiliary components induce the same translation.
Put $D=\{\beta(e_j):j\in J_i\}\subset G$ and replace the singleton
colors $b_j$ by one color $b_d$ for each $d\in D$. On the disjoint
union $G\sqcup\{b_d:d\in D\}$ use $u*b_d=u+d$ for $u\in G$ and
$s*t=s$ otherwise. This is the quotient of the previous target
obtained by identifying the singleton colors that induce the same translation.
As before, its right translations commute and satisfy
$R_{s*t}=R_s$, so it is a quandle. The orbit $G$ is unchanged because $D$ generates it.
The weight $\rho$ of the theorem descends to this target. Prescribe the
color $b_{\beta(e_j)}$ on component $j$. The resulting colorings correspond
bijectively to the original prescribed colorings: the active
component has exactly the same coloring equations, and every
auxiliary component is assigned its prescribed constant color.
Hence the existence condition, the multiplicity $|G|$, and the
state-sum formula are unchanged. The compressed target has order
$|G|+|D|$, which can be strictly smaller than $|G|+r-1$.
This observation concerns prescribed-orbit state-sums, not the
unrestricted sum over all colorings.
\end{remark}

\begin{corollary}[Recovery of the monodromy quotient and polynomial]\label{cor:new-multi-recovery}
For fixed $r$ and $i$, the family of existence data and restricted
state-sums of Theorem~\ref{thm:new-multikirk}, indexed by all surjective
homomorphisms $\beta\colon B_i\to G$ to finite abelian groups, with the
other components assigned their designated singleton colors $b_j$,
determines both the subgroup $H_i\subset B_i$ in the specified meridian
lattice and $\mathcal K_i(L)\in\Z[\Gamma_i]$, with the quotient map
$B_i\to\Gamma_i$ retained. In particular, $\mathcal K_i$ is invariant
under link homotopy of ordered, oriented surface-link maps. If all components are spheres, the targets with
$G=(\Z/m)^{r-1}$, where $m$ runs through any unbounded set of moduli and the other components are assigned their distinct
singleton colors, suffice to recover the full multivariable
polynomial.
\end{corollary}
\begin{proof}
The group $B_i/H_i$ is finitely generated abelian and residually
finite. More explicitly, it is a direct sum of a free abelian group
of finite rank and a finite abelian group. A nonzero free coordinate
can be detected by reduction modulo a sufficiently large integer,
and a nonzero torsion coordinate is detected in the finite summand.
Thus $H_i$ is the intersection of the kernels of all finite
quotients $\beta\colon B_i\to G$ with $\beta(H_i)=0$. The existence data
identify precisely these quotients as maps from the specified
meridian lattice. This uses the
existence data even if $\mathcal K_i=0$: an empty prescribed coloring
set gives the zero state-sum, whereas a nonempty one then gives
$|G|[0]$. An unindexed multiset of numerical evaluations is not the
recovery data asserted here. Once $H_i$ is determined, the
nonempty state-sums determine the pushforwards of $\mathcal K_i$
to every finite quotient of $\Gamma_i$. If two elements of
$\Z[\Gamma_i]$ differ, their difference has finite nonempty support.
These finitely many support elements can be separated in a single finite
quotient: take a finite quotient separating each pair,
and replace their product by the image of $\Gamma_i$ in it. No cancellation between
different support elements can occur there. This proves injectivity
of the family of group-ring quotient maps, including when
$\Gamma_i$ has torsion. Finally, for spherical sources we have $H_i=0$, and
reduction of all $r-1$ free coordinates modulo any sufficiently
large $m$ separates any given finite set of exponent vectors.
\end{proof}

\begin{remark}[A fixed family of finite abelian target quotients]
The recovery assertion remains true if one uses only the canonical
quotients $\beta_{m,K}\colon B_i\to (B_i/mB_i)/K$, where $m$ runs
through any divisibility-cofinal set of positive integers and $K$
runs through all subgroups of $B_i/mB_i$. Here ``divisibility-cofinal''
means that each positive integer divides at least one of the chosen
moduli (for example, the factorials). Indeed, every finite abelian
quotient of $B_i$ has a finite exponent $e$ and factors through
$B_i/mB_i$ whenever $e$ divides $m$. It therefore occurs in this
family up to an isomorphism of the finite target preserving the
marked meridian map. For each fixed $m$, the smallest subgroup $K$
for which the prescribed coloring set is nonempty is exactly the
image of $H_i$ in $B_i/mB_i$. This follows directly from the existence criterion
$\beta_{m,K}(H_i)=0$. Thus the data also recover all congruence
images of $H_i$. Mere unboundedness of the chosen moduli is sufficient
for the spherical polynomial assertion of the corollary, but the
stronger divisibility condition is used here to accommodate torsion.
\end{remark}

\subsection{Comparison with higher-order invariants and mixed terms}

\begin{proposition}[A limitation of the abelian translation sector]
\label{prop:amy-translation-limit}
For each $r\geq3$, there is an infinite family of ordered, oriented
embedded surface-links, each with $r-1$ spherical components and one torus component,
that are pairwise distinct up to link homotopy but have identical data in Corollary~\ref{cor:new-multi-recovery}
for every component.
In contrast, for the two-component sphere--torus members of the same
construction, the existence of prescribed translation colorings distinguishes the members.
\end{proposition}
\begin{proof}
We use the surface-links $B_r^a$ of Audoux, Meilhan and Yasuhara,
where $a\geq1$ is an integer; in their notation these are the surface-links $B_n^m$ with $n=r$ and $m=a$, defined there for every $n\geq2$. Their construction, the two torus
loop-longitudes, and the pairwise link-homotopy distinction are
already established in \cite[Section~5.1, Proposition~5.1 and its
proof, p.~27]{AMYMilnor23}. It remains to evaluate our translation data
on that family.
The first $r-1$ components form a trivial spherical link, and the
last component is a torus surrounding a loop in its complement.
For $r\geq3$ the loop represents the $a$th power of an iterated
commutator of the $r-1$ meridians. A generating system of torus loop-longitudes consists of that word and the trivial word. Both have trivial abelianization, so $H_r=0$; also $H_i=0$ for every spherical source.
All components are embedded, so $\mathcal K_i=0$ for every $i$.
By Theorem~\ref{thm:new-multikirk}, every prescribed finite translation coloring exists, and the corresponding state-sum is $|G|[0]$, independently of $a$.
These are also the data of the split union of $r-1$ trivial spheres
and a trivial torus. On the other hand, by the cited proposition, the nonrepeated Milnor
loop-invariant $\nu_{B_r^a}(12\cdots r)$ equals $a$;
its link-homotopy invariance is \cite[Corollary~4.12, p.~26]{AMYMilnor23}.
The members are therefore pairwise distinct up to link homotopy.

For $r=2$, the word in the same construction is the $a$th power
of the single meridian. Thus the torus has $H_2=a\Z$ and the sphere
has $H_1=0$. All self-intersection expressions still vanish.
For $m\geq2$, the torus admits the prescribed $\Z/m$-orbit coloring
if and only if $m$ divides $a$. The divisibility data determine
$a$ (if no such modulus exists, then $a=1$). This proves the
second assertion.
\end{proof}

The proposition identifies a limitation of the translation targets constructed here. In contrast, Corollary~\ref{cor:nb-B} below shows that
finite nonabelian permutation targets distinguish the same family. The proposition also gives a partial answer at the abelian
level to the reduced-peripheral-system question of
\cite[Open questions, p.~22]{Mar26}: the joint degree-one longitude
image can be recovered, but higher-order longitude information need
not be recoverable. For classical links, the relationship between the reduced
fundamental quandle and the weak reduced peripheral system was
established in \cite[Theorem~7.22 and Corollary~7.29]{Darne26}; links with the same reduced peripheral system are characterized, diagrammatically and in terms of ribbon solid tori in $4$-space, in \cite{AM24}.
The present result concerns instead the recovery of the joint abelian longitude image of a surface-link map from finite translation colorings.

\begin{remark}[Comparison with higher-order monodromy]
Audoux, Meilhan and Yasuhara discuss higher-genus sources in
\cite[Section~6.2, pp.~22--23]{AMYKirk23}. They point out two
additional issues for the nonabelian construction: relations coming
from loop-longitudes in the reduced complement group, and path-choice
indeterminacy for double-point loops on a non-simply-connected source.
The reduced Chen--Milnor presentation underlying the first issue is
\cite[Theorem~4.7, p.~25]{AMYMilnor23} (with the nilpotent version in Theorem~2.23 of that paper).
In \cite[Section~6.2, p.~23]{AMYKirk23}, lower-order Milnor vanishing
hypotheses are used to control truncated Magnus expansions.
Our abelian construction takes a different approach: the second
issue is removed by passing from $B_i$ to $B_i/H_i$, and,
after abelianization, the commutator relations impose no further relations.
No vanishing assumption on the Milnor loop-invariants is needed for
Theorem~\ref{thm:new-multikirk}. We do not claim that the resulting invariant
recovers the nonabelian truncated Magnus invariants.
\end{remark}

\begin{remark}[Abelianization of the based higher-order invariant]
\label{rem:amy-norm}
Suppose that all source components are spheres. Let $S_i(L)$ denote the
based invariant of \cite[equation~(2.1) and Theorem~2.10, p.~4]{AMYKirk23},
and let $a_i\colon\Z[\RF_{r-1}]\to\Z[B_i]$ be the group-ring map induced
by abelianization in the chosen meridian coordinates. With the additive involution
$\iota$ defined after \eqref{eq:new-multikirk},
\[
 \mathcal K_i(L)=(1+\iota)a_i(S_i(L)).
\]
Indeed, a double point contributes $\epsilon_p(g_p-1)$ to $S_i$,
where $g_p$ is the preferred positive representative of its double-point
loop. Its abelianization has exponent vector either $k_p$ or $-k_p$.
Applying the additive symmetrization $1+\iota$ gives exactly the
corresponding summand in \eqref{eq:new-multikirk}. The formula is
independent of the basing: conjugating meridians acts trivially on
abelianization, and changing the preferred orientation does not
change the symmetric contribution. Compare
\cite[Remarks~2.15--2.17, p.~7]{AMYKirk23}.
Consequently, for spherical sources, all the restricted translation state-sums in
Theorem~\ref{thm:new-multikirk} factor through
this symmetrized abelianization of the based higher-order invariant.
Here $1+\iota$ is an additive operator, not a ring homomorphism.
\end{remark}

\begin{remark}[Pairwise restrictions and mixed terms]\label{rem:new-mixed}
For spherical sources, setting every variable except $x_j$ equal to
one in $\mathcal K_i$ projects each exponent vector onto its $j$th coordinate,
and therefore gives the Kirk polynomial of the $i$th component of the
sublink map $(F_i,F_j)$. When $r\geq3$, these specializations do
not determine an arbitrary symmetric augmentation-zero polynomial.
For example, for distinct $j,k\in J_i$, the polynomial
\[
 x_jx_k+x_j^{-1}x_k^{-1}-x_j-x_j^{-1}-x_k-x_k^{-1}+2
\]
is nonzero, but all of its one-coordinate specializations vanish.
It remains nonzero after simultaneous reduction modulo any $m\geq2$; for $m=2$ it becomes $2(x_j-1)(x_k-1)$.
This example is algebraic; we do not assert that this particular
polynomial is realized by a link map. Mixed terms in the abelian multivariable
Kirk invariant were already studied by Li \cite{Li99}.

There is a separate limitation arising from abelianization itself.
The noninjectivity of the spherical Kirk--Koschorke invariant for
more than two components is stated in \cite[slide~15, Theorem~1]{Melikhov22}.
An explicit example is provided by \cite[Theorem~1.1, p.~2]{Stirling23}:
the based triple displayed there is
\[
 \bigl(z(s-1)+z^{-1}(s^{-1}-1),\ 0,\
 x(1-u)+x^{-1}(1-u^{-1})\bigr),
\]
where $x,y,z$ are the meridians of the first, second and third spheres, as in \cite{Stirling23}, and where $s=[y,z]$ and $u=[x,y]$; this $z$ is unrelated to the variable $z=2-x-x^{-1}$ of Section~\ref{sec:prelim}. Abelianization sets the commutators
$s$ and $u$ equal to the identity and hence gives zero on every component. Thus
all the restricted translation state-sums of
Theorem~\ref{thm:new-multikirk} agree with those of the unlink,
although the cited theorem proves that the link map is not
link-homotopically trivial. The same conclusion holds for any number
$r>3$ of spheres by adjoining split unknotted spheres: their own
polynomials vanish, the old double-point labels have zero coordinates
for the new meridians, and a link homotopy to the unlink would restrict
to one for the original three-component map.
For the family $Y[n]$ of \cite[Section~5.2, Figure~8 and Lemma~5.1,
pp.~17--18]{AMYKirk23}, with $n\geq3$, the based invariant of the
$n$th component is $g_n-1$, where $g_n$ is an iterated commutator
of the other meridians. Thus $a_n(g_n)=1$, and
Remark~\ref{rem:amy-norm} gives $\mathcal K_n(Y[n])=0$.
Nevertheless, by their Lemma~5.1, the length-$(n-1)$ coefficient invariant
$\widetilde\kappa_{Y[n]}(1\cdots n-1;n)$ equals one. Hence all restricted abelian translation state-sums on
this component are trivial in the sense that their values are
$|G|[0]$, although a higher-order invariant of that component is
nonzero. This is a componentwise assertion, not a claim that the
translation state-sums on every other component vanish.
The loss of information is also related to the cancellation
observed in \cite[Remark~5.2, p.~18]{AMYKirk23} for reduced Magnus
expansions of the symmetric nonabelian invariant. The family $Y[n]$ is
nevertheless detected by the nonabelian permutation targets of
Section~\ref{sec:nonabelian}; see Proposition~\ref{prop:nb-Y}.
\end{remark}

\begin{example}[A geometric mixed-term state-sum]\label{ex:melikhov-mixed}
Melikhov presents a fibered disk link map $h$ with three components and computes its signed abelian self-intersection polynomial; see \cite[slides~31--33, especially slide~33, PDF p.~85]{Melikhov22}.
In his notation the unsymmetrized Laurent-polynomial expression is
$\Sigma^{\mathrm{ab}}(h)$, defined on slide~15 (PDF p.~43); the
spherical invariant $\sigma^{\mathrm{ab}}(\widehat h)$ is instead
valued in the additive quotient identifying each exponent vector
with its negative. Both expressions are displayed on slide~33.
The fibered disk link map is the trace of a self-link-homotopy of the
trivial string link, with the endpoints fixed. Take a compact product
four-ball $I^2\times D^2$ containing the movie, with $D^2$ large enough
that the string endpoints lie in its interior. The boundary curves
are the boundaries of the reference product disks
$I^2\times\{p_j\}$, where the $p_j$ are distinct interior points of $D^2$.
They form an unlink in the boundary three-sphere: choose mutually
disjoint arcs in $D^2$ joining the $p_j$ to distinct boundary points
$q_j$; the annuli obtained as products of $\partial I^2$ with those arcs, capped by the disks
$I^2\times\{q_j\}$, give disjoint spanning disks in the boundary.
After arranging product collars at the boundary, cap the curves by
mutually disjoint embedded disks in a second four-ball to obtain a
spherical link map $L=\widehat h$ in $S^4$. Smoothing the seams
introduces no double points. The loops used for the movie calculation lie in the interior time
slices. To compare their labels with those of the closed surfaces,
choose a bounding two-chain for each loop in its three-dimensional
slice, transverse to the curves of the other components in that slice.
The chain may be chosen in the interior of the spatial ball, and hence
misses the capping ball. Its intersections with the other surface
tracks have the same multiplicities as the corresponding intersections
with the slice curves, with signs fixed by the movie orientation
convention. Thus the linking exponents are those of the movie (up to
inversion of the corresponding meridian if its orientation is reversed).
We orient the components in accordance with the cited calculation.
We label by $1$ the component with the nonzero polynomial, and denote the meridians of the other
two components by $x$ and $y$ (his $t_2$ and $t_3$). With the choices made in that movie, the signed
polynomial before identifying opposite exponents is
\[
 P(x,y)=(1-x)^2(1-y),
\]
and the analogous polynomials on the other two components vanish.
Applying the additive symmetrization $1+\iota$ to the
unsymmetrized Laurent-polynomial expression (not taking a second
symmetrization of an already symmetric representative) gives, in our
convention,
\[
 \mathcal K_1(L)=P(x,y)+P(x^{-1},y^{-1}),\qquad
 \mathcal K_2(L)=\mathcal K_3(L)=0.
\]
The first polynomial is nonzero, since the coefficient of $x^2y$
is $-1$. Setting either $x$ or $y$ equal to one gives zero, so every
two-component sublink map has both Kirk polynomials zero and, by \cite[Theorem~1.2, p.~672]{ST19}, is
link-homotopically trivial.

For $m\geq3$, the coefficient of $x^2y$ survives in $\Z[G]$ for
$G=(\Z/m)^2$: the $y$ and $y^{-1}$ residues are distinct, and the
$x$-exponents $0$, $1$ and $2$ within $P(x,y)$ have distinct residues.
For $m=2$, the reduced polynomial is $4(1-x)(1-y)$, again nonzero.
Theorem~\ref{thm:new-multikirk} therefore detects the mixed terms on the
first component with a translation quandle of order $m^2+2$ for
every $m\geq2$, although the restricted state-sums of
all two-component sublink maps are trivial.

A smaller target suffices to distinguish $L$ from the unlink. Take
$G=\Z/2$ and let $\beta\colon\Z^2\to G$ send both meridians to $1$.
By Remark~\ref{rem:compressed-target}, the two auxiliary singleton
colors may be identified, which gives exactly the three-element quandle
$X_2$ of \eqref{eq:quandle}. Color component $1$ in the two-element
orbit and both auxiliary components by $b$. There are exactly two
such colorings, because all sources are spheres and hence $H_1=0$.
Write $A_2=\Z[t,t^{-1}]/(t^2-1)$ for the coefficient ring (with $t$
in place of $x$). Substitution of $x=y=t$ gives
\begin{equation}\label{eq:melikhov-diagonal}
 \beta_*(\mathcal K_1(L))=2(1-t)^3=8(1-t)\ne0\quad\text{in }A_2.
\end{equation}
Here $(1-t)^2=2(1-t)$, and $1$ and $t$ form an integral basis of $A_2$.
For the ordinary coboundary $\psi_2$ constructed in
Section~\ref{sec:construction}, with its coefficient variable
renamed $t$, the restricted three-component state-sums are
\[
 \Phi_{X_2,1}(L)=2[8(1-t)],\qquad
 \Phi_{X_2,1}(U_3)=2[0],
\]
where $U_3$ is the ordered three-component spherical unlink and
$\Phi_{X_2,1}$ denotes the sum with the indicated orbit restrictions.
These are distinct in $\Z[A_2]$; note that the coefficient ring $A_2$ has
characteristic zero, not two. The three-color evaluation is the
diagonal specialization of the two-variable expression, not a
recovery of its full coefficient table. The geometric construction
is due to Melikhov; the finite-quandle evaluations follow from our
recovery formula.
\end{example}

\begin{corollary}[Minimal number of colors for coboundary detection]\label{cor:melikhov-minimal}
Three is the least cardinality of a quandle for which an ordinary
three-coboundary can distinguish the link map of
Example~\ref{ex:melikhov-mixed} from the unlink by a nonzero triple-chain
evaluation, even if arbitrary abelian coefficient groups are allowed.
\end{corollary}
\begin{proof}
The upper bound is \eqref{eq:melikhov-diagonal}. On a quandle of
cardinality at most two, every right translation is a permutation
fixing its indexing element, so it is the identity. Such a quandle
is trivial. For a trivial quandle, the two faces in each term of the
differential of Section~\ref{sec:prelim} coincide, so $\partial_*=0$ and
every ordinary coboundary $\delta h=h\circ\partial_3$ vanishes; compare
\cite[Lemma~6.5, arXiv version, p.~14]{CJKLS03}. Thus no smaller quandle can give a nonzero ordinary-coboundary
evaluation. Moreover, a coloring by a trivial quandle is constant
on each connected component, so the numbers of colorings of $L$
and $U_3$ agree, also under any fixed componentwise orbit restrictions.
\end{proof}
Within singular cohomology the lower bound holds for every singular three-cocycle, not only for ordinary coboundaries. On a quandle with at most two elements every pair of colors is admissible, so for $a\ne b$ the generator $(a,b,a)+(b,a,a)$ of $R_3$ equals $(a,b,a)$ in the normalized complex. These are all the nondegenerate triples; hence $\overline C_3(X)=0$ (compare \cite[Proposition~5.2]{Jab26}), and every singular state-sum on such a target is the coloring count. The bound does not exclude state-sums of ordinary cocycles that are not singular but satisfy the antisymmetry for pairs in a common inner orbit required in \cite[Theorem~B]{Mar26}. On a trivial quandle that condition is vacuous, so every normalized three-cocycle on two colors gives a link-homotopy invariant of link maps, counting triple points according to the components of their sheets, in the spirit of \cite[Section~4.1]{Mar26}. We do not decide whether such invariants detect the link map of Example~\ref{ex:melikhov-mixed}.

In fact, the same target $X_2$ and the same ordinary coboundary distinguish this example
from the unlink even without orbit restrictions. The two prescribed
colorings contribute to the coefficient of the nonzero basis element
$[8(1-t)]$ in the unrestricted sum. All coloring multiplicities in
$\Z[A_2]$ are nonnegative integers, so further colorings cannot cancel
that coefficient. For the embedded unlink, every triple-chain evaluation
of an ordinary coboundary is zero by \eqref{eq:boundary}. The
unrestricted sum for the unlink is therefore supported only at $[0]$.
The lower bound of Corollary~\ref{cor:melikhov-minimal} applies to either
kind of sum.

\begin{remark}[Two components of arbitrary genus]
In the two-component case, write $H_i=d_i\Z$ with $d_i\geq0$,
where $d_i=0$ means $H_i=0$. A cyclic target $X_m$ admits the
prescribed colorings of the $i$th component precisely when $m$ divides
$d_i$, with the convention that every positive integer divides zero.
If $d_i=0$, the full Laurent polynomial is recovered just as for spheres.
If $d_i>1$, the single target $X_{d_i}$ recovers the entire expression
in $\Z[\Z/d_i]$. If $d_i=1$, the quotient group is trivial and the
expression vanishes identically; none of the targets $X_m$ with $m\geq2$
admits the prescribed colorings. This gives a precise monodromy
obstruction to the path-independence used in Lemma~\ref{lem:transport}.
\end{remark}

\section{Nonabelian permutation targets and higher-order Kirk data}\label{sec:nonabelian}

The limitations of the abelian translation construction in Proposition~\ref{prop:amy-translation-limit} and Remark~\ref{rem:new-mixed} can be overcome by replacing the translations of an abelian group by the right action of a finite nonabelian group. In particular, ordinary coboundaries can retain the full signed distribution of double-point labels in finite quotients of the reduced free group, before any reduced Magnus expansion of the group ring is taken. We use the reduced group and cut-diagram conventions of \cite[Definition~2.3, Lemma~2.4, and Section~3.2]{AMYKirk23}.

\subsection{Permutation targets and transport}

Fix a component $i$ of an ordered, oriented surface-link map $L$ with $r$ components, put $J_i=\{1,\ldots,r\}\setminus\{i\}$, and write
\[
 \Pi_i=\RG\bigl(\pi_1(S^4\setminus\textstyle\bigcup_{j\ne i}F_j)\bigr).
\]
Here the reduction is with respect to the meridians of the remaining components. For spherical link maps, by \cite[Lemma~2.4]{AMYKirk23}, a basing identifies $\Pi_i$ with the reduced free group $\RF_{J_i}$ on the generators $x_j$ ($j\in J_i$); the reduced-group observation is attributed there to \cite[Section~3.8]{Krushkal12}. In the presence of positive-genus sources we use $\Pi_i$ itself and do not assume that it is a reduced free group.

Let $G$ be a finite group generated by a family $(t_j)_{j\in J_i}$ such that
\begin{equation}\label{eq:nb-reduced}
 [t_j,t_j^g]=1\qquad(j\in J_i,\ g\in G),
 \qquad t_j^g=g^{-1}t_jg.
\end{equation}
Let $C_j$ be a tagged copy of the conjugacy class $t_j^G$. Tags distinguish different indices even if the classes coincide. Let $\Omega$ be a finite transitive right $G$-set. Define
\[
 X(G,\Omega)=\Omega\sqcup\bigsqcup_{j\in J_i} C_j.
\]
Equip this set with the right $G$-action given by the specified action on $\Omega$ and by conjugation on each $C_j$. Define the augmentation $\mu:X(G,\Omega)\to G$ by $\mu(u)=1$ for $u\in\Omega$ and $\mu((j,g))=g$ for $(j,g)\in C_j$. Put
\begin{equation}\label{eq:nb-quandle}
 a*b=a\cdot\mu(b).
\end{equation}

\begin{lemma}[Nonabelian permutation targets]\label{lem:nb-target}
The operation \eqref{eq:nb-quandle} makes $X(G,\Omega)$ a finite quasi-trivial quandle, whose inner orbits are precisely $\Omega$ and the tagged conjugacy classes $C_j$. If $A$ is an abelian group and $\rho_\Omega:\Omega^2\to A$ is a symmetric function that vanishes on the diagonal and is invariant under the simultaneous right $G$-action, its extension by zero to $X(G,\Omega)^2$ is realized by a singular ordinary three-coboundary.
\end{lemma}
\begin{proof}
This is the standard augmented-quandle construction of Joyce \cite[Section~9]{Joyce82} applied to the tagged action above; see also \cite[Section~2.3]{Eis14}. The augmentation satisfies $\mu(a\cdot g)=g^{-1}\mu(a)g$ and $a\cdot\mu(a)=a$. Right translations are bijections, and
\[
 (a*b)*c=a\cdot\mu(b)\mu(c)
 =(a*c)*(b*c),
\]
by the equivariance of $\mu$. The image of $G$ under the right action is the inner automorphism group, because the augmentations include all the generators $t_j$. Thus the indicated sets are exactly its orbits. On $\Omega$ all elements have augmentation one. Two elements of a common class $C_j$ commute by \eqref{eq:nb-reduced}, as one sees by conjugating one of them to $t_j$. Consequently, the operation is trivial within every orbit. The extension of $\rho_\Omega$ is symmetric, vanishes on the diagonal, and is invariant under simultaneous inner automorphisms. Apply Lemma~\ref{lem:weights}. Explicitly, choose any total order on $X(G,\Omega)$ and set $h(a,b)=-\rho_\Omega(a,b)$ if $a,b\in\Omega$ and $a<b$, and zero otherwise. Then $\delta h$ is singular, and its evaluation is the signed sum of the extended weights, by \eqref{eq:coboundary}.
\end{proof}

For this target, prescribe the orbit $\Omega$ on the $i$th component and the orbit $C_j$ on the $j$th component for every $j\ne i$. Denote the resulting restricted state-sum by $\Phi_{G,\Omega,\rho,i}(L)$. All singularity weights on components other than the $i$th vanish. The proof of \cite[Theorem~C]{Mar26} establishes invariance for each coloring under the local moves, with the colors unchanged outside the move region. In particular, the prescribed orbit assignments are preserved, so the restricted sum is an invariant independent of the choice of basing. For spherical sources, this invariance also follows from \cite{AMYKirk23} alone. By Proposition~\ref{prop:nb-transport}, with trivial monodromy in this case, the coloring $(\beta,u)$ contributes $\sum_p\epsilon_p\rho_\Omega(u\cdot\beta(g_p),u)$; by symmetry and invariance of $\rho_\Omega$, this value is unchanged when a single label $g_p$ is inverted. It is therefore determined by $\beta$, $u$ and the based sum $S_i(L)$ of \cite[equation~(2.1)]{AMYKirk23}, which, by \cite[Theorem~2.10]{AMYKirk23}, is a link-homotopy invariant of the based link map. Two basings identify $\Pi_i$ with $\RF_{J_i}$ in ways that differ by an automorphism $\varphi$ sending each $x_j$ to a conjugate of $x_j$, since meridians of one component are conjugate; moving the basepoint of the active source conjugates all labels by a single element, and this conjugation is again such an automorphism (compare \cite[Remarks~2.6 and~4.5]{AMYKirk23}). As $\beta\mapsto\beta\circ\varphi$ is a bijection of the set $\mathcal H_G$ of Proposition~\ref{prop:nb-transport}, the restricted sum over all $\beta\in\mathcal H_G$ and $u\in\Omega$ is unchanged.

\begin{proposition}[Nonabelian transport and monodromy]\label{prop:nb-transport}
Choose based meridians $x_j\in \Pi_i$ and a basepoint on the source of the active component $F_i$. Let $\mathcal H_G$ consist of the homomorphisms $\beta:\Pi_i\to G$ with $\beta(x_j)\in t_j^G$ for all $j\ne i$; surjectivity is not assumed. Let $\mathcal M_i\leq \Pi_i$ be the image of the fundamental group of the active source in the complement of the other components, transported along a chosen whisker and then passed to the reduced group. The prescribed colorings are in bijection with the pairs
\begin{equation}\label{eq:nb-colorings}
 (\beta,u),\qquad \beta\in\mathcal H_G,\quad
 u\in\operatorname{Fix}_\Omega(\beta(\mathcal M_i)).
\end{equation}
For a double point $p$ on the active component, choose paths from the basepoint of the active source to the two preimages. Write $w_p,w'_p\in \Pi_i$ for the corresponding transport words (using compatible diagram whiskers), so that the double-point loop is represented, up to inversion, by $g_p=w_p(w'_p)^{-1}$. In the coloring \eqref{eq:nb-colorings} its weight is
\begin{equation}\label{eq:nb-evaluation}
 \epsilon_p\rho_\Omega\bigl(u\cdot\beta(g_p),u\bigr).
\end{equation}
The value is independent of the choice of paths and the order of the preimages.
\end{proposition}
\begin{proof}
Delete the active component from the cut-diagram and erase all cuts on
auxiliary sources labeled by its regions. Such a cut has equal
auxiliary colors on its two sides, since the augmentation of every
active color is one. Hence erasing those cuts and amalgamating the
incident regions gives a bijection on the auxiliary color assignments
satisfying the crossing equations. The remaining cut-diagram presents
the complement group by its region generators and Wirtinger relations;
see \cite[Definition~3.4 and Notation~3.5, p.~9]{AMYKirk23}.
A genuine double-point commutativity relation on an auxiliary
component is automatic after reduction. The equations for the
remaining cuts are conjugation equations. Thus, by \eqref{eq:nb-reduced}, a coloring by the
tagged conjugacy classes, which assigns to each region meridian the
augmentation of its color, gives a homomorphism into $G$ satisfying the reduced
relations. Conversely, a homomorphism in
$\mathcal H_G$ determines the unique tagged color of each auxiliary
region: the meridians of each connected auxiliary source are conjugate to
its chosen meridian. The reduced relations hold for every such
homomorphism, and admissibility at singular pairs follows from
quasi-triviality. Restoring the erased cuts with equal colors on their
two sides introduces no further choices or constraints. This proves
the claimed auxiliary-coloring correspondence. For the path-word
calculation, take the region-meridian whiskers and the active-source
whisker compatible with the cut-diagram basing. Other choices are
obtained by changing the marked meridians and transporting the initial
color along the corresponding change of whisker; the correspondence is
relative to those choices.

Along a path on the active source, the successive signed undercrossings multiply the color on the right by the corresponding meridian images. Undercrossings beneath the active component itself contribute the identity. The ordered product is the path word of \cite[Section~3.2, Lemma~3.6]{AMYKirk23}; the usual Wirtinger path calculation identifies the closed words with the images of the source loops in the complement of the deleted sublink. In particular, $\mathcal M_i$ is the monodromy subgroup. The color transported from $u$ is independent of the choice of path precisely when $u$ is fixed by $\beta(\mathcal M_i)$. This proves both existence and uniqueness of the active colors once $(\beta,u)$ is fixed. At a singular point, the two active colors are $u\cdot\beta(w_p)$ and $u\cdot\beta(w'_p)$, and admissibility is automatic by quasi-triviality. Simultaneous right multiplication by $\beta(w'_p)^{-1}$ gives \eqref{eq:nb-evaluation}. Changing the paths multiplies $w_p$ and $w'_p$ on the left by monodromy elements, which do not change the transported colors. Swapping the paths swaps the original pair and hence leaves the weight unchanged by symmetry.
\end{proof}

\begin{remark}[Finite nonabelian monodromy beyond the regular action]\label{rem:nb-marks}
For a fixed auxiliary representation $\beta$, take $\Omega=K\backslash G$ with its natural right action, for each subgroup $K\leq G$. The active coloring count is
\[
 \#\{Kg\in K\backslash G:g\beta(\mathcal M_i)g^{-1}\subset K\}.
\]
The pattern of vanishing and nonvanishing of these counts alone determines the conjugacy class of $\beta(\mathcal M_i)$ among subgroups of $G$. Indeed, if two possible images $H$ and $H'$ give the same pattern, then testing $K=H$ and $K=H'$ shows that each contains a conjugate of the other; by finiteness, they have equal orders and hence are conjugate. Thus this based, representation-resolved family recovers substantially more than the abelian longitude image. Although the ordinary unbased coloring count sums over the auxiliary
representations, the collection of counts for all transitive $G$-sets
still determines their aggregate monodromy distribution. To see this,
let $H_1,\ldots,H_s$ represent the conjugacy classes of subgroups of
$G$, listed so that their orders are nondecreasing. Set
\[
 n_\ell=\#\{\beta\in\mathcal H_G:
          \beta(\mathcal M_i)\text{ is conjugate to }H_\ell\}.
\]
For each $k$, let $N_k$ denote the number of colorings by
$X(G,H_k\backslash G)$ with the prescribed orbit assignment. Proposition~\ref{prop:nb-transport} gives
\[
 N_k=\sum_{\ell=1}^s M_{k\ell}n_\ell,\qquad
 M_{k\ell}=\#(H_k\backslash G)^{H_\ell}.
\]
This is the classical table of marks of $G$ (see
\cite[Chapter~70]{GAPMarks}). An entry can be nonzero only if
$H_\ell$ is conjugate to a subgroup of $H_k$. With this ordering,
$M$ is lower triangular, with diagonal entries
$M_{kk}=|N_G(H_k):H_k|>0$. Hence $M$ is invertible over $\mathbb Q$,
and the integer multiplicities $n_\ell$ are recovered uniquely from
the coloring counts. For example, they can be obtained successively
by subtracting contributions of the preceding subgroup classes and
then dividing by the corresponding diagonal entry. These divisions
are exact in $\mathbb Z$ for data arising from a surface-link map. Since the
prescribed coloring counts are link-homotopy invariants, so is the
recovered distribution. It does not identify a
particular auxiliary representation or recover the original subgroup
of $\Pi_i$ from a single finite group. For the regular action
$\Omega=G$, the fixed-point set is the whole of $G$ if
$\beta(\mathcal M_i)=1$ and is empty otherwise; this action alone
recovers only the multiplicity of the trivial image subgroup.
\end{remark}

\subsection{Recovery of the symmetric higher-order sum}
Assume now that all sources are spheres. For $g\in \Pi_i$, denote by $\mathbf e_g$ the corresponding basis element of the integral group ring $\Z[\Pi_i]$, with $\mathbf e_1=1$; as in \cite{AMYKirk23}, we also write $g-1$ for $\mathbf e_g-\mathbf e_1$. Define the based symmetric expression
\[
 \mathcal T_i(L)=\sum_{p\in\Sing(F_i)}\epsilon_p
 (\mathbf e_{g_p}+\mathbf e_{g_p^{-1}}-2\mathbf e_1)\in\Z[\Pi_i].
\]
The double-point labels use the basing of \cite[Section~2.2, equation~(2.1)]{AMYKirk23}; inversion makes no difference. Equivalently, $\mathcal T_i=S_i+\iota(S_i)$ under their identification of $\Pi_i$ with the reduced free group, where $\iota(\mathbf e_g)=\mathbf e_{g^{-1}}$ is the additive inversion map and $S_i$ is their based higher-order sum. This is the negative of the symmetric convention $(g-1)(g^{-1}-1)$ used in \cite[Remark~5.2]{AMYKirk23}. We retain the sign convention of \eqref{eq:kirk}. For $r=2$, the expression $\mathcal T_i$ is exactly the Kirk polynomial \eqref{eq:kirk}; in general, by Remark~\ref{rem:amy-norm}, its abelianization is $\mathcal K_i(L)$.

Take $\Omega=G$ with the regular right action and $A=\Z[G]$ regarded as an additive group. The weight
\begin{equation}\label{eq:nb-rho}
 \rho_G(s,t)=\mathbf e_{st^{-1}}+\mathbf e_{ts^{-1}}-2\mathbf e_1
\end{equation}
is symmetric, diagonal-zero and right-invariant. For a representation $\beta$, denote the induced additive map on group rings by $\beta_*$, and write $\operatorname{Ad}_u$ for the additive extension of $g\mapsto ugu^{-1}$. As in the introduction, square brackets $[v]$ denote the basis element indexed by $v$ of the integral group ring of the additive coefficient group; in particular, the outer group ring is $\Z[\Z[G]]$, not $\Z[G]$ itself.

\begin{theorem}[Nonabelian ordinary-coboundary realization]\label{thm:nb-recovery}
For spherical sources, the prescribed regular-action state-sum with weight \eqref{eq:nb-rho} is
\begin{equation}\label{eq:nb-full}
 \Phi_{G,G,\rho_G,i}(L)=
 \sum_{\beta\in\mathcal H_G}\ \sum_{u\in G}
 \bigl[\operatorname{Ad}_u(\beta_*\mathcal T_i(L))\bigr]
 \quad\in\Z[\Z[G]].
\end{equation}
Its augmentation is $|G|\prod_{j\ne i}|t_j^G|$, independently of $L$. If the distinguished auxiliary meridians are colored by $t_j$ and the initial active color is $1$, then the resulting unique based coloring has evaluation $\beta_{0*}\mathcal T_i(L)$, where $\beta_0(x_j)=t_j$.
\end{theorem}
\begin{proof}
Since the sources are spheres, the active monodromy is trivial. By Lemma~2.4 of \cite{AMYKirk23}, $\Pi_i$ is reduced free on the chosen meridians. For any tuple of choices in the conjugacy classes, \eqref{eq:nb-reduced} ensures that the assignment satisfies the defining reduced relations. Thus each tuple extends to precisely one $\beta$ and $|\mathcal H_G|=\prod_j|t_j^G|$. By Proposition~\ref{prop:nb-transport}, all $|G|$ initial active colors are allowed for each auxiliary coloring. For the coloring $(\beta,u)$, the two nonconstant terms of \eqref{eq:nb-rho} at a double point are indexed by $u\beta(g_p)u^{-1}$ and its inverse. The boundary formula for the singular coboundary of Lemma~\ref{lem:nb-target} therefore yields the sum $\operatorname{Ad}_u(\beta_*\mathcal T_i)$. Summing gives \eqref{eq:nb-full}. The based assertion selects one of these colorings. Its meaning is relative to the chosen basing; the unrestricted-in-$u$, prescribed-orbit sum \eqref{eq:nb-full} needs no basing.
\end{proof}

\begin{theorem}[Detection of every nonzero higher-order sum]\label{thm:nb-detect}
For every ordered spherical link map and component $i$, the following are equivalent:
\begin{enumerate}
 \item the based higher-order group-ring sum $S_i(L)$ of \cite[equation~(2.1)]{AMYKirk23} is nonzero;
 \item $\mathcal T_i(L)$ is nonzero;
 \item for some finite quotient $\beta_0:\RF_{J_i}\twoheadrightarrow G$, the prescribed state-sum \eqref{eq:nb-full} of the regular-action ordinary coboundary differs from its value for the unlink.
\end{enumerate}
Moreover, the indexed based evaluations $\beta_{0*}\mathcal T_i(L)$ over these finite quotients determine the full based sum $S_i(L)$.
\end{theorem}
\begin{proof}
By \cite[Definition~2.5]{AMYKirk23}, in the reduced free group each pair consisting of a nonidentity element and its inverse has a unique positive representative; this also follows from the first nonzero term of the injective reduced Magnus expansion. In particular, no nonidentity element equals its inverse. The element $S_i$ is a finite sum $\sum_{g>1}n_g(\mathbf e_g-\mathbf e_1)$ indexed here by the nonidentity positive representatives, with $n_g\in\Z$. The corresponding $\mathcal T_i$ has coefficient $n_g$ at both $\mathbf e_g$ and $\mathbf e_{g^{-1}}$. Thus symmetrization is injective on the subgroup of such sums. This proves the equivalence of (1) and (2) and the recovery of $S_i$ once $\mathcal T_i$ is known.

The required finite quotients can be constructed explicitly. Let $\mathcal R$ be the integral noncommutative polynomial ring in the variables $X_j$, modulo the ideal spanned by all monomials with a repeated index; its positive-degree ideal $I$ is nilpotent, and the ring is free abelian on the monomials with no repeated indices. The reduced Magnus expansion embeds $\RF_{J_i}$ into $1+I$ by $x_j\mapsto1+X_j$; we use the injectivity recalled in \cite[Section~2.1, immediately after Lemma~2.4]{AMYKirk23}. Reducing coefficients modulo a prime $p$ gives a map into the finite group $1+(I/pI)$; take $G_p$ to be its image. For any finite set of distinct elements of $\RF_{J_i}$, include the identity and choose for each pair a nonzero coefficient of the difference of their expansions. (For a singleton set no coefficient choices are needed.) Any prime not dividing the product of those nonzero coefficients separates all the elements simultaneously. Thus, for any prescribed finite support and all sufficiently large primes $p$, the map $\beta_{0*}$ to $\Z[G_p]$ is injective on the span of the corresponding basis elements. In particular, if $\mathcal T_i\ne0$, then $\beta_{0*}\mathcal T_i\ne0$ for some finite quotient. Each such quotient has generators satisfying \eqref{eq:nb-reduced}, by the definition of the reduced free group.

The coloring given by $\beta_0$ and $u=1$ contributes the term $[\beta_{0*}\mathcal T_i]$, with nonzero weight, to \eqref{eq:nb-full}. All multiplicities in the outer group ring are nonnegative, so this term cannot cancel. For the unlink, every evaluation is zero and the sum is $|G|\prod_j|t_j^G|[0]$. Conversely, if $\mathcal T_i=0$, every evaluation in \eqref{eq:nb-full} is zero and the augmentation formula of Theorem~\ref{thm:nb-recovery} gives exactly the unlink value for every target. Finally, suppose that two symmetric sums have equal images under every indexed based evaluation, and apply the same prime-separation argument to the finite union of their supports. Distinct basis elements remain distinct in the finite group ring, so equality there implies equality of the original coefficients. Each $n_g$ is then recovered as the coefficient of $\mathbf e_g$ in $\mathcal T_i$, for the positive representative $g$. This proves the asserted recovery; in fact the finite quotient maps jointly separate the whole integral group ring. No linear injectivity of the reduced Magnus expansion on the group ring is required.
\end{proof}

\begin{remark}[Scope of the recovery theorem]\label{rem:nb-scope}
The recovery theorem gives a finite ordinary-coboundary realization of the higher-order group-ring data, not a new proof of their topological invariance or completeness. The based sum and its behavior under a change of basing are due to \cite[Remark~2.6, Theorem~2.10 and Remark~4.5]{AMYKirk23}. The based recovery statement retains the specified quotient maps and the chosen basing. It does not assert that an unbased collection of sums \eqref{eq:nb-full} recovers the integral basing orbit or classifies spherical link maps with three or more components. It also does not apply the reduced Magnus expansion linearly to $\mathcal T_i$: reduction is applied to individual group elements first, and the integral group ring of the resulting finite group is then formed. The distinction matters in the next application.
\end{remark}

\subsection{Converse for arbitrary quasi-trivial targets}
The same transport argument gives a converse that extends Theorem~\ref{thm:new-factor} to any number of spherical components. Here one must use the reduced free group, not just its abelianization.

\begin{theorem}[Universal transport for spherical link maps]\label{thm:nb-universal}
Let $L$ be an ordered $r$-component spherical link map, and choose a cut-diagram basing with one distinguished region on each source surface. For every quasi-trivial quandle $X$, arbitrary choices $c_1,\ldots,c_r\in X$ for the distinguished regions extend to a unique coloring. In particular, there are exactly $|X|^r$ colorings by a finite target $X$. For a finite target, every singularity evaluation on component $i$ with a symmetric weight that vanishes on the diagonal and is invariant under simultaneous inner automorphisms is determined by the tuple $(c_1,\ldots,c_r)$ and the based sum $S_i(L)$ of \cite[equation~(2.1)]{AMYKirk23}.
More precisely, let $O_{c_i}$ be the inner orbit of $c_i$. With permutations acting on the right, let $\theta_i:\RF_{J_i}\to\operatorname{Sym}(O_{c_i})$ send $x_j$ to $R_{c_j}|_{O_{c_i}}$. Write $S_i(L)=\sum_{g>1}n_g(g-1)$ using positive nonidentity representatives. The evaluation is
\begin{equation}\label{eq:nb-arbitrary}
 \sum_{g>1}n_g\,\rho(c_i\cdot\theta_i(g),c_i).
\end{equation}
In particular, $S_i(L)=0$ if and only if every finite quasi-trivial singularity-weight evaluation on component $i$ vanishes for every coloring. The same equivalence holds if one restricts to weights realized by singular ordinary coboundaries.
\end{theorem}
\begin{proof}
The reduced group of the full spherical link map is the reduced free
group $\RF_r$ on the meridians of the distinguished regions. This
follows directly from the reduced Chen--Milnor presentation of
\cite[Theorem~4.7, p.~25]{AMYMilnor23}, because the spherical sources
have no nontrivial source loop-longitudes; the reduced free group
on $r$ generators is nilpotent of class at most $r$. Alternatively,
apply \cite[Lemma~2.4, p.~3]{AMYKirk23} to the link map obtained by
adjoining a split trivial sphere and then deleting that sphere. In right-action notation, the quandle identity gives $R_{a*b}=R_b^{-1}R_aR_b$. Conjugates of $R_{c_j}$ by elements of $\Inn(X)$ are right translations by colors in the inner orbit of $c_j$. All such translations commute by quasi-triviality. Therefore the map $x_j\mapsto R_{c_j}$ defines a homomorphism $\theta:\RF_r\to\Inn(X)$, also for infinite $X$.

For a region $D$ on component $i$, take a generic path from the distinguished region to a point of $D$ on the source, with ordered cut-word $w_D$ as in \cite[Section~3.2]{AMYKirk23}. Put $c_D=c_i\cdot\theta(w_D)$. By \cite[Lemma~3.6, p.~10]{AMYKirk23}, homotopic generic paths with fixed endpoints have equal words in the reduced group modulo the normal closure of the $i$th meridian. Since the source is a sphere, any two such paths are homotopic relative to their endpoints. Hence the class of $w_D$ in this quotient is independent of the choice of path. It is also independent of the endpoint within the region, since two such endpoints can be joined without crossing a cut. That normal closure acts trivially on $O_{c_i}$: its conjugate generators are translations by colors of $O_{c_i}$, and these restrict to the identity there. Hence the assignment is well defined. Following the successive Wirtinger relations along the path gives $[D]=w_D^{-1}x_iw_D$ in the full reduced group, before passing to the quotient. Equivariance of right translations under the right action then gives $R_{c_D}=\theta(w_D)^{-1}R_{c_i}\theta(w_D)=\theta([D])$. If a cut labeled $E$ is crossed with sign $\varepsilon$, extend the path by that crossing; the new color is $c_D\cdot\theta([E])^\varepsilon=R_{c_E}^{\varepsilon}(c_D)$. Thus the ordinary crossing equations hold. At a branch point the local sheet colors coincide across the self-cut by quasi-triviality; idempotence gives the branch relation. Triple-point consistency is the self-distributivity identity. At genuine self-intersections the two colors are in the same orbit and both right operations are trivial, so they satisfy the singular admissibility relations. This proves existence for the singular diagram.

Conversely, any coloring assigns a permutation $R_{c_D}$ to each region meridian. These permutations satisfy the Wirtinger relations and the same-component reduced relations, by the preceding conjugation and commutation identities. They therefore give a homomorphism from $\RF_r$ to $\Inn(X)$; its values on the distinguished meridians determine it uniquely. Transport then forces every region color to be the color already constructed. This proves uniqueness and the counting assertion.

On $O_{c_i}$, the representation $\theta$ factors through the quotient of $\RF_r$ by the normal closure of $x_i$, namely $\RF_{J_i}$; this gives $\theta_i$. At a double point with path words $w_p$ and $w'_p$, apply the right action of $\theta(w'_p)^{-1}$ simultaneously to both colors. The resulting pair is $(c_i\cdot\theta_i(g_p),c_i)$ with $g_p=w_p(w'_p)^{-1}$ in the quotient. This is precisely the double-point word of \cite[Section~4.1, pp.~13--14, equation~(4.1) and Remark~4.3]{AMYKirk23}, up to taking the positive representative. By symmetry and invariance under simultaneous inner automorphisms, the value is unchanged if $g_p$ is inverted. Grouping by positive representatives gives \eqref{eq:nb-arbitrary}. The implication from $S_i=0$ to the vanishing of all evaluations holds for arbitrary coefficients and all choices of initial colors. The converse follows from Theorem~\ref{thm:nb-detect}: its nonzero evaluation is realized by a singular ordinary coboundary.
\end{proof}

\begin{corollary}[Reduced fundamental quandles of spherical link maps]\label{cor:nb-free}
The reduced fundamental quandle of any ordered $r$-component spherical link map, with one distinguished region generator for each source, is the free quasi-trivial quandle on these $r$ generators. In particular, unweighted finite quasi-trivial coloring counts cannot distinguish any two such link maps with the same number of components.
\end{corollary}
\begin{proof}
By the definition of the reduced fundamental quandle, its homomorphisms into a quasi-trivial target are exactly the colorings by that target; see \cite[Definitions~2.2--2.3 and Theorem~A]{Mar26}. Theorem~\ref{thm:nb-universal} establishes the universal property of the free object, including for infinite targets. This extends Corollary~\ref{cor:new-free}. The free reduced quandle
itself is the standard algebraic object described in
\cite[Section~7.3, Proposition~7.10 and Corollary~7.11, pp.~38--39]{Darne26}:
it can be identified with the union of the conjugacy classes of the basis elements
in $\RF_r$. Its universal property in the reduced category is already known. The assertion here identifies the reduced
fundamental quandle of a spherical link map with that object, with
its specified distinguished generators.
\end{proof}

\begin{remark}[Exact information content, with basing]\label{rem:nb-exact}
For any finite quasi-trivial target and any componentwise orbit
restrictions, let $E_i(\mathbf c)$ denote the value of
\eqref{eq:nb-arbitrary} on the allowed initial tuple $\mathbf c$.
The componentwise state-sum is $\sum_{\mathbf c}[E_i(\mathbf c)]$ in
$\Z[A]$. The state-sum of the total evaluation over all components is
$\sum_{\mathbf c}[\sum_i E_i(\mathbf c)]$, and the state-sum recording the joint componentwise
values is $\sum_{\mathbf c}[(E_i(\mathbf c))_i]$
in $\Z[A^r]$. In each case the outer sum consists of basis elements
of the appropriate group ring, not an ordinary sum of evaluations. Thus the ordered based sums $(S_i)_i$ are sufficient to compute all such invariants. Conversely, the indexed based regular-action evaluations of Theorem~\ref{thm:nb-detect} recover them. Thus the two kinds of data are equivalent when the basing is retained. This is not an assertion that the collection of unbased state-sums separates the orbits under integral meridian-conjugating automorphisms. Nor does the equivalence cover singular three-cocycles that are not ordinary coboundaries, or ordinary cocycles that satisfy only the antisymmetry for pairs in a common inner orbit required in \cite[Theorem~B]{Mar26}. For such cocycles the evaluation of a coloring is not determined by the boundary formula \eqref{eq:boundary} alone, so \eqref{eq:nb-arbitrary} does not apply to them. Unlike in the two-component case, the recovery of higher-order group-ring data from finite quotients does not in itself give a classification up to link homotopy.
\end{remark}

\subsection{Concrete commutator detection and optimal small targets}
For $r\geq3$, let $\mathrm{UT}_r(\mathbb F_p)$ be the group of upper unitriangular $r\times r$ matrices over the field of prime order $p$, and let $t_j=1+\mathsf E_{j,j+1}$ for $1\leq j<r$. Here $\mathsf E_{ab}$ denotes the matrix unit. The $t_j$ generate $\mathrm{UT}_r(\mathbb F_p)$: successive commutators generate each elementary upper transvection, and these transvections generate the whole group by elimination. The normal closure of $t_j$ lies in $1+\mathfrak a_j$, where $\mathfrak a_j$ consists of the strictly upper triangular matrices supported in rows $a\leq j$ and columns $b\geq j+1$. This is a two-sided ideal in the upper triangular matrix algebra with $\mathfrak a_j^2=0$, so $1+\mathfrak a_j$ is abelian. Hence \eqref{eq:nb-reduced} holds.

\begin{proposition}[Detection of the iterated-commutator examples]\label{prop:nb-Y}
Let $Y[r]$ be the spherical link map of \cite[Section~5.2, Figure~8 and Lemma~5.1]{AMYKirk23}. With active component $i=r$, the finite quasi-trivial regular-action target associated with $G=\mathrm{UT}_r(\mathbb F_2)$ detects $Y[r]$ by an ordinary coboundary with integer coefficients. More precisely, let $\rho(s,t)=1$ for distinct $s,t$ in the active orbit, and $\rho=0$ on all other pairs. Then
\[
 \Phi_{G,G,\rho,r}(Y[r])=|G|\prod_{j<r}|t_j^G|[1],
 \qquad
 \Phi_{G,G,\rho,r}(\text{unlink})=|G|\prod_{j<r}|t_j^G|[0].
\]
Every abelian translation state-sum of Theorem~\ref{thm:new-multikirk} on the $r$th component of $Y[r]$ has zero weight.
\end{proposition}
\begin{proof}
The proof of \cite[Lemma~5.1]{AMYKirk23} gives $S_r(Y[r])=g_r-1$, where
\[
 g_r=[x_1,[x_2,\ldots,[x_{r-2},x_{r-1}]\ldots]].
\]
Let $\mathfrak n$ be the ideal of strictly upper triangular matrices, with powers $\mathfrak n^k$. A conjugate of $t_j$ is congruent to $1+\mathsf E_{j,j+1}$ modulo $\mathfrak n^2$. If $N\in\mathfrak n^a$ and $N'\in\mathfrak n^b$, the leading part of the commutator of $1+N$ and $1+N'$ is $NN'-N'N$ modulo $\mathfrak n^{a+b+1}$, where we use the convention $[u,v]=u^{-1}v^{-1}uv$, which is also the convention of \cite[Section~2.1]{AMYKirk23} (the inverse convention has the same value over $\mathbb F_2$ in the final central layer). Iterating from the innermost commutator gives $1+\mathsf E_{1r}$ modulo $\mathfrak n^r=0$. Thus $\beta(g_r)=\omega:=1+\mathsf E_{1r}\ne1$ for every allowed auxiliary representation $\beta$; this is a central involution. Since the regular action has no fixed points for $\omega$, the weight of the signed distribution $g_r-1$ is one for every initial color. Labels whose total signed coefficient is zero cancel, because the value at a point depends only on the inversion class of its label and on the initial coloring. The augmentation formula gives the asserted multiplicities. On the unlink the signed distribution vanishes. Finally, $g_r$ is a commutator, so its abelianization is trivial; Remark~\ref{rem:amy-norm} gives $\mathcal K_r(Y[r])=0$, so the state-sums of Theorem~\ref{thm:new-multikirk} have zero weight. This last assertion is componentwise.
\end{proof}

The same calculation shows why the vanishing of the reduced Magnus expansion of the symmetric group-ring expression in \cite[Remark~5.2]{AMYKirk23} is not an obstruction here: although the linear extension of that expansion kills the symmetric expression, $\mathbf e_\omega+\mathbf e_{\omega^{-1}}-2\mathbf e_1=2(\mathbf e_\omega-\mathbf e_1)$ is nonzero in the integral group ring of the finite matrix group.

\begin{theorem}[{Sharp eight-color threshold for $Y[3]$}]\label{thm:nb-eight}
Among finite quasi-trivial quandles with symmetric singularity weights that vanish on the diagonal and are invariant under simultaneous inner automorphisms, the smallest target that detects the third component of $Y[3]$ by a nonzero singularity evaluation has eight elements. The upper bound is attained by an integer-valued singular ordinary coboundary, with prescribed-orbit state-sum $16[1]$. The lower bound holds for every abelian coefficient group and every coloring, even in the absence of orbit restrictions.
\end{theorem}
\begin{proof}
For the upper bound, take the dihedral group of order eight
\[
 G=\langle a,b\mid a^2=b^2=1,\ (ab)^4=1\rangle,
 \qquad \omega=(ab)^2=[a,b].
\]
The conjugacy classes of $a$ and $b$ are $a^G=\{a,a\omega\}$ and $b^G=\{b,b\omega\}$; the elements of each class commute, and any choice of one element from each class has commutator $\omega$. Take $H=\langle a\rangle$ and the four-element transitive right $G$-set $\Omega=H\backslash G$. The quandle $X(G,\Omega)$ has $4+2+2=8$ elements. The central involution $\omega$ fixes no coset: $Hg\omega=Hg$ would imply $g\omega g^{-1}=\omega\in H$, which is false. Use the weight equal to one on pairs of distinct active colors and zero elsewhere. Proposition~\ref{prop:nb-transport} and the signed distribution $S_3(Y[3])=[x_1,x_2]-1$ give evaluation one for each of the $2\cdot2\cdot4=16$ prescribed colorings. The unlink has the same number of prescribed colorings, all with evaluation zero. Lemma~\ref{lem:nb-target} realizes this weight by an ordinary coboundary.

For the lower bound, let $X$ be any finite quasi-trivial quandle, and fix any coloring of $Y[3]$. Let $O$ be the inner orbit used on the third component, and let $O'$ and $O''$ be the inner orbits used on the first and second components, respectively. Regard permutations of $O$ as acting on the right, with products applied from left to right. The restrictions to $O$ of the right translations by the colors of the auxiliary sheets obey the Wirtinger conjugation relations: the identity $R_{s*t}=R_t^{-1}R_sR_t$ holds in this right-action notation. Translations by colors on the third component restrict to the identity, so deleting this component does not change the restricted auxiliary equations. Translations by any two elements of the same inner orbit commute, since quasi-triviality gives $s*t=s$. In particular, the reduced relations hold: all conjugates of each meridian image are represented by translations of colors in the same orbit (conjugation by a translation or its inverse again produces a translation). It follows that, in the right-action convention, the restricted auxiliary translations give a homomorphism
\[
 \theta:\Pi_3\longrightarrow\operatorname{Sym}(O).
\]
By \cite[Lemma~2.4]{AMYKirk23}, the group $\Pi_3$ is reduced free on $x_1$ and~$x_2$. As in Proposition~\ref{prop:nb-transport}, transport on the third sphere is the right action by $\theta$ of the ordered undercrossing words. For a fixed initial color $u$, invariance under simultaneous inner automorphisms shows that the weight at a double point is $\rho(u\cdot\theta(g_p),u)$. This reduction uses a product of right translations of $X$ inducing the required permutation on $O$, so it is valid for any such weight, even though the weight is defined on $X^2$. By symmetry and invariance, the value depends only on the inversion class of the double-point label. Since $S_3(Y[3])=[x_1,x_2]-1$, the entire signed evaluation on the third component is therefore $\rho(u\cdot[\theta(x_1),\theta(x_2)],u)$.

A nonzero evaluation implies that these two permutations do not commute. Neither $O'$ nor $O''$ can be $O$ (translations from $O$ act trivially on $O$), and $O'\ne O''$ because translations within the same orbit commute. Neither auxiliary orbit can be a singleton: a singleton color is fixed by every translation, so its own right translation commutes with every right translation, by the conjugation identity. Consequently, $|O'|\geq2$ and $|O''|\geq2$.

If $|O|\leq3$, any nonabelian subgroup of $\operatorname{Sym}(O)$ is all of $\operatorname{Sym}(O)\cong\mathfrak S_3$. The subgroup generated by $\theta(x_1)$ and $\theta(x_2)$ would therefore be $\operatorname{Sym}(O)$. At least one of these two generators would be a transposition, since the alternating subgroup is abelian. Its conjugates in $\operatorname{Sym}(O)$ do not commute with one another, contradicting the reduced relation $[\theta(x_j),\theta(x_j)^g]=1$ for every element $g$ of the image. Thus $|O|\geq4$. The three disjoint orbits have total cardinality at least $4+2+2=8$, as required.
\end{proof}

\begin{remark}[Interpretation of the sharp bound]
The lower bound concerns nonzero singularity evaluations on the third component. It does not assert minimality among non-quasi-trivial quandles or general biquandles. The proof is purely algebraic, uses the geometric double-point label computed in the proof of \cite[Lemma~5.1]{AMYKirk23}, and requires no enumeration of finite quandles. In contrast with the abelian three-color detection in Example~\ref{ex:melikhov-mixed} and Corollary~\ref{cor:melikhov-minimal}, a genuine commutator label requires noncommuting transport, and hence at least eight colors in this framework.
\end{remark}

\begin{theorem}[{Sharp twenty-color threshold for $Y[4]$}]\label{thm:nb-twenty}
Among finite quasi-trivial quandles with symmetric singularity weights that vanish on the diagonal and are invariant under simultaneous inner automorphisms, the smallest target that admits a nonzero singularity evaluation on the fourth component of $Y[4]$ has twenty elements. This bound is attained by an integer-valued singular ordinary coboundary, with prescribed-orbit state-sum
\[
 \Phi(Y[4])=512[1],\qquad \Phi(\text{unlink})=512[0].
\]
The lower bound holds for every abelian coefficient group and every coloring, even in the absence of orbit restrictions.
\end{theorem}
\begin{proof}
By the proof of \cite[Lemma~5.1, Section~5.2]{AMYKirk23}, the based signed distribution of double-point labels on the fourth sphere is
\[
 S_4(Y[4])=[x_1,[x_2,x_3]]-1.
\]
Here the first term denotes the basis element of the reduced group ring corresponding to the indicated nested commutator.

\emph{Upper bound.}
Set $G=\mathrm{UT}_4(\mathbb F_2)$, with generators $t_j=1+\mathsf E_{j,j+1}$ as in Proposition~\ref{prop:nb-Y}. Instead of the regular $G$-set, use the right $G$-set
\[
 \Omega=\{(1,u,v,w):u,v,w\in\mathbb F_2\}.
\]
The action by row-vector multiplication is transitive, since the first row of a matrix in $G$ can be any such vector. To compute the auxiliary orbit sizes, write a general matrix of $G$ as
\[
 M=\begin{pmatrix}1&a&b&c\\0&1&d&e\\0&0&1&f\\0&0&0&1\end{pmatrix}.
\]
The conditions $M\mathsf E_{j,j+1}=\mathsf E_{j,j+1}M$ are $d=e=0$ for $j=1$, $a=f=0$ for $j=2$, and $b=d=0$ for $j=3$. Each centralizer therefore has order $16$ in the group of order $64$, and each conjugacy class $C_j$ has four elements. Lemma~\ref{lem:nb-target} gives a quasi-trivial quandle
\[
 X(G,\Omega)=\Omega\sqcup C_1\sqcup C_2\sqcup C_3,
 \qquad |X(G,\Omega)|=8+4+4+4=20.
\]
The commutator computation in Proposition~\ref{prop:nb-Y} applies to every tuple of conjugates of the three generators and shows that every allowed auxiliary representation sends $[x_1,[x_2,x_3]]$ to the central involution $\omega=1+\mathsf E_{14}$. On $\Omega$,
\[
 (1,u,v,w)\cdot\omega=(1,u,v,w+1),
\]
so no active color is fixed. Assign weight one to pairs of distinct elements of $\Omega$ and weight zero to all other pairs. This weight is symmetric, vanishes on the diagonal, and is invariant under simultaneous inner automorphisms; by Lemma~\ref{lem:nb-target}, it is realized by a singular ordinary coboundary. Proposition~\ref{prop:nb-transport} gives $4^3$ auxiliary tuples and eight initial active colors for each tuple, with no monodromy constraint because the source is a sphere. Each of these $512$ colorings has signed evaluation one on $Y[4]$. The same prescribed orbit assignments on the unlink give $512$ colorings of weight zero.

\emph{Lower bound.}
Fix any coloring by a finite quasi-trivial quandle $X$, and let $O$ be the inner orbit of the initial color $u$ on the fourth sphere. Write $O_j$ for the inner orbit on auxiliary component $j$, and $s_j$ for the restriction to $O$ of the right translation by its distinguished color. By Theorem~\ref{thm:nb-universal}, the group $P=\langle s_1,s_2,s_3\rangle\leq\operatorname{Sym}(O)$ is a quotient of the reduced free group on three generators, and the evaluation on the fourth sphere is
\[
 \rho\bigl(u\cdot[s_1,[s_2,s_3]],u\bigr).
\]
A nonzero evaluation forces $[s_1,[s_2,s_3]]\ne1$. In particular, $P$ has nilpotency class at least three. By the classical nilpotence theorem for reduced groups \cite{Milnor54}, it has class at most three. In this case nilpotence also follows directly from the embedding of the reduced free group into the units of the reduced Magnus ring used in Theorem~\ref{thm:nb-detect}: its positive-degree ideal has fourth power zero.

First, $|O|\geq8$. Indeed, a finite nilpotent subgroup of the symmetric group on at most seven letters is a direct product of its Sylow subgroups, each of which embeds into a Sylow subgroup of $\mathfrak S_7$ (adding fixed letters if necessary). A Sylow $2$-subgroup of $\mathfrak S_7$ is $D_8\times C_2$, a Sylow $3$-subgroup is $C_3\times C_3$, and the Sylow $5$- and $7$-subgroups are cyclic. These descriptions follow by taking the indicated actions on disjoint blocks and comparing their orders with the prime-power parts of $7!$: the respective orders are $16$, $9$, $5$ and $7$. A subgroup of a group of class at most two has class at most two, since its third lower central subgroup lies in that of the ambient group. Distinct Sylow subgroups of the finite nilpotent group $P$ commute, so $P$, being their direct product, also has class at most two, a contradiction.

Second, the four orbits are pairwise distinct. An auxiliary orbit equal to $O$ gives the identity permutation on $O$, and if $O_2=O_3$, then $s_2$ and $s_3$ commute. If $O_1=O_2$ or $O_1=O_3$, the corresponding two generators lie in a common abelian normal subgroup of $P$: take the subgroup generated by the $P$-conjugates of the two generators. Each such conjugate is the restriction to $O$ of a right translation by a color in that inner orbit. These translations commute by quasi-triviality, and the subgroup is normal in $P$ by construction. The element $[s_2,s_3]$ belongs to this subgroup because it contains one of $s_2$ and $s_3$ and is normal. It therefore commutes with $s_1$. Each possible equality of orbits contradicts the assumption of a nonzero evaluation.

Third, $|O_j|\geq4$ for each $j$. We prove this using the conjugacy class $C=s_j^P$, which has size at most $|O_j|$, since conjugation of restricted translations is induced by inner automorphisms of $X$. Suppose that $|C|\leq3$. The image of the conjugation action of the nilpotent group $P$ on $C$ is a transitive nilpotent permutation group of degree one, two, or three. It is therefore trivial or cyclic of prime order two or three: in degree three the only other transitive subgroup is the nonnilpotent group $\mathfrak S_3$.

Put $s=s_j$. For any generator $t\in\{s_1,s_2,s_3\}$, let $d=[s,t]$. If $t$ acts trivially on $C$, then $d=1$. Otherwise, the image of $t$ generates the image of the conjugation action of $P$ on $C$, since that image has prime order. The normal closure of $t$ in $P$ is abelian by the reduced relation, and contains both $t$ and $d$. Thus $t$ centralizes $d$. The element $d=s^{-1}s^t$ lies in the subgroup generated by $C$; on this subgroup every conjugation by an element of $P$ agrees with a power of conjugation by $t$, because the actions agree on all elements of $C$. Consequently, $d$ is central in $P$. For completeness, the identity $[s,ab]=[s,b][s,a]^b$ shows by induction on words in the generators and their inverses that $[s,g]\in Z(P)$ for every $g\in P$ (the inverse case follows by setting $b=a^{-1}$). The same identity now makes $g\mapsto[s,g]$ a homomorphism to the abelian group $Z(P)$. This homomorphism kills $[P,P]$, so $s$ centralizes $[P,P]$.

If $s=s_1$, this implies that $s_1$ centralizes $[s_2,s_3]$. If $s=s_2$ or $s=s_3$, it implies that $[s_2,s_3]$ is central. Both alternatives contradict $[s_1,[s_2,s_3]]\ne1$. Hence $|C|\geq4$, so $|O_j|\geq4$ for each auxiliary component.

Since the four orbits are disjoint, we obtain $|X|\geq8+4+4+4=20$. The argument uses only the reduced relations and the weight conditions, and does not rely on a search through finite quandles.
\end{proof}

\begin{remark}[Compression and scope]\label{rem:nb-twenty-scope}
For $Y[4]$, the regular-action target in Proposition~\ref{prop:nb-Y}
has $64+3\cdot4=76$ colors; Theorem~\ref{thm:nb-twenty} replaces its
active orbit by an eight-point transitive action and proves optimality
among all finite quasi-trivial targets with the stated weights.
The same compression gives a uniform upper bound for every $Y[r]$ with
$r\geq3$. Indeed, take $G=\mathrm{UT}_r(\mathbb F_2)$ and the
transitive right $G$-set
\[
 \Omega_r=\{(1,u_2,\ldots,u_r):u_j\in\mathbb F_2\}.
\]
The action is by multiplication of row vectors and is transitive because the entries in the first row of a unitriangular matrix can be chosen freely. The central element
$1+\mathsf E_{1r}$ changes $u_r$ by one and has no fixed points.
For $1\leq j<r$, a matrix $M\in G$ commutes with $t_j$ precisely when
$M_{aj}=0$ for $a<j$ and $M_{j+1,b}=0$ for $b>j+1$. These are
$(j-1)+(r-j-1)=r-2$ independent constraints on its strictly upper
triangular entries. Consequently, $|t_j^G|=2^{r-2}$. The target of
Lemma~\ref{lem:nb-target} therefore has
\[
 |X(G,\Omega_r)|=2^{r-1}+(r-1)2^{r-2}=(r+1)2^{r-2}.
\]
By Proposition~\ref{prop:nb-Y}, all choices of auxiliary meridian
colors send the nested commutator to $1+\mathsf E_{1r}$. With the
integer-valued weight equal to one on distinct active pairs and zero elsewhere,
all prescribed colorings of $Y[r]$ have weight one. Their number is
\[
 |\Omega_r|\prod_{j<r}|t_j^G|
   =2^{r-1+(r-1)(r-2)}=2^{(r-1)^2}.
\]
The same orbit assignments on the unlink give the same number of
colorings, all of weight zero. This proves an upper bound of
$(r+1)2^{r-2}$ colors for componentwise detection of $Y[r]$,
which recovers the sharp bounds for $r=3$ and $r=4$. No sharpness is asserted
for $r\geq5$.

The geometric example and its nontriviality are due to Audoux, Meilhan and Yasuhara \cite[Lemma~5.1]{AMYKirk23}; the sharpness assertions concern the exact minimum sizes for these particular componentwise quandle detection problems, and for general $r$ the construction gives only an upper bound. As in Theorem~\ref{thm:nb-eight}, this is not a minimality assertion for arbitrary biquandle invariants or evaluations on other components.
\end{remark}

\subsection{An application to the sphere--torus family}
\begin{corollary}[Nonabelian coloring detection of the Milnor family]\label{cor:nb-B}
For each $r\geq3$, the members $B_r^a$ ($a\geq1$) of the sphere--torus family of \cite[Section~5.1, Proposition~5.1]{AMYMilnor23} are pairwise distinguished by the prescribed regular-action coloring counts of the finite quasi-trivial targets associated with $\mathrm{UT}_r(\mathbb F_p)$ for all primes $p$, together with the analogous targets over $\Z/p^k$ for $k\geq1$. More explicitly, for every integer $m\geq2$ one may take $G=\mathrm{UT}_r(\Z/m)$ and the same generators $t_j$, so that the number of colorings with the prescribed orbit assignment is
\[
 \begin{cases}
 |G|\prod_{j<r}|t_j^G|,&m\mid a,\\
 0,&m\nmid a.
 \end{cases}
\]
Since the surfaces are embedded, all ordinary-coboundary weights in this example are zero whenever colorings exist. The distinction comes from the existence of colorings, not from nonzero singularity weights.
\end{corollary}
\begin{proof}
The same ideal calculation and elementary-matrix generation argument used for $\mathrm{UT}_r(\mathbb F_p)$ work over $\Z/m$ (powers of the adjacent transvections produce every coefficient). The auxiliary spheres form the trivial spherical link, whose reduced group is the reduced free group on their meridians. By the construction and proof of \cite[Proposition~5.1]{AMYMilnor23}, the torus monodromy in the complement of the spheres is generated by $g_r^a$, and the other torus generator represents the identity. Indeed, in \cite[Section~5.1]{AMYMilnor23} the torus is the boundary of a tubular neighborhood of a loop representing $[x_1,[x_2,\ldots,[x_{r-2},x_{r-1}]\ldots]]^a$, with the commutator convention used here, and its two loop-longitudes are a $0$-framed parallel copy of that loop and a null-homotopic meridian of it. The calculation of the leading commutator term in Proposition~\ref{prop:nb-Y} works over $\Z/m$ as well and gives $\beta(g_r)=1+\mathsf E_{1r}$ for each tuple of conjugate meridians (up to inversion if the commutator conventions differ, which does not affect the argument). This central element has exact order $m$. Therefore $\beta(g_r^a)=1$ if and only if $m\mid a$. The regular-action case of Proposition~\ref{prop:nb-transport} yields the formula. Finally, a positive integer $a$ is determined by the set of moduli $m\geq2$ dividing it; this includes the case $a=1$, for which the set is empty. Alternatively, each prime valuation of $a$ can be recovered from the prime-power moduli. The vanishing of the abelian data for these examples was established in Proposition~\ref{prop:amy-translation-limit}.
\end{proof}

\section*{AI disclosure}

In preparing this manuscript, the author used ChatGPT (OpenAI) and Claude (Anthropic) as auxiliary tools for language editing, mathematical exposition, examination of mathematical arguments, proofreading, exploration of possible approaches, and writing code for computational verification.

\end{document}